\documentclass[11pt]{article}
\usepackage[T1]{fontenc}
\usepackage[utf8]{inputenc}
\usepackage{lmodern,microtype}
\usepackage[a4paper,margin=28mm]{geometry}
\usepackage{amsmath,amssymb,amsthm,mathtools,mathrsfs,array,booktabs,needspace}
\usepackage{aliascnt}
\usepackage{xcolor,xurl,hyperref}
\usepackage[nameinlink,capitalise,noabbrev]{cleveref}
\usepackage{fancyhdr}
\definecolor{ink}{HTML}{294F67}
\definecolor{running}{HTML}{515C62}
\makeatletter
\renewcommand\section{\@startsection{section}{1}{\z@}%
  {-3.1ex plus -.8ex minus -.2ex}{1.5ex plus .2ex}{\normalfont\Large}}
\renewcommand\subsection{\@startsection{subsection}{2}{\z@}%
  {-2.7ex plus -.6ex minus -.2ex}{1.1ex plus .2ex}{\normalfont\large\itshape}}
\renewcommand\paragraph{\@startsection{paragraph}{4}{\z@}%
  {1.9ex plus .4ex minus .2ex}{-.65em}{\normalfont\itshape}}
\makeatother
\hypersetup{colorlinks=true,linkcolor=ink,citecolor=ink,
 urlcolor=ink,pdftitle={Stable rational cohomology of block diffeomorphisms in dimension four},
 pdfauthor={Jixiang Fu and Jingcao Wu},
 pdfsubject={Smooth block automorphisms of punctured connected sums of sphere products}}
\newtheoremstyle{paper}{7pt plus 2pt minus 2pt}{7pt plus 2pt minus 2pt}
  {\normalfont}{}{\scshape}{.}{.5em}{}
\theoremstyle{paper}
\newtheorem{theorem}{Theorem}[section]
\newaliascnt{question}{theorem}\newtheorem{question}[question]{Question}\aliascntresetthe{question}
\crefname{question}{Question}{Questions}\Crefname{question}{Question}{Questions}
\crefname{theorem}{Theorem}{Theorems}\Crefname{theorem}{Theorem}{Theorems}
\crefname{proposition}{Proposition}{Propositions}\Crefname{proposition}{Proposition}{Propositions}
\crefname{lemma}{Lemma}{Lemmas}\Crefname{lemma}{Lemma}{Lemmas}
\crefname{corollary}{Corollary}{Corollaries}\Crefname{corollary}{Corollary}{Corollaries}
\crefname{remark}{Remark}{Remarks}\Crefname{remark}{Remark}{Remarks}
\crefname{section}{Section}{Sections}\Crefname{section}{Section}{Sections}
\crefname{equation}{equation}{equations}\Crefname{equation}{Equation}{Equations}
\newaliascnt{proposition}{theorem}\newtheorem{proposition}[proposition]{Proposition}\aliascntresetthe{proposition}
\newaliascnt{lemma}{theorem}\newtheorem{lemma}[lemma]{Lemma}\aliascntresetthe{lemma}
\newaliascnt{corollary}{theorem}\aliascntresetthe{corollary}
\newaliascnt{conjecture}{theorem}\aliascntresetthe{conjecture}
\crefname{conjecture}{Conjecture}{Conjectures}\Crefname{conjecture}{Conjecture}{Conjectures}
\theoremstyle{remark}
\newaliascnt{remark}{theorem}\aliascntresetthe{remark}

\newcommand{\Q}{\mathbb{Q}}
\newcommand{\Z}{\mathbb{Z}}
\newcommand{\R}{\mathbb{R}}
\newcommand{\BD}{B\widetilde{\mathrm{Diff}}}
\newcommand{\bDiff}{\widetilde{\mathrm{Diff}}}
\newcommand{\hAut}{\mathrm{hAut}}
\newcommand{\Map}{\mathrm{Map}}
\newcommand{\hofib}{\operatorname{hofib}}
\newcommand{\hocolim}{\operatorname*{hocolim}}
\newcommand{\Srel}{\mathcal S^s_{\partial}}

\newcommand{\KO}{\mathrm{KO}}
\newcommand{\Der}{\operatorname{Der}}
\newcommand{\Hom}{\operatorname{Hom}}
\newcommand{\Out}{\operatorname{Out}}
\newcommand{\CE}{\mathrm{CE}}
\newcommand{\Lg}{\mathfrak l_g}
\newcommand{\ag}{\mathfrak a_g}

\newcommand{\pr}{\operatorname{pr}}
\newcommand{\id}{\mathrm{id}}
\newcommand{\Gr}{\mathrm{O}}
\newcommand{\Diff}{\mathrm{Diff}}
\newcommand{\tr}{\operatorname{tr}}

\newcommand{\Spn}{\mathrm{Spin}}
\newcommand{\eps}{\varepsilon}

\title{Stable rational cohomology of block\\diffeomorphisms in dimension four}
\author{Jixiang Fu\thanks{Jixiang Fu, Shanghai Center for Mathematical Sciences, Fudan University, Shanghai 200433, People's Republic of China. E-mail: \texttt{majxfu@fudan.edu.cn}.\newline
  Jingcao Wu, School of Mathematics, Shanghai University of Finance and Economics, Shanghai 200433, People's Republic of China. E-mail: \texttt{wujincao@shufe.edu.cn}.}
  \and Jingcao Wu\footnotemark[1]}
\date{}
\numberwithin{equation}{section}
\newcommand{\Sym}{\operatorname{Sym}}
\newcommand{\Free}{\operatorname{Free}_{\mathrm{gr}}}
\newcommand{\dg}{\mathfrak d_g}

\newcommand{\im}{\operatorname{im}}
\newcommand{\ev}{\operatorname{ev}}

\begin{document}
\maketitle
\begin{abstract}
We extend Berglund and Madsen's graph formula to punctured connected
sums of $S^2\times S^2$. It computes the stable rational cohomology
of the classifying spaces of boundary-fixing block diffeomorphisms.
The key step is to compute a five-dimensional relative structure set
and detect its basepoint on a six-dimensional equivalence cobordism.
We construct primitive lifts of the prescribed graph classes that
restrict to the individual Miller--Morita--Mumford generators.
We also prove homological stability with Schur functor coefficients.
For all symmetric powers of the middle homology, stability holds
through degree $g-1$ when $g\ge3$.
\end{abstract}
\medskip\begingroup\small\noindent\textit{2020 Mathematics Subject Classification.}
Primary 57S05. Secondary 57K40, 57R65, 55P62.
\par\endgroup

\setcounter{tocdepth}{1}
\hypersetup{bookmarksdepth=2}
\begingroup
\makeatletter
\renewcommand*\l@section{\@dottedtocline{1}{0pt}{1.7em}}
\renewcommand*\@dotsep{7}
\makeatother
\setlength{\parskip}{0pt}
\tableofcontents
\endgroup
\clearpage

\section{Introduction}\label{sec:introduction}
For $2d\ge6$, Berglund and Madsen computed the stable rational
cohomology of the classifying spaces of boundary-fixing block
diffeomorphisms of punctured connected sums of $S^d\times S^d$
\cite[Theorem~1.8]{BM20}. The ring is free graded-commutative on
Borel classes and graph classes. The graph classes come from the
rational homology of groups of graph homotopy equivalences, with
Pontryagin classes labelling the marked points.
In \cite[Remark~1.10]{BM20} they asked the following question.

\begin{question}[Berglund--Madsen]\label{que:main}
Does this description of stable rational cohomology extend to punctured connected sums of $S^2\times S^2$?
\end{question}

\Cref{thm:main} gives an affirmative answer. Which graph classes
then account for the stable cohomology of smooth bundles?
\Cref{thm:smooth} constructs explicit lifts of the prescribed symbols,
proving the four-dimensional analogue of Berglund and Madsen's
Conjecture~1.11. We determine how the choice of lift affects smooth
restriction (\cref{thm:choices}) and prove stability in a uniform
range for all symmetric powers of the middle homology
(\cref{thm:stability}).

Write
\[
 W_{g,1}^{2d}=\bigl(\mathop{\#}\nolimits^g(S^d\times S^d)\bigr)
                  \setminus\operatorname{int}(D^{2d}).
\]
A block diffeomorphism over $\Delta^b$ is a diffeomorphism of
$\Delta^b\times W_{g,1}^{2d}$ that preserves $F\times W_{g,1}^{2d}$
for each face $F$. We use the smooth collared model and fix a collar
of $\partial W_{g,1}^{2d}$ pointwise. To stabilize, take the boundary
connected sum with $W_{1,1}^{2d}$ and extend by the identity. The
resulting telescope is
\[
 Y^{2d}_\infty=\hocolim_g\,\BD_{\partial}(W_{g,1}^{2d}).
\]

Except in the \hyperref[sec:surfaces]{final discussion of surfaces}, we work in dimension four. For $g\ge1$ set
\[
 W_g=W_{g,1}^4,\qquad G_g=\bDiff_\partial(W_g),\qquad
 Y_g=BG_g,\qquad Y_\infty=Y^4_\infty.
\]
Write $\sigma_g:Y_g\to Y_{g+1}$ for stabilization and
$i_g:Y_g\to Y_\infty$ for the telescope maps. Put $R=H^*(Y_\infty;\Q)$.
Unless specified otherwise, homology, cohomology and tensor products
are over $\Q$.

\subsection*{The stable block ring and smooth restriction}
Fix a connected graph of rank $n$ with $s$ distinct labelled points.
Let $A_{n,s}$ be the group of components of its homotopy equivalences
fixing these points. For example, $A_{n,0}=\Out(F_n)$ for $n\ge2$.
Permuting the points induces an action on rational homology.

\begin{theorem}\label{thm:main}
The stable rational cohomology $R$ is a free graded-commutative algebra on the Borel classes $x_i$ of degree $4i$, $i\ge1$, and on the graded vector space of symbols
\[
 \widetilde\kappa^{\xi}_{p_{i_1},\ldots,p_{i_s}},
 \qquad \xi\in H_j(A_{n,s};\Q),\quad n+s\ge2,\quad i_\nu\ge1 ,
\]
of degree $4(n-1)+4\sum_{\nu=1}^s i_\nu-j$. Here $n,s$ are nonnegative integers. The symbols are linear in $\xi$, and simultaneous permutation of the marked points and their labels gives the same symbol. For $s=0$ the label list is empty.
\end{theorem}

More explicitly, set $P=\bigoplus_{i\ge1}\Q p_i$ with $|p_i|=4i$.
The graded vector space of symbols is
\[
 \mathcal V=
 \bigoplus_{\substack{n,s,j\ge0\\n+s\ge2}}
 \bigl(H_j(A_{n,s};\Q)\otimes P^{\otimes s}\bigr)_{\Sigma_s}
\]
with degrees as in \cref{thm:main}. The subscript denotes diagonal
coinvariants and $P^{\otimes0}=\Q$. Writing $\Free$ for the free
graded-commutative algebra functor, we obtain
\[
 R\cong\Q[x_1,x_2,\ldots]\otimes\Free(\mathcal V).
\]
The Borel classes $x_i$ come from the action on $H_g=H_2(W_g;\Q)$.
The integral intersection form is the orthogonal sum of $g$ hyperbolic
planes, with isometry group $\Gamma_g=\Gr(g,g;\Z)$. Write $\lambda_g$
for the form and $\alpha_g:Y_g\to B\Gamma_g$ for the classifying map
of the action. We use $H_g$ also for the associated local system.
Let $j_g:H_g\hookrightarrow H_{g+1}$ be the standard inclusion.
We normalize the $x_i$ by the signature formula in \cref{lem:signature}.

For smooth bundles, write $\mathcal X_g=B\Diff_\partial(W_g)$
with the smooth topology and let $\tau_g:\mathcal X_g\to\mathcal X_\infty$
be the telescope maps. The inclusions $\iota_g:\mathcal X_g\to Y_g$
induce $\iota:\mathcal X_\infty\to Y_\infty$. Put
\[
 S=H^*(\mathcal X_\infty;\Q),\qquad f=\iota^*:R\longrightarrow S.
\]
For $2d\ge6$, Berglund and Madsen ask whether a prescribed collection
of graph classes can be lifted so that, together with certain Borel
classes, they generate a subalgebra mapping isomorphically onto stable
smooth cohomology \cite[(1.9)--(1.10) and Conjecture~1.11]{BM20}.
In dimension four the range $1\le i<d/2$ selects no Borel classes,
and $d/4<i<d$ allows only $p_1$. The selected algebra is therefore
\[
 G_{\rm sel}=\Q[z_{n,s}\mid n+s\ge2]\subset\Free(\mathcal V),
 \qquad z_{n,s}=[\epsilon_{n,s}\otimes p_1^{\otimes s}],
 \quad \epsilon_{n,s}\in H_0(A_{n,s}).
\]
Normalize $\epsilon_{n,s}$ so that $z_{n,s}$ pairs to one with
the graph cycle $\Theta_{n,s}$ in \eqref{eq:theta}.
As in \cref{prop:graphprojection}, fix a graph projection
\[
 r:R\twoheadrightarrow R/(x_1,x_2,\ldots)
     \xrightarrow{\ \cong\ }\Free(\mathcal V)
\]
as in \cref{prop:graphprojection}. Restriction to the universal
covers fixes the selected classes in the quotient independently of
the comparison on the other generators. A lift of $z$ is a homogeneous
class $a$ with $r(a)=z$.

Cap the universal smooth bundle by the product disk bundle to obtain
$\pi_g:\bar E_g\to\mathcal X_g$ with fibre
$\overline W_g=\#^g(S^2\times S^2)$. For $n+s\ge2$ let
$\kappa_{n,s}\in S^{4(n+s-1)}$ denote the stable
Miller--Morita--Mumford (MMM) class with
\[
 \tau_g^*\kappa_{n,s}=\kappa_{n,s}(g)
 =(\pi_g)_!\big(e(T_{\pi_g}\bar E_g)^n p_1(T_{\pi_g}\bar E_g)^s\big).
\]
For $a\in R$ of positive degree, write $a(g)=i_g^*a$. We call $a$
\emph{primitive} if it is additive under boundary connected sum
$\sigma_{g,h}:Y_g\times Y_h\to Y_{g+h}$, meaning that
\[
 \sigma_{g,h}^*a(g+h)=\pr_1^*a(g)+\pr_2^*a(h)
 \qquad(g,h\ge1).
\]

\begin{theorem}\label{thm:smooth}
Let $\mathcal R_g\subset H^*(Y_g)$ be the unital algebra of complete
contractions by $\lambda_g$ of products of classes in
$H^2(Y_g;H_g)$ and $H^2(Y_g;H_g^{\otimes3})$.
Stabilization pulls $\mathcal R_{g+1}$ into $\mathcal R_g$.
For the degreewise inverse limit $\mathcal R\subset R$, both maps
\[
 G_{\rm sel}\ \xleftarrow[\cong]{\,r\,}\ \mathcal R\
               \xrightarrow[\cong]{\,f\,}\ S
\]
are isomorphisms. The lift $a_{n,s}=(r|_{\mathcal R})^{-1}(z_{n,s})$
is primitive and satisfies $f(a_{n,s})=\kappa_{n,s}$.

For every $g\ge1$, $a_{n,s}(g)$ is obtained by contracting the classes
$T,U$ of \eqref{eq:TU} along any connected graph of rank $n$ with
$s$ univalent vertices and all other vertices trivalent. Place $T$
at the trivalent vertices and $U$ at the univalent vertices. Its
smooth restriction is $\kappa_{n,s}(g)$.
\end{theorem}

For example, the single edge, the loop with one leg and the graph
with three parallel edges give $\kappa_{0,2}$, $\kappa_{1,1}$ and
$\kappa_{2,0}$, respectively, under smooth restriction.

Berglund announced a formula for the
MMM classes associated to $H_0(A_{n,s})$ in even dimensions, including
dimension four \cite[Theorem~2.4]{B20}. His announced solution of the
conjecture uses \cite[Theorem~1.8]{BM20}, which assumes $2d\ge6$.
His 2023 workshop report relates smooth restriction to stable generation
\cite[\S4.13, (2)--(4)]{B23}.

Ebert and Randal-Williams constructed block extensions of smooth
MMM classes \cite[Theorem~3.4]{ERW14}. We also prescribe the graph
symbol of each extension, using graph chains to fix its normalization.

Each prescribed symbol has a unique lift in $\mathcal R$. How much
freedom remains in $R$? The family signature theorem measures the
effect of changing a lift on smooth indecomposables.
Write $QD=D^+/(D^+)^2$ for the indecomposables of a
connected graded algebra $D$ and $[u]$ for the image of $u\in D^+$.

\begin{theorem}\label{thm:choices}
For $m\ge1$ and $n+s=m+1$, the primitive lifts of $z_{n,s}$ are
precisely $a_{n,s}+c x_m$ for $c\in\Q$. Only $c=0$ gives the
smooth image $\kappa_{n,s}$.

Choose arbitrary lifts $\widehat z_{n,s}$ and write
$[\widehat z_{n,s}-a_{n,s}]=\lambda_{n,s}[x_m]$ in $QR$.
Let $\ell_{n,s}$ be the coefficient of $e^n p_1^s$ in the
Hirzebruch class $\mathrm{L}_{m+1}$ of an oriented four-plane bundle.
The lifts generate an algebra mapping isomorphically onto $S$
if and only if, for every $m\ge1$,
\[
 1+\sum_{n+s=m+1}\ell_{n,s}\lambda_{n,s}\ne0.
\]
\end{theorem}

\subsection*{Stability with twisted coefficients}

Stability with constant coefficients lets us compute $R$ through any
fixed degree at a single genus. For Schur functors, the bound depends
only on the first two columns of the partition (\cref{thm:stability}).

For a finite direct sum $F$ of Schur functors $\mathbb S_\rho$, define
\[
 b(F)=\max_{\mathbb S_\rho\text{ in }F}(\rho'_1+\rho'_2),\qquad b(0)=0,
\]
where $\rho'$ is the conjugate partition. This counts the boxes in the
first two columns, with missing columns assigned length zero.
In particular $b(\Sym^a)=\min(a,2)$ and $b(\bigwedge^a)=a$.

\begin{theorem}\label{thm:stability}
Let $g\ge3$, $k\ge0$ and suppose that
\begin{equation}\label{eq:shape}
 b(F)+\left\lfloor\frac{4(k+1)}{3}\right\rfloor\le 4g+1.
\end{equation}
The stabilization induced by $\sigma_g$ and $F(j_g)$,
\[
 H_k(Y_g;F(H_g))\longrightarrow H_k(Y_{g+1};F(H_{g+1})),
\]
is an isomorphism for $k\le g-1$.

If all partitions indexing $F$ have odd size, the homology isomorphism
holds through $k=g+1$. If all have even size, put $M_g=F(H_g)^\vee$.
For $k\le g+3$, pullback followed by $F(j_g)^\vee$ induces an isomorphism
\[
 \frac{H^k(Y_{g+1};M_{g+1})}
      {\alpha_{g+1}^*H^k(\Gamma_{g+1};M_{g+1})}
 \xrightarrow{\ \cong\ }
 \frac{H^k(Y_g;M_g)}{\alpha_g^*H^k(\Gamma_g;M_g)} .
\]
Condition \eqref{eq:shape} holds throughout these ranges for every
symmetric power, including constant coefficients.
\end{theorem}

For constant coefficients, duality and passage to the telescope give
$i_g^*:R^k\xrightarrow{\cong}H^k(Y_g)$ for $g\ge3$ and $k\le g-1$.
We prove this case directly in \cref{sec:constant}.

The two columns enter through the determinant relations among orthogonal
pairings. Each determinant alternates in two sets of tensor positions.
A nonzero term uses at most one position from each symmetric row in each set.

The degree bounds for general and odd Schur functors are sharp as
uniform statements. At $g=3$, stabilization fails in degree three for
$\mathbb S_{(2m,2m,2m)}$ for each $m\ge1$ and in degree five for
$\mathbb S_{(2,2,1)}$ (\cref{prop:oddsharp}). These examples leave
open the corresponding sharpness question for odd symmetric powers.

For symmetric powers we can go beyond the usual stable range by
replacing the stable arithmetic factor with its genus-$g$ counterpart
(\cref{thm:basechange}). The central involution $-I$ explains the
two ranges. For odd powers it kills the arithmetic row, so the first
possible contribution has fibre degree two. For even powers the first
possible contribution beyond the arithmetic row has fibre degree four.

Set
$\Gamma_\infty=\varinjlim_g\Gamma_g$,
$B=H^*(B\Gamma_\infty)$ and $B_g=H^*(B\Gamma_g)$.
The maps $\alpha_g$ induce $\alpha_\infty:Y_\infty\to B\Gamma_\infty$,
giving $R$ its $B$-algebra structure. To compare all symmetric powers,
write
\[
 \mathcal E_g^{k,a}=H^k(Y_g;\Sym^a H_g^\vee),\quad
 \mathcal E_g=\bigoplus_{k,a\ge0}\mathcal E_g^{k,a},\quad
 B_g^{\mathrm{sym}}=\bigoplus_{k,a\ge0}H^k(\Gamma_g;\Sym^a H_g^\vee).
\]
Products combine cup product with multiplication of polynomials.
Pullback followed by polynomial restriction along $j_g$ gives the
transition maps. Taking inverse limits separately in each bidegree and
then direct sums gives $\mathcal E_\infty$ and $B_\infty^{\mathrm{sym}}$.
Write $\operatorname{res}_g$ for the projections.

\Needspace{11\baselineskip}
\begin{theorem}\label{thm:basechange}
For $g\ge3$ the natural homomorphism of bigraded algebras
\begin{equation}\label{eq:basechange}
 \mathcal E_\infty\otimes_{B_\infty^{\mathrm{sym}}} B_g^{\mathrm{sym}}
 \longrightarrow \mathcal E_g,\qquad
 z\otimes b\longmapsto\operatorname{res}_g(z)\smile\alpha_g^* b
\end{equation}
is an isomorphism in bidegree $(k,a)$ if $k\le g+3$ for even $a$
or $k\le g+1$ for odd $a$. In particular,
\begin{equation}\label{eq:baseconst}
 R\otimes_B B_g\longrightarrow H^*(Y_g),\qquad
 z\otimes b\longmapsto i_g^*z\smile\alpha_g^* b
\end{equation}
is an isomorphism in degrees $k\le g+3$.
\end{theorem}

The even bound cannot be increased uniformly. In genus three the map
\eqref{eq:basechange} fails to be onto in degree seven for every even
$a\ge4$ (\cref{prop:evensharp}).

Now fix the genus and vary the symmetric power.
\Cref{thm:power} gives a sharp bound and identifies the obstruction
at equality.
Let $q_g\in\mathcal E_g^{0,2}$ be the invariant polynomial
$w\mapsto\lambda_g(w,w)$. We use the same notation on the arithmetic
side. Set $\Sym^a H_g^\vee=0$ and $\mathcal E_g^{k,a}=0$ for $a<0$.

Write $\mathcal H^a=\Sym^a H_g^\vee/(q_g\Sym^{a-2}H_g^\vee)$.
The coefficient sequence splits by reductivity of the orthogonal group,
so $(\mathcal E_g/(q_g))^{k,a}=H^k(Y_g;\mathcal H^a)$.

\begin{theorem}\label{thm:power}
Fix $g\ge3$.

\noindent\textup{(i) Stability and sharpness.}
For all $k,a\ge0$, multiplication by $q_g$ is injective
\[
 \mathcal E_g^{k,a-2}\xrightarrow{\ \cdot q_g\ }\mathcal E_g^{k,a}.
\]
It is an isomorphism if $k\le g-1$ and $2a>3k$.
There is a class $\xi_g\in\mathcal E_g^{2,3}$ whose image
$\bar\xi_g$ in $\mathcal E_g/(q_g)$ satisfies
\[
 (\mathcal E_g/(q_g))^{2m,3m}=\Q\langle\bar\xi_g^{\,m}\rangle
 \qquad (m\ge1,\ 2m\le g-1).
\]
Thus the strict inequality is sharp in every positive even degree in this range.

\noindent\textup{(ii) Arithmetic refinement.}
For $a>0$ assume $k\le g+3$ for even $a$ and $k\le g+1$
for odd $a$. Then
\[
 \alpha_g^*:H^k(\Gamma_g;\mathcal H^a)\longrightarrow H^k(Y_g;\mathcal H^a)
\]
is an isomorphism if $2a>3k$. At $2a=3k$ it is injective with
one-dimensional cokernel generated by the image of $\bar\xi_g^{\,k/2}$.
For odd $a$ the source vanishes.
\end{theorem}

\subsection*{Finite-genus relations and smooth detection}
The stable contractions of \cref{thm:smooth} are freely generated by
the $a_{n,s}$. At genus $g$, their image
$\mathcal L_g=\operatorname{im}(\mathcal R\to\mathcal R_g)$
is an integral domain of Krull dimension $4g$.
By \cref{thm:finite}, the classes with $1\le n+s-1\le 2g$ form a
minimal generating set. The first relations occur in degree $8g+4$.
They span a space of dimension $4g+3$ among all the stable generators
and of dimension $2g$ among the minimal ones. A basis of standard
monomials gives the Hilbert series in \eqref{eq:hilbert}.

Smooth restriction can introduce relations much earlier. For $g\ge2$
it kills two independent classes in $\mathcal L_g$ already in degree
$4(\lfloor g/2\rfloor+1)$. To study which classes survive, we allow
contractions with free tensor slots.

For a finite-dimensional rational local
system $M$ on $Y_g$, let $\mathcal C_g^m(M)\subset H^{2m}(Y_g;M)$
be the span of the classes
\[
 c_*(\alpha_1\smile\cdots\smile\alpha_m),\qquad
 \alpha_i\in H^2(Y_g;M_i),\qquad c:\bigotimes_i M_i\to M,
\]
where the $M_i$ are arbitrary finite-dimensional rational local
systems and $c$ is a morphism of local systems. In particular,
$\mathcal C_g^1(M)=H^2(Y_g;M)$.

\begin{theorem}\label{thm:detect}
For every $m\ge1$ there is a $g_0(m)$ such that for $g\ge g_0(m)$
and every $M$ as above, restriction
\[
 \iota_g^*:\mathcal C_g^m(M)\longrightarrow
                 H^{2m}(\mathcal X_g;\iota_g^*M)
\]
is injective. For $g\ge\max(4,m)$ it suffices that
$\tau_g^*:S^{4m}\to H^{4m}(\mathcal X_g)$ be injective.
Every uniform threshold satisfies
$g_0(m)\ge\max\{4,2\lfloor m/2\rfloor\}$ for $m\ge2$.
\end{theorem}

\subsection*{Proof strategy}
Let $A_g$ be the union of the components of the space of
boundary-fixing homotopy automorphisms represented by block
diffeomorphisms. Write $\mathcal F_g$ for the homotopy fibre of the
forgetful map $Y_g\to BA_g$. The main difficulty in dimension four
is to prove that $\mathcal F_g$ is simply connected.

The referee of \cite{BM20} suggested combining stable surgery
\cite{FQ80} with the stable comparison of \cite[Theorem~1.5]{GRW17}.
We work at finite genus using block structures \cite[pp.~33--35]{BM13}
and Krannich's stable block derivative \cite[\S\S1.9, 2]{Kra22}.
The comparison in \cite[Proposition~2.6.4]{BS25} requires dimension
at least six.

In \cref{sec:comparison} we fix the base map on the boundary and the
bundle lift over a boundary disk. This removes the top summand of the
rational normal invariant. For $\pi_1\mathcal F_g$ we distinguish
product sources from arbitrary sources \cite[pp.~1516--1518]{KK24}.
The five-dimensional relative structure set has a single element.
We detect the basepoint on a six-dimensional equivalence cobordism,
so we need no product theorem for arbitrary five-dimensional
$s$-cobordisms.

For $k\ge2$ we cap each marked source with a fixed complement.
This gives the integral isomorphism of \cref{prop:comparison},
\[
 \pi_k\mathcal F_g\cong\Theta_{k+4}\oplus H^2(W_g;\pi_{k+2}(G/O)).
\]
Here $\Theta_{k+4}$ is the group of oriented homotopy spheres.
The splitting depends on the choice of a cap.

Relative Pontryagin classes separate the bundle coordinates
(\cref{sec:eval}). Thus the arithmetic model in \cref{sec:arithmetic}
uses the gluing theorem of Berglund and Stoll \cite[\S4.7]{BS25}
only for homotopy automorphisms. In \cref{sec:ring} we combine
constant-coefficient stability with the graph calculation to prove
\cref{thm:main}.

To compute smooth restriction we need explicit representatives.
In \cref{sec:lifts} the length filtration on the universal cover
identifies the selected classes modulo the Borel ideal. A Whitehead
square fixes the factor of two at a trivalent vertex, and relative
$p_1$ fixes the class at a univalent vertex. Associativity gives the
graph relations. In \cref{sec:smooth} we cap the smooth family,
evaluate each connected graph and classify the lifts.

In \cref{sec:algebra} the same invariant theory gives stability
with Schur functor coefficients. Parity determines the ranges in
\cref{thm:basechange}, and counting tensor slots gives the threshold
in \cref{thm:power}. We compute the relations among contractions in
\cref{sec:finite} and use them in \cref{sec:detect} to bound the
detection threshold from below. Pairing graphs with free ends proves
eventual injectivity. We close with the \hyperref[sec:surfaces]{surface case}.

\section{The geometric comparison}\label{sec:comparison}

The block derivative compares two fibrations over $BA_g$.
We compute $\pi_*\mathcal F_g$ by relative surgery on parameter disks,
treating $\pi_1$ separately in \cref{lem:pi-one}. The calculation is
integral until the passage to rational homology in \cref{prop:comparison}.

\subsection{The block derivative and its target}\label{sec:target}

Fix $W=W_g$ and a closed three-disk $P_g\subset\partial W$. Put
\[
 \mathcal A_g=\hAut_{\partial}(W),\qquad
 E_g=\pi_0\mathcal A_g,\qquad
 J_g=\operatorname{im}(\pi_0G_g\longrightarrow E_g).
\]
Here the homotopy automorphisms fix the entire boundary pointwise.
Let $A_g\subset\mathcal A_g$ be the union of the components indexed by $J_g$.
The two-index notation $A_{n,s}$ refers to graph groups.
Write $\rho_g:Y_g\to BA_g$ for the forgetful map constructed below and put
\[
 \mathcal F_g=\hofib(\rho_g),\qquad
 C_g=W/P_g,\qquad K_g=\Map_*(C_g,BSO)_0 .
\]
The subscript $0$ selects the component of the constant map.
By the definition of $J_g$, $\mathcal F_g$ is connected.

Since $W\simeq\bigvee^{2g}S^2$, the second Stiefel--Whitney class classifies
oriented stable bundles on $W$. The intersection form is even, so
$w_2(TW)=0$. Choose an oriented stable framing of $TW$. The monoid $A_g$
acts on the right on $K_g$ by precomposition, since its elements fix $P_g$.
Form the two-sided bar construction
\begin{equation}\label{eq:bar}
 T_g=B(K_g,A_g,*)\xrightarrow{\ \pi\ } BA_g .
\end{equation}
The constant map gives a section, and the homotopy fibre is $K_g$ because
$A_g$ is grouplike. We use derived bars as in \cite[\S2.5]{BS25} and the
convention of \cite[Definition~2.5.2]{BS25}. With $ab=a\circ b$, the edge
$e_a$ followed by $e_b$ represents $e_{ab}$. Forward transport along $e_a$
in \eqref{eq:bar} is $R_a(u)=u\circ a$. Our left action on homotopy groups
uses inverse transport, so $a$ acts on $\pi_kK_g$ by $(R_a)_*^{-1}$.

\paragraph{Stable bundle maps in a framing.}

Let $L=\mathrm{GL}^+_\infty(\R)$, so that $BL\simeq BSO$. For compact
parameter spaces we may work at finite stages. For $Q=\partial W$ or $P_g$,
write $\mathcal G_Q=\Map_Q(W,L)$ for the maps equal to $1$ on $Q$.
In the chosen framing a stable bundle map covering $a\in A_g$ and fixed
over $Q$ is specified by its matrix $u\in\mathcal G_Q$. The resulting
monoid $\widehat A_Q$ has multiplication
\[
 (a,u)(b,v)=(ab,(u\circ b)v).
\]
In both cases the base maps fix all of $\partial W$. Projection to $A_g$
has fibre $\mathcal G_Q$ and section $a\mapsto(a,1)$. Both monoids are
grouplike, so the homotopy fibre of $B\widehat A_Q\to BA_g$ is
$B\mathcal G_Q$. Indeed, the section makes this fibre connected and the
loop of the fibre comparison is an equivalence.

Let $Z_Q=\Map_Q(W,EL)$, with the value on $Q$ prescribed to be a fixed
lift of the basepoint of $BL$. The space $Z_Q$ is weakly contractible.
By relative homotopy lifting for the cofibration $Q\subset W$, projection
induces a Serre fibration
\[
 Z_Q\longrightarrow K_Q=\Map_*(W/Q,BL)_0 .
\]
Based nullhomotopies give lifts, and the division map of the principal
$L$-bundle $EL\to BL$ makes each fibre a $\mathcal G_Q$-torsor.
The action $z\cdot(a,u)=(z\circ a)u$ gives a zigzag over $BA_g$,
\begin{equation}\label{eq:framed-bars}
 B\widehat A_Q\longleftarrow B(Z_Q,\widehat A_Q,*)
             \longrightarrow B(K_Q,A_g,*).
\end{equation}

To check that both arrows are equivalences, abbreviate
$U=\mathcal G_Q$, $Z=Z_Q$ and $K=K_Q$. Weak contractibility of $Z$ gives the
left equivalence and $B(Z,U,*)\simeq BU$, so $B(Z,U,*)$ models the
homotopy fibre of the middle term over $BA_g$. On fibres the right
arrow is the bottom map of the square
\[
 \begin{array}{ccc}
 B(Z,U,U)&\longrightarrow& Z\\
 \big\downarrow&&\big\downarrow\\
 B(Z,U,*)&\longrightarrow& K .
 \end{array}
\]
In singular simplicial sets this is a pullback of principal $U$-bundles.
The upper map sends $(z,u_1,\ldots,u_p,h)$ to $zu_1\cdots u_ph$.
The left projection forgets $h$, which the torsor property recovers
uniquely from the remaining entries and the image in $Z$. This projection
is also pulled back from $B(*,U,U)\to BU$. Both total spaces in the
square are weakly contractible and the map on fibres is an isomorphism.
This proves the bottom equivalence and hence the right equivalence
in \eqref{eq:framed-bars}.

In particular the two descriptions give the same clutching class.
Lift a based map $S^k\to K_Q$ on the hemispheres to maps $z_\pm$ into
$Z_Q$. Choose both to take the value of the prescribed constant lift
at the equatorial basepoint. Write $z_+=z_-u$ on the
equator. Evaluating $u$ at $w\in W$ gives the transition matrix of the
adjoint bundle relative to $(S^k\times Q)\cup(*\times W)$.
All these comparisons commute with relaxing the condition on the
bundle from $\partial W$ to $P_g$.

We now construct the block derivative over $BA_g$.
For semisimplicial monoids we realize the degreewise bars
\cite[\S1.1]{Kra22}. The inclusion of parameter-preserving homotopy
equivalences into block homotopy equivalences is a weak equivalence
\cite[\S1.5]{Kra22}. Restricting to the components indexed by $J_g$
and inverting this comparison after forgetting smooth structure defines
$\rho_g:Y_g\to BA_g$ in the homotopy category.

Differentiate a block diffeomorphism on $T\Delta^p\oplus TW$ and
stabilize, keeping the bundle fixed over $\Delta^p\times\partial W$.
The chain rule gives multiplicativity. The parameter collars split off
a normal line with identity action, so differentiation commutes with
the tangential face operations. To compare with the ordinary model,
start with parameter-preserving stable lifts and adjoin the identity on
$T\Delta^p$. Then include parameter-preserving tangential lifts into
block tangential lifts. Both maps are weak equivalences over the
corresponding base models, using a finite triangulation of the
compact smooth pair $(W,\partial W)$
\cite[\S1.9 and Lemmas~A.3--A.4]{Kra22}. We take preimages of the chosen
base components throughout. The stable models are Kan
\cite[Corollary~A.2]{Kra22} and are grouplike by comparison with the
ordinary framed model. The product comparison of \cite[\S1.1]{Kra22}
then gives weak equivalences in each bar degree.

In the ordinary model relax the bundle condition to $P_g$ and apply
\eqref{eq:framed-bars}. Take homotopy fibres over the distinguished
vertex before inverting the weak equivalences. The resulting pointed
zigzag determines both vertical maps in the diagram of fibre sequences
\begin{equation}\label{eq:delta}
 \begin{array}{ccccc}
 \mathcal F_g &\xrightarrow{\ i\ }&Y_g&\xrightarrow{\ \rho_g\ }&BA_g\\
 \big\downarrow\mathrlap{\scriptstyle\delta_g}&&
 \big\downarrow\mathrlap{\scriptstyle D_g}&&\Vert\\
 K_g&\longrightarrow&T_g&\xrightarrow{\ \pi\ }&BA_g .
 \end{array}
\end{equation}
We base $K_g$ at the constant map.

\subsection{Relative structures on parameter disks}\label{sec:surgery}

For $k\geq 1$ set $X_k=\Delta^k\times W$ and $m=k+4$. We use product
collars on the faces and round the corners for surgery, fixing the entire
boundary. We transport continuous maps by a rounding homeomorphism,
smooth with smooth inverse off the corner strata. Each $X_k$ is simply
connected. A structure in $\Srel(X_k)$
is a simple homotopy equivalence $f:N\to X_k$ whose boundary restriction
is a diffeomorphism, modulo marked relative $s$-cobordism.
Such an equivalence cobordism has dimension $m+1\geq 6$. By the relative
$s$-cobordism theorem, equivalent sources are therefore diffeomorphic
respecting the boundary markings, and after this identification the
maps are homotopic relative to the boundary.

Take face zero as outgoing and write $\Lambda^k_0$ for the complementary
horn. A \emph{normalized representative} is a self-homotopy equivalence
of $X_k$ fixing
\[
 (\Lambda^k_0\times W)\cup(\Delta^k\times\partial W)
\]
pointwise, whose outgoing map $b$ is a collared block diffeomorphism
equal to the identity near $\partial(\Delta^{k-1}\times W)$. For $k=1$
this means $b\in\Diff_\partial(W)$. The boundary marking is the identity
near the corners, so we may transport the map by a rounding homeomorphism
supported there. Let $\mathcal P_k\subseteq\Srel(X_k)$ consist of the
structures admitting such representatives.

\begin{lemma}\label{lem:structures}
For $k\geq 1$ there is a pointed surjection
$p_k:\mathcal P_k\twoheadrightarrow\pi_k\mathcal F_g$.
For $k\geq 2$ this is a bijection and $\mathcal P_k=\Srel(X_k)$.
\end{lemma}

\begin{proof}
Let $\mathcal M_\bullet$ be the semisimplicial set of block homotopy
equivalences in the components indexed by $J_g$. A $p$-simplex is a
continuous map of $\Delta^p\times W$ fixing $\Delta^p\times\partial W$
pointwise and preserving each parameter face by a homotopy equivalence.
Write $\mathcal D_\bullet$ for the smooth block diffeomorphisms that
are products in the parameter collars and fix a neighbourhood of
$\Delta^p\times\partial W$. Both semisimplicial sets are Kan
\cite[\S\S1.4--1.5]{Kra22}. On the subcomplex of identity simplices use
the unique degeneracies. Extend them first to $\mathcal D_\bullet$ and
then to $\mathcal M_\bullet$ by \cite[Theorem~2.1 and Addendum~2.2]{Ste18}
with terminal target.

\emph{Relative representatives.}
For $N_\bullet=\mathcal M_\bullet$ or $\mathcal D_\bullet$, the right
regular bar $B(N_\bullet,N_\bullet,*)$ has contractible realization.
Since $N_\bullet$ is grouplike, this gives a natural equivalence
$|N_\bullet|\simeq\Omega|BN_\bullet|$
\cite[Lemma~1.1 and Remark~1.2]{Kra22}. The path model for the looped
homotopy fibre identifies
\[
 \pi_k\mathcal F_g\cong
 \pi_k\bigl(|\mathcal M_\bullet|,|\mathcal D_\bullet|,\id\bigr).
\]
In degree one we use only the pointed set of paths from the unit to
$|\mathcal D_\bullet|$ up to relative homotopy.

In each thick realization collapse the subcomplex of units. This is a
contractible CW subcomplex, being the thick realization of the simplicial
point. A face labelled by a unit now gives a constant map. The weak
equivalences to ordinary realizations factor through these quotients.
Do the same for degreewise products. Projections and multiplication
descend because they preserve units. The comparison to the product of
realizations remains a weak equivalence \cite[\S1.1]{Kra22}. In
particular, multiplication of cycles represents addition on positive
homotopy groups. Indeed, the two axes $b\mapsto(b,1)$ and $c\mapsto(1,c)$
split the projections, and multiplication restricts to the identity on
each axis. This argument requires no compatibility of multiplication
with the auxiliary degeneracies.

Put $D=\Delta^k/\Lambda^k_0$ and $S=\partial\Delta^k/\Lambda^k_0$.
The relative classes are the components of the simplicial pullback
\[
 \Map_*(D,\mathcal M_\bullet)
 \mathop{\times}_{\Map_*(S,\mathcal M_\bullet)}
 \Map_*(S,\mathcal D_\bullet).
\]
Indeed, restriction along $S\hookrightarrow D$ is a Kan fibration on
the first mapping space. Thus the pullback computes the homotopy
pullback, and the realization--singular comparison applies
\cite[Theorem~16.6]{May67}. In degree one this also follows directly
from the fundamental groupoids. Choose a vertex $c$ in each component
of $\mathcal D_\bullet$ meeting the identity component of
$\mathcal M_\bullet$. For this component take the path classes from
$\id$ to $c$ in $\mathcal M_\bullet$ modulo concatenation at $c$ with
loops in $\mathcal D_\bullet$. Realization induces equivalences on the
two fundamental groupoids and hence preserves this description.

A vertex of the pullback gives a single simplex
\[
 f\in\mathcal M_k,\qquad d_i f=\id\quad(1\leq i\leq k),\qquad
 d_0 f\in\mathcal D_{k-1}.
\]
Every face of $d_0 f$ is a unit, so the outgoing map is the identity on
collars of those faces. Thus $f$ is normalized. Conversely a normalized
representative gives such a vertex. It remains to see that its relative
class depends only on its marked structure.

\emph{Independence of representatives.}
Suppose $f_0$ and $f_1$ represent the same structure. After rounding,
there is a diffeomorphism $h$ of their sources and a homotopy
$f_0\simeq f_1h$ relative to $\partial X_k$. The boundary value of $h$ is
\[
 h|_{\partial X_k}=(f_1|_{\partial X_k})^{-1}f_0|_{\partial X_k}.
\]
Round away from the supports of both outgoing maps. Near these supports
use the face collar $c_0\times\id_W$ of \cite[\S1.3]{Kra22}, extended
to a collar of the rounded boundary. Isotope $h$ relative to the
boundary to be a product on this collar. Then $h$ is the identity near
the rounded corners. Undoing the rounding gives $h\in\mathcal D_k$
equal to the identity near the horn and the manifold boundary.

Consider the projection of pairs
\[
 (\mathcal M_\bullet\times\mathcal D_\bullet,
   \mathcal D_\bullet\times\mathcal D_\bullet)
 \longrightarrow(\mathcal M_\bullet,\mathcal D_\bullet).
\]
After the collapse of units, projection induces a bijection on relative
classes by the product comparison, since the second factor is the pair
$(|\mathcal D_\bullet|,|\mathcal D_\bullet|)$. The section adjoining
the unit induces the inverse bijection. Hence $(f_1,h)$ and $(f_1,1)$
represent the same relative class. Multiplication gives $[f_1h]=[f_1]$.

To compare $f_0$ and $f_1h$, put them on faces zero and one of
$\Delta^{k+1}\times W$. They agree on their common outgoing face.
Prescribe the identity on the other parameter faces and the manifold
boundary. For a homotopy $H_t$ from $f_0$ to $f_1h$ relative to
$\partial X_k$, use the affine fold that identifies vertices zero and one.
At $(v,x)\in\Delta^{k+1}\times W$ take the $W$-coordinate to be
\[
 \pr_W H_{v_0/(v_0+v_1)}
       \bigl((v_0+v_1,v_2,\ldots,v_{k+1}),x\bigr).
\]
This extends continuously over $v_0+v_1=0$ since $H_t$ is fixed there.
Extend the prescribed simplex coordinate by convexity. The resulting
map and all its face restrictions are homotopy equivalences, as one sees
by restricting to a vertex times $W$. In the realization of this simplex
interpolate linearly between the first two face inclusions. The common
outgoing face stays fixed, and every other face stays in a unit face.
This gives $[f_0]=[f_1h]$, proving that the assignment of the relative
class defines the claimed pointed surjection $p_k$.

\emph{Injectivity for $k\ge2$.}
Suppose $f_0$ and $f_1$ represent the same relative class. The simplicial
pullback above is Kan, so a single edge joins them. We use this edge
to deform the second copy of $f_0$ in the boundary of $s_1f_0$ to $f_1$.
More precisely, vary face two along the edge, keeping face one equal
to $f_0$ and each face $j\ge3$ equal to the unit. The restrictions to
the boundary of face zero now prescribe a homotopy in $\mathcal D_\bullet$.
Its initial filling is $s_0 b_0$, where $b_i=d_0f_i$. Extend the homotopy
over face zero and then over the full simplex in $\mathcal M_\bullet$,
using the Kan restriction fibrations. The resulting simplex $\Theta$
has faces $(H,f_0,f_1,1,\ldots,1)$ with $H\in\mathcal D_k$.

Fill the horn in $\mathcal D_\bullet$ missing face two, prescribing
$H^{-1}(s_0b_0)$ on face zero and the unit on the other given faces.
Indeed $d_0H=b_0$, $d_1H=b_1$ and $d_jH=1$ for $j\ge2$, so the
prescriptions agree. Write $h$ for face two of the filler. Then
$d_0h=b_1^{-1}b_0$ and $d_ih=1$ for $i>0$. Multiplying $\Theta$ on
the right by this filler gives faces
\[
 (s_0b_0,f_0,f_1h,1,\ldots,1).
\]
Interpolate linearly between the inclusions of faces one and two and
take the $W$-coordinate. This gives a homotopy from $\pr_W f_0$ to
$\pr_W f_1h$. The same interpolation in $s_1 f_0$ gives a loop at
$\pr_W f_0$. To compare their boundary traces, write $t=(t_0,\ldots,t_k)$
for coordinates on the source simplex. On $t_0=0$ both interpolations
lie in face zero, where both simplices restrict to $s_0b_0$. On
$t_1=0$ the two face inclusions coincide in the intersection of
faces one and two, where both simplices restrict to the same map.
For $t_i=0$ with $i\ge2$ the interpolation lies in the unit face
$i+1$. Both homotopies fix the manifold boundary. Thus the traces
agree on all of $\partial X_k$. Prepend the reverse loop. The resulting boundary
trace contracts by backtracking, so homotopy extension relative to
both ends gives a homotopy fixed on the boundary. The simplex
coordinates interpolate by convexity relative to the boundary. Thus
$f_0\simeq f_1h$ relative to $\partial X_k$, proving injectivity.

\emph{Product sources for $k\ge2$.}
Inside the outgoing face times $W$ choose a compact core $E$ by
shrinking collars and rounding corners. Put $U=\partial X_k\setminus
\operatorname{int}E$. The inclusion $E\subset X_k$ is a homotopy
equivalence. Up to a collar $U$ is the union of $\Lambda^k_0\times W$
and $\Delta^k\times\partial W$. Retracting the simplex onto the horn
shows that $U\subset X_k$ is also a homotopy equivalence. Thus $X_k$
is an $h$-cobordism on $U$ with ends meeting along their common
boundary. For any structure $f:N\to X_k$ the boundary marking makes
$N$ another such cobordism, since both end inclusions become homotopy
equivalences after applying $f$. As $\dim U=k+3\ge5$ and $\pi_1U=0$,
both cobordisms are trivial \cite[Introduction, pp.~1--2]{WJR}.
This gives a diffeomorphism $h:X_k\to N$ with $fh|_U=\id$.
We can use a smaller core in the interior of $E$ throughout this
argument. The outgoing marking is then supported in $\operatorname{int}E$.
Undoing the rounding gives a normalized representative.
\end{proof}

\subsection{The five-dimensional structure set}\label{sec:five}

In dimension five every cap is standard. We compute the structures
with standard cap for all $k\ge1$. In higher dimensions the cap
accounts for the homotopy sphere summand in the fibre groups.

Write $X=X_k$, $d=k+2$, $m=k+4$ and put
\[
 L_P=(\partial\Delta^k\times W)\cup(\Delta^k\times P_g).
\]
Let $\eta:\Srel(X)\to[X/\partial X,G/O]_*$ be the smooth normal
invariant, where $G/O$ is the homotopy fibre of the map from stable
vector bundles to stable spherical fibrations. Write $q_P$ for pullback
by $X/L_P\to X/\partial X$. The top cell of $W/\partial W$ attaches
by a sum of Whitehead products, which vanish after one suspension.
Consequently
\begin{equation}\label{eq:susp}
 X/\partial X\simeq\Sigma^k(W/\partial W)
 \simeq\left(\bigvee^{2g}S^d\right)\vee S^m,\qquad
 X/L_P=S^k\wedge C_g\simeq\bigvee^{2g}S^d .
\end{equation}

\paragraph{Capping a marked source.}
Embed the rounded $X$ as a domain in $S^m$. For this, the hypersurface
$\|u\|=\|v\|$ in $S^5\subset\R^3\oplus\R^3$ is $S^2\times S^2$.
Taking embedded connected sums and removing a disk embeds $W$ in
$S^5$ with trivial normal line. For $k=1$ take a rounded tubular
neighbourhood. For $k\ge2$ use an equatorial $S^5\subset S^{m-1}$.
There $W$ has trivial normal bundle of rank $k-1$. Together with a
collar of $S^{m-1}$ into the lower hemisphere of $S^m$ this gives a
normal half-space in which to place $\Delta^k$ with face zero on
the equator. Preserve the core $E$ when rounding, so that the
outgoing supports in \cref{lem:structures} lie in this equatorial patch.

Let $T=D^{m+1}$ and $B'=\partial T\setminus\operatorname{int}X$.
To $s=[f:N\to X]$ associate the cap
\[
 \Sigma(s)=N\cup_{f|_{\partial N}} B'.
\]
The map $f\cup\id_{B'}$ is a homotopy equivalence onto $S^m$ by
gluing along cofibrations. Orient the source by this equivalence.
Equivalent structures give oriented diffeomorphic caps, so this
defines a map to the group $\Theta_m$ of oriented homotopy spheres.

We claim that restriction of the normal invariant gives a bijection
\begin{equation}\label{eq:surgery}
 q_P\eta:\{s\in\Srel(X)\mid\Sigma(s)\cong S^m\}
            \xrightarrow{\ \cong\ }[X/L_P,G/O]_* .
\end{equation}
Consider the triad $(T;X,B')$ with $B'$ fixed and $X$ free.
Its normal invariant is a bijection
$\mathcal S^s(T,B')\to[T/B',G/O]_*$.
Indeed, $\pi_1X\to\pi_1T$ is an isomorphism, so the relative surgery
groups in dimensions $m+1$ and $m+2$ vanish. These are respectively
the obstruction and the group acting on the fibres of the normal
invariant \cite[Corollary~3.1.1, Theorems~10.3--10.5 and Lemma~10.6]{WallS}.
Here $n=2$ in Wall's notation and the relative dimension hypothesis
is $\dim T\ge n+4=6$.

Restriction of triad structures to $X$ has image precisely the
structures with standard cap. Indeed, the source over $T$ is contractible.
Removing an interior disk gives a simply connected $h$-cobordism of
dimension at least six between its boundary, which is the cap, and
$S^m$. Conversely, fill a standard cap by a disk and extend
$f\cup\id_{B'}$ over the disk to $T$. The result is a simple
homotopy equivalence of triads.

The composite
\[
 c:X/L_P\longrightarrow X/\partial X=\partial T/B'
             \longrightarrow T/B'
\]
is a homotopy equivalence. The first map induces an isomorphism on
$H_d(-;\Z)$ by the triple $(W,\partial W,P_g)$. The second attaches
an $(m+1)$-cell by the collapse of $B'$, which has degree one on top
homology. Thus \eqref{eq:susp} shows that $c$ is a homology
equivalence between simply connected spaces. Restriction of the
normal reduction to $X$ splits off the collar normal. It follows that
$q_P\eta$ after restriction of structures is $c^*$ applied to the
triad invariant. Since the latter composite is bijective and the
restriction has the specified image, \eqref{eq:surgery} follows.

\begin{lemma}\label{lem:pi-one}
The fibre $\mathcal F_g$ is simply connected.
\end{lemma}

\begin{proof}
For $k=1$ all caps are standard since $\Theta_5=0$
\cite[pp.~504, 512 and Lemma~7.2]{KM63}. The stable $J$-homomorphism
surjects onto $\pi_3^s$ \cite[p.~512]{KM63}. Bott periodicity and
the homotopy sequence therefore give $\pi_3(G/O)=0$. By
\eqref{eq:susp} and \eqref{eq:surgery} the full structure set
$\Srel(X_1)$ is a singleton. Its subset $\mathcal P_1$ contains the
identity and hence is also a singleton. Now \cref{lem:structures}
gives $\pi_1\mathcal F_g=0$. The representatives in $\mathcal P_1$ already
have product source \cite[p.~1517]{KK24}. We need the product
structure only on the six-dimensional equivalence cobordism.
\end{proof}

\subsection{The derivative and the normal invariant}\label{sec:derivative}

Keep $X=X_k$ and $L_P$ as above, with $k\ge2$, and set
$R_P=(\Lambda^k_0\times W)\cup(\Delta^k\times P_g)$.
Restricting a boundary trivialization gives a homomorphism
\[
 r_P:\KO^0(X,\partial X)\longrightarrow\KO^0(X,L_P)
     =\widetilde{\KO}^0(S^k\wedge C_g)=\pi_kK_g .
\]
The smash product is simply connected, so we may use $BSO$ as the
representing space here. Let $j:G/O\to BO$ forget the spherical
trivialization.

\paragraph{The derivative of a cycle.}
Let $\kappa:K_g\to T_g$ be the fibre inclusion and $\sigma:BA_g\to T_g$
the constant section in \eqref{eq:bar}. Define
$\chi_k:\pi_kY_g\to\pi_kK_g$ by
\begin{equation}\label{eq:cycle-derivative}
 \kappa_*\chi_k=(D_g)_*-\sigma_*(\rho_g)_* .
\end{equation}
Indeed, the section makes $\kappa_*$ injective with image $\ker\pi_*$.
Thus $\chi_k$ is a homomorphism, and \eqref{eq:delta} gives
$\chi_k i_*=(\delta_g)_*$ integrally. By \cref{lem:pi-one} and
$\pi_1K_g=0$ (since $\pi_3BSO=0$), both total spaces have fundamental
group $J_g$. The maps are $J_g$-equivariant by naturality of transport.

Write $p=k-1$, $Z=\Delta^p\times W$ for the outgoing face and
$B=(\partial\Delta^p\times W)\cup(\Delta^p\times P_g)$.
Retraction onto the horn makes $R_P\hookrightarrow X$ a homotopy
equivalence. Since $Z/B=L_P/R_P$, the triple gives an isomorphism
\[
 \partial_P:\KO^{-1}(Z,B)\xrightarrow{\ \cong\ }\KO^0(X,L_P).
\]
It takes a matrix to the transition obtained by extending it by
the identity over $R_P$.

\paragraph{A section on blocks.}
Fix stable coordinates $E_w:T_wW\oplus\R^\ell\to\R^{4+\ell}$.
Reserve one further line, stabilizing on the right thereafter.
In simplex dimension $a$ identify $T_t\Delta^a$ with
$\ker(\sum:\R^{a+1}\to\R)$. At $x=(t,w)$ take the coordinates
\[
 R_t(v,z)=v-\frac{\langle v,t\rangle}{\langle t,t\rangle}t+zt,
 \qquad \Phi_x(v,\xi,z)=(R_t(v,z),E_w\xi).
\]
Projection to $t^\perp$ is invertible on $T_t\Delta^a$ since
$\sum t_i=1$. On the face $t_i=0$ the collar normal $e_i-t$ maps
to $e_i$. Deleting coordinate $i$ gives the same formula on that face.

For a block homotopy equivalence $h$ use the lift
$h_x^0=\Phi_{h(x)}^{-1}\Phi_x$. This is fixed over the manifold
boundary and satisfies the tangential face conditions
\cite[\S1.6.1, (4)]{Kra22}. The lifts respect faces and composition,
giving a section of semisimplicial monoids. On parameter-preserving
maps the section is the stabilization of $(h,1)$. Since this lift
fixes the constant element of $Z_Q$, the section corresponds to
$\sigma$ under \eqref{eq:framed-bars}.

Let $b$ be a cycle representing a class in $\pi_p G_g\cong\pi_kY_g$.
It has unit faces and equals the identity near $\partial Z$.
Its stabilized derivative factors as $Db=b^0 A_b$, where $A_b$
covers the identity and in the coordinates above has matrix
\[
 J_b(x)=\Phi_{b(x)}(D_xb\oplus 1)\Phi_x^{-1}.
\]
The two-axis argument in \cref{lem:structures} shows that $A_b$
represents the difference in \eqref{eq:cycle-derivative} in the
tangential model.

\paragraph{Returning to ordinary lifts.}
To exhibit inverse stabilization on this cycle take, in dimension $p+1$,
\[
 r=(t_0+t_1,t_2,\ldots,t_{p+1}),\qquad u=t_0/(t_0+t_1).
\]
In the frame $\Phi$ fix $e_0$ and let $J_b(r,w)$ act on
$e_0^\perp\oplus\R^{4+\ell}$, with $e_0^\perp\subset\R^{p+2}$.
Add a new $\R^{p+1}$ on the right. Conjugate by rotation through
$\pi u/2$ from $e_0^\perp$ to this new summand, fixing the other
coordinates. The resulting matrix extends by the identity near
$t_0+t_1=0$ because $b$ is the identity near $\partial Z$.

On face zero, removing the normal gives $A_b$ after stabilization.
On face one all parameter coordinates are fixed, and $J_b$ acts on
the new summand and the framed bundle over $W$. All remaining faces
and the manifold boundary carry the identity. These conditions define
a tangential simplex over the identity. Its boundary identifies the
two cycles after collapsing units. A fixed coordinate permutation does
not affect the stable matrix class, since one more line allows the
conjugating matrix to have positive determinant and hence to be joined
to the identity.

After relaxing the boundary condition to $P_g$, the ordinary gauge
cycle clutches along $J_b$ by \eqref{eq:framed-bars}. The quotient
pair $(X/R_P,L_P/R_P)$ is
$(\Delta^k/\Lambda^k_0,\partial\Delta^k/\Lambda^k_0)\wedge C_g$.
Its connecting map is the suspension isomorphism. Consequently
$\chi_k[b]=\pm\partial_P[J_b]$, with sign determined only by the
loop and suspension conventions.

\begin{lemma}\label{lem:derivative}
For $k\geq 2$ and $s\in\Srel(X)$ one has
\begin{equation}\label{eq:normal-derivative}
 \chi_k i_*p_k(s)=\epsilon_k\,r_Pj_*\eta(s)
          \qquad\text{in }\KO^0(X,L_P).
\end{equation}
The sign $\epsilon_k\in\{1,-1\}$ depends only on boundary and
suspension conventions.
\end{lemma}

\begin{proof}
Choose a normalized representative $f$ and put $\bar b=f|_{\partial X}$
and $b=\bar b|_Z$. The boundary of the relative simplex represents
$i_*p_k(s)$ by $b$ up to sign. Choose the representative with support
of $b$ in $\operatorname{int} E$ as in \cref{lem:structures}. Use
$\Phi$ in simplex dimension $k$ on $E$, where it splits off $e_0$
as collar normal. The frame extends stably to the rounded $X$ since
$E\hookrightarrow X$ is a cofibration and a homotopy equivalence.
We differentiate only $\bar b$, extending its differential
by the identity on the collar normal. With the source bundle listed
first the relative difference triple is
\[
 a(f)=[TX,f^*TX,D\bar b]\in\KO^0(X,\partial X).
\]
In the extended frames its transition is $1\oplus J_b$ on $E$ and
the identity elsewhere. Hence $r_Pa(f)=\pm\partial_P[J_b]$.

Identify the boundaries via $\bar b^{-1}$. As both boundary inclusions
are cofibrations, $f$ admits a homotopy inverse extending $\bar b^{-1}$
with inverse homotopies relative to the boundary. The underlying bundle
difference of $\eta(s)$ is the source normal bundle pulled back by this
inverse minus the target normal bundle
\cite[pp.~113--114]{WallS}, \cite[p.~1517, property~(c)]{KK24}.
Pulling back by $f$ gives $\nu_X\oplus f^*TX$ with boundary
trivialization
\[
 \nu_X\oplus f^*TX
   \xrightarrow{\ \id\oplus(D\bar b)^{-1}\ }
 \nu_X\oplus TX\xrightarrow{\ \cong\ }\eps^N .
\]
The relative homotopies preserve this trivialization, so
$f^*j_*\eta(s)=-a(f)$. To see that $f=(u,v)$ is homotopic to the identity as a map of pairs,
first interpolate $u(t,w)$ linearly to $t$. Next use
\[
 (t,w)\longmapsto \bigl(t,v((1-r)t+rt_*,w)\bigr),\qquad 0\le r\le1,
\]
where $t_*$ is a horn vertex fixed together with its copy of $W$.
Both homotopies preserve parameter faces and fix
$\Delta^k\times\partial W$. Thus $f^*=1$ on
$\KO^0(X,\partial X)$, proving \eqref{eq:normal-derivative}.
\end{proof}

\subsection{Proof of the geometric comparison}

Write $J_r^{\mathrm{st}}:\pi_r O\to\pi_r^s$ for the stable
$J$-homomorphism and $j_d:\pi_d(G/O)\to\pi_d BO=\pi_{d-1}O$
for the map induced by $j$.

\begin{proposition}\label{prop:comparison}
Let $k\ge2$, $d=k+2$ and $m=k+4$. There is a noncanonical
isomorphism of abelian groups
\[
 \pi_k\mathcal F_g\cong\Theta_m\oplus H^2(W;\pi_d(G/O)).
\]
Up to sign, $(\delta_g)_*=\chi_k i_*$ is projection onto the second
summand followed by $j_d$ on coefficients. In particular
\[
 \begin{aligned}
 \ker(\delta_g)_*&\cong\Theta_m\oplus
             H^2(W;\operatorname{coker}J_d^{\mathrm{st}}),\\
 \operatorname{im}(\delta_g)_*&= H^2(W;\ker J_{d-1}^{\mathrm{st}})
             \subseteq \pi_kK_g .
 \end{aligned}
\]
For $k=2$ it is injective with image $24\pi_2K_g$.
Rationally it induces a $J_g$-equivariant isomorphism
\[
 \pi_k\mathcal F_g\otimes\Q\xrightarrow{\ \cong\ }\pi_kK_g\otimes\Q
 \cong
 \begin{cases}
 H_g^\vee & k\equiv 2\pmod 4,\\
 0 & \text{otherwise}.
 \end{cases}
\]
In particular, there is a $J_g$-equivariant splitting
\begin{equation}\label{eq:splitpi}
 ((\rho_g)_*,\chi_k):\pi_kY_g\otimes\Q\xrightarrow{\ \cong\ }
    (\pi_kBA_g\otimes\Q)\oplus(\pi_kK_g\otimes\Q).
\end{equation}

The map $D_g:Y_g\to T_g$ induces isomorphisms on homology and
cohomology with every finite-dimensional rational local system pulled
back from $BA_g$. The comparison maps commute up to homotopy with
boundary connected sum and extension by the identity.
\end{proposition}

\begin{proof}
\emph{The integral group law.}
By \cref{lem:structures}, $p_k$ identifies $\Srel(X)$ with
$\pi_k\mathcal F_g$. Composition of normalized representatives
corresponds to addition. Indeed, the looped homotopy fibre description
identifies the relative group with $\pi_k\mathcal F_g$ as groups
for $k\ge2$, including $k=2$. The degreewise product of two copies
of the relative pair gives the direct product on relative groups.
Multiplication restricts to the identity on each axis, hence acts
as addition.

Consider $(\Sigma,q_P\eta)$ from \cref{sec:five}. For normalized
representatives the composition formula \cite[Lemma~3.3]{BM13} gives
\[
 \eta(f_1f_0)=(f_1^*)^{-1}\eta(f_0)+\eta(f_1).
\]
The homotopy of pairs in \cref{lem:derivative} gives $f_1^*=1$,
so $q_P\eta$ is additive.

For the cap choose the representatives with outgoing supports in
the fixed equatorial core. The gluing is unchanged outside this
core. Thus the cap is the union of two hemispheres glued by extending
the outgoing marking by the identity on the rest of the equator.
Use the same equatorial collar near both supports. The extensions
are supported in a common round disk in the equator. With a fixed
orientation convention, twisted gluing carries composition to connected
sum \cite[(2.1)]{CS}. Hence $\Sigma$ is additive. The same result
realizes any homotopy sphere by a twist supported in a small disk
inside the core. Extend that twist by the identity on the curved
face of an adjacent half-ball, cone the boundary homeomorphism to
an interior point and use the identity elsewhere. This gives a
normalized representative, proving surjectivity of $\Sigma$.

Now $q_P\eta$ is bijective on $\ker\Sigma$ by \eqref{eq:surgery}.
Thus $(\Sigma,q_P\eta)$ is a group isomorphism onto
$\Theta_m\oplus[X/L_P,G/O]_*$.
For $Z=G/O,BO$, evaluation on suspended two-spheres identifies
$[X/L_P,Z]_*$ naturally with $H^2(W;\pi_d Z)$ by \eqref{eq:susp}.
No equivariant choice of the cap is needed. By \cref{lem:derivative},
$(\delta_g)_*$ agrees up to sign with $j_*q_P\eta$.
The exact sequence of $O\to G\to G/O$ gives
\[
 \ker j_d=\operatorname{coker}J_d^{\mathrm{st}},\qquad
 \operatorname{im}j_d=\ker J_{d-1}^{\mathrm{st}} .
\]
This gives the stated kernel and image since $H_2(W;\Z)$ is free
and $H_1(W;\Z)=0$. For $k=2$ use $\pi_4^s=0$,
$|\operatorname{im}J_3^{\mathrm{st}}|=24$ and $\Theta_6=0$
\cite[p.~512 and Theorem~5.1]{KM63}. The lattice is measured in
Bott generators.

\emph{The rational comparison.}
The groups $\Theta_m$ and the positive stable stems are finite
\cite[Theorem~1.2 and proof of Theorem~4.1]{KM63}. The kernel and
cokernel of $(\delta_g)_*$ are thus finite. Bott periodicity gives
the rational formula, with the contragredient action on $H^2(W;\Q)$
by \cref{sec:target}. For $k=4i-2$ the identification is evaluation
of $p_i$ in $\widetilde H^{4i}(S^k\wedge C_g;\Q)\cong H^2(C_g;\Q)$.

In particular, $i_*$ is rationally injective for all $k\ge2$.
Exactness one degree lower gives rational surjectivity of $(\rho_g)_*$,
using \cref{lem:pi-one} for $k=2$. Since $\chi_k i_*=(\delta_g)_*$
is a rational isomorphism, this proves \eqref{eq:splitpi}.

\emph{Passage to the total spaces.}
Both fibres are simply connected by \cref{lem:pi-one} and the equality
$\pi_3(BSO)=0$. The rational Whitehead theorem gives an isomorphism
on fibre homology, natural as local systems over $BA_g$.
For a finite-dimensional rational local system $M$ on $BA_g$, tensor
the fibre homology systems with $M$ and compare the homology Serre
spectral sequences of \eqref{eq:delta}. This gives the assertion on
homology. Dualizing the result for $M^\vee$ gives the assertion on
cohomology.

\emph{Compatibility with gluing.}
Attach a boundary handle along smaller disks in the interiors of
$P_g$ and $P_h$. Round outwards inside the disks, keeping both blocks
embedded. Include the added region in the handle and choose $P_{g+h}$
on its band. Gluing maps in $A_g$ and $A_h$ by the identity on the
handle gives a map in $A_{g+h}$, since representatives from block
diffeomorphisms and the relative homotopies glue.

The attaching disks are contractible and $L$ is connected, so the stable
frames extend over the handle. Any two such frames on the sum are
homotopic since $[W_{g+h},L]=0$, also relatively for changes fixed
on a disk. Changing frame by $F$ sends a matrix $u(x)$ over a base
map $a$ to $F(ax)^{-1}u(x)F(x)$. A homotopy of frame changes preserves
the lift condition since $a$ fixes the entire boundary. Thus the
comparison is independent of frames up to homotopy.

With lifts fixed on the whole boundary, the maps and their differentials
extend by the identity on the handle. Differentiation, inclusion of
parameter-preserving lifts and adjoining the parameter identity commute
with gluing. After relaxation the original disks still suffice. In
\eqref{eq:framed-bars} extend maps to $EL$ by the chosen lift, maps to
$BL$ by the basepoint and gauges by $1$. Both arrows then commute
with gluing. This gives commuting zigzags for common choices of collars
and frames. Taking the second input to be the basepoint for $h=1$
gives stabilization.
\end{proof}

For example,
\[
 \pi_3\mathcal F_g\cong\Z/28,\qquad
 \pi_4\mathcal F_g\cong(\Z/2)^{2g+1}.
\]
Indeed, for $d=5,6$ Bott periodicity identifies $\pi_d(G/O)$
with $\pi_d^s$. These stems are $0,\Z/2$ respectively
\cite[p.~512]{KM63}, and $\Theta_7,\Theta_8$ are
$\Z/28,\Z/2$ \cite[(2.1) and Appendix~A]{CS}.

\section{Universal evaluation and the arithmetic model}\label{sec:arithmetic}

Universal evaluation separates the bundle coordinates from the
homotopy automorphisms. We model the latter by a relative Lie algebra
and track products and gluing in \cref{prop:model}.

\subsection{Universal evaluation and graded coefficients}\label{sec:eval}

The evaluation classes will later label the univalent vertices of graphs.
The quotient $W_g\to C_g=W_g/P_g$ identifies $H_2(C_g)$ with $H_g$.
Write $H_g$ also for the local system on $BA_g$ and its pullbacks.
Recall the projection $\pi:T_g\to BA_g$ in \eqref{eq:bar}. With
$H_g[e]$ denoting a copy of $H_g$ in degree $e$, put
\[
 S_g=\Sym\!\left(\bigoplus_{i\ge1} H_g[4i-2]\right)
     =\bigoplus_{q\ge0}S_g^q.
\]
This is a local system of graded algebras, of finite rank in each degree.

\begin{lemma}\label{lem:univ}
There are classes $u_{i,g}\in H^{4i-2}(T_g;\pi^*H_g^\vee)$, $i\ge1$,
whose fibre restrictions, paired with elements of $H_g$, identify
$S_g$ with $H^*(K_g)$ as local systems of algebras.
For boundary connected sum $\sigma_{g,h}:T_g\times T_h\to T_{g+h}$,
the decomposition $H_{g+h}=H_g\oplus H_h$ gives
\begin{equation}\label{eq:glueu}
 \sigma_{g,h}^*u_{i,g+h}=\pr_1^*u_{i,g}\oplus\pr_2^*u_{i,h}.
\end{equation}
\end{lemma}
\begin{proof}
Use the pointed family
\[
 p:U_g=B(K_g,A_g,C_g)\longrightarrow T_g
\]
with section $s$ at the basepoint of $C_g$. In the diagonal simplicial
model it is the pullback of $B(*,A_g,C_g)\to BA_g$. On homotopy fibres
the comparison is the identity of $C_g$, so this square is homotopy
cartesian \cite[Lemma~2.5.8]{BS25}. In particular, the reduced
cohomology of the fibre is $\pi^*H_g^\vee$ in degree two and vanishes
in all other degrees. To check the action, the right bar edge over
$a$ runs from $u$ to $R_a(u)=u\circ a$, and the left bar edge runs
from $ax$ to $x$. The corresponding maps on cohomology from target
to source are $R_a^*$ and $(a^*)^{-1}$, respectively.

The evaluation map
\[
 \ev:U_g\longrightarrow BSO,\qquad
 (u;a_1,\ldots,a_b;x)\longmapsto u(a_1\cdots a_b x)
\]
respects bar faces and degeneracies and is constant on the section.
For a local system $L$ on $T_g$, the relative Serre spectral sequence
of $(U_g,s(T_g))$ has just one row and gives a natural isomorphism
\[
 H^n(U_g,s(T_g);p^*L)\cong H^{n-2}(T_g;\pi^*H_g^\vee\otimes L).
\]
Equivalently, the section splits off the bottom row of the absolute
sequence, and the relative group is the kernel of $s^*$. Define
$u_{i,g}$ as the image of $\ev^*p_i$ for $L=\Q$.
The constant-map section of $\pi$ pulls $u_{i,g}$ back to zero,
since evaluation is constant over this section.

Over $K_g$ the pair is $(K_g\times C_g,K_g\times *)$. Pairing
$u_{i,g}|_{K_g}$ with $z\in H_g$ gives the slant product
$x_i(z)=\ev^*p_i/z$ on this fibre. The Pontryagin classes define a
rational equivalence $BSO\to\prod_{i\ge1}K(\Q,4i)$. Since
$C_g\simeq\bigvee^{2g}S^2$, each sphere contributes one factor
$(\Omega^2BSO)_0$ to $K_g$. Double cohomology suspension gives the
polynomial generators of these factors in degrees $4i-2$.
The formula $R_a^*x_i(z)=x_i(a_*z)$ verifies compatibility with
transport.

For gluing, collapse the handle and the two original marked disks
to obtain $c:C_{g+h}\to C_g\vee C_h$. This map is equivariant for
$A_g\times A_h$ acting by extension on the source. The corresponding
map on mapping spaces takes $(u,v)$ to $(u\vee v)c$. The common bar
\[
 B(K_g\times K_h,A_g\times A_h,C_{g+h})
\]
maps by gluing to $U_{g+h}$ and by $c$ to the bar with last variable
$C_g\vee C_h$. The two evaluations agree on this common domain.
On each wedge summand evaluation comes from the corresponding factor.
Since $c^*$ identifies $H^2(C_g)\oplus H^2(C_h)$ with $H^2(C_{g+h})$,
naturality of the relative isomorphism proves \eqref{eq:glueu}.
\end{proof}

\begin{proposition}\label{prop:eval}
For each finite-dimensional rational local system $M$ on $BA_g$ there
is a natural isomorphism
\begin{equation}\label{eq:leray}
 \Phi_g^M:\bigoplus_{a+q=n} H^a(BA_g;M\otimes S_g^q)
 \xrightarrow{\ \cong\ } H^n(T_g;\pi^*M).
\end{equation}
It respects products with coefficient pairings, hence is an algebra
isomorphism for $M=\Q$. Stabilization acts by pullback on the base
followed by the map of graded coefficients induced by the orthogonal
projection $H_{g+1}\to H_g$. Any further map of coefficient systems
is applied last.
\end{proposition}

\begin{proof}
For a finite multi-index $I=(r_i)$ with $\sum_i(4i-2)r_i=q$, let
$d_I:\bigotimes_i H_g^{\otimes r_i}\to S_g^q$ be multiplication into
the corresponding monomial summand. The dual of this summand embeds
as the tensors invariant under permutations of equal labels.
Averaging gives an equivariant retraction, hence a retraction on
cohomology with local coefficients. Since all $u_{i,g}$ have even
degree, their products with multiplicities $r_i$ are invariant under
these permutations. As $I$ varies, the products therefore determine
a unique class
\[
 U_{q,g}\in H^q(T_g;\pi^*(S_g^q)^\vee),\qquad
 U_{0,g}=1,\qquad U_{q,g}|_{K_g}=\id_{S_g^q}.
\]
The last identity follows from \cref{lem:univ} on each monomial.
For the multiplication $m_{q,r}:S_g^q\otimes S_g^r\to S_g^{q+r}$ we have
\begin{equation}\label{eq:multU}
 (m_{q,r}^\vee)_*U_{q+r,g}=U_{q,g}\smile U_{r,g}.
\end{equation}
Indeed, $m_{q,r}(d_I\otimes d_J)=d_{I+J}\tau$, with $\tau$ the permutation
sorting by label. The maps induced by $(d_I\otimes d_J)^\vee$ are
jointly split injective and give identical products on both sides.
There is no factorial in the dual of this multiplication map.

Define $\Phi_g^M(\alpha)=\langle\pi^*\alpha\smile U_{q,g}\rangle$
by evaluating the $S_g^q$-factor. Replace $\pi$ by a fibration over
a CW model $Z$ of $BA_g$ and write $T^{(b)}$ for the preimage of
$Z^{(b)}$. On pairs the same formula gives maps
\[
 \bigoplus_q H^{n-q}(Z^{(b)},Z^{(b-1)};M\otimes S_g^q)
 \longrightarrow H^n(T^{(b)},T^{(b-1)};\pi^*M).
\]
Right cup product with a global class commutes with the connecting
maps, so these maps give a morphism of exact couples. Over each cell
the map is an isomorphism because the fibre restriction is the
identity tensor. The first pages agree and both filtrations are finite
in each total degree. This proves \eqref{eq:leray} on cohomology.

For an equivariant pairing $d:M\otimes N\to L$, \eqref{eq:multU} gives
\[
 d_*\big(\Phi_g^M(\alpha)\smile\Phi_g^N(\beta)\big)
  =\Phi_g^L\big((d\otimes m_{q,r})_*(\alpha\smile\beta)\big)
\]
in internal degrees $q,r$, after reordering the coefficients. Moving
$U_{q,g}$ past a base class contributes no sign.

Let $\Delta_{a,b}$ be the component of bidegree $(a,b)$ of the
algebra isomorphism $\Delta:S_{g+h}\to S_g\otimes S_h$ induced by
$H_{g+h}=H_g\oplus H_h$. On the product we have
\begin{equation}\label{eq:glueU}
 \sigma_{g,h}^*U_{q,g+h}
  =\sum_{a+b=q}(\Delta_{a,b}^\vee)_*
     (U_{a,g}\boxtimes U_{b,h}).
\end{equation}
Apply the dual monomial maps and choose one of $H_g,H_h$ in each tensor
position. These restrictions are jointly split injective. Each choice
specifies the weighted degrees $(a,b)$, and \eqref{eq:glueu} gives
the same cup product on both sides. At the basepoint of the second
factor only $b=0$ survives. Taking $h=1$ and evaluating against the
pulled-back base class proves the stabilization rule.
\end{proof}

\subsection{Homotopy automorphisms and the relative Lie model}\label{sec:relative}

To compute the base cohomology in \eqref{eq:leray}, we compare
$BA_g$ with $\mathcal B_g=B\mathcal A_g$, the classifying space
of all boundary-fixing homotopy automorphisms.

\begin{lemma}\label{lem:components}
For $g\geq 1$ and every finite-dimensional rational $\Gamma_g$-module $M$,
restriction induces an isomorphism
\[
 H^*(\mathcal B_g;M)\ \xrightarrow{\ \cong\ }\ H^*(BA_g;M).
\]
These isomorphisms respect coefficient pairings, boundary connected sum
and extension by the identity.
\end{lemma}

\begin{proof}
The kernel $N_g$ of $E_g\to\Gamma_g$ is finite by
\cite[Remark~5.2, Proposition~5.3 and the sentence following it]{BM20}.
Their calculation includes $d=2$, where one must also check that
isometries preserve the attaching obstruction.
For an integral middle-dimensional class $x$ in the capped
manifold, represent its Poincar\'e dual on the $2$-skeleton by a map
to $S^2$. The obstruction to extension over the top cell has Hopf
invariant $\lambda_g(x,x)$ by the cup product formula. The Hopf invariant
identifies $\pi_3(S^2)$ with $\Z$, so every isometry preserves the
obstruction.

The map $J_g\to\Gamma_g$ is onto. For $g\geq 2$ apply
\cite[Theorem~2]{Wall64} to the closed sum
$W'\#(S^2\times S^2)$, where $W'=\#^{g-1}(S^2\times S^2)$ has
indefinite form. A diffeomorphism realizing an isometry preserves the
orientation, since reversing it negates the form. For $g=1$ the only
primitive isotropic vectors are $\pm a_1,\pm b_1$ in a hyperbolic
basis. An isometry takes $a_1,b_1$ to a pair of these vectors with
pairing one. Thus $-I$ and interchange generate $\Gamma_1$. The product
of the two antipodal maps and the factor swap realize these generators
by orientation-preserving diffeomorphisms. In every genus, isotopy
extension for oriented parametrized disks allows us to fix a disk
containing the deleted disk in its interior. Restriction then fixes a
collar of the boundary.

The two monoids have the same identity component, so
$BA_g\to\mathcal B_g$ induces a homotopy equivalence on universal
covers. Write $\widetilde{\mathcal B}_g$ for their common cover up
to homotopy. The $E_g$-action on its rational homotopy Lie algebra
factors through the action on $H_g$ by \cite[Proposition~5.6]{BM20}.
The Quillen spectral sequence
\[
 H^{\CE}_{p,q}\bigl(\pi_*(\Omega\widetilde{\mathcal B}_g)\otimes\Q\bigr)
 \ \Longrightarrow\ H_{p+q}(\widetilde{\mathcal B}_g)
\]
is natural for unbased maps of simply connected spaces
\cite[Proposition~2.1]{BM20}. Hence $N_g$ acts trivially on the associated
graded of a finite filtration in each degree. A unipotent operator of
finite order over $\Q$ is the identity. It follows that $N_g$ acts
trivially on homology and cohomology.

Thus the module $L^b=H^b(\widetilde{\mathcal B}_g)\otimes M$ descends to
$\Gamma_g$. Since $N_g$ and $N_g\cap J_g$ are finite, inflation gives
isomorphisms
\[
 H^a(E_g;L^b)\ \xleftarrow{\ \cong\ }\ H^a(\Gamma_g;L^b)
 \ \xrightarrow{\ \cong\ }\ H^a(J_g;L^b).
\]
Restriction carries the first inflation to the second. It identifies
the universal cover spectral sequences from $E_2$ onwards and hence
induces the asserted isomorphism. The compatibilities follow from
naturality of restriction.
\end{proof}

By \cref{lem:components}, we may compute the base cohomology using
all boundary-fixing homotopy automorphisms. We describe the relative
Lie model for this calculation. Place $V_g=H_g[1]$ in homological degree one and give the free graded
Lie algebra $L_g=\mathbb L(V_g)$ zero differential. In a hyperbolic
basis put
\[
 \omega_g=\sum_{i=1}^g[a_i,b_i],\qquad
 \mathfrak d_g=\Der^{>0}_{\omega_g}(L_g),\qquad
 \mathfrak l_g=\mathfrak d_g\oplus\mathfrak a_g .
\]
The derivations in $\mathfrak d_g$ kill $\omega_g$. The central abelian
summand $\mathfrak a_g$ has a copy of $H_g^\vee$ in degree $4i-3$
for each $i\geq 1$ and is zero otherwise. The internal differential
vanishes. In the Chevalley--Eilenberg (CE) cochains, a coordinate dual
to a Lie element of degree $r$ has total degree $r+1$, and the
differential is induced by the bracket.

Write $O_g=\Gr(H_g,\lambda_g)$ for the algebraic group. We first identify the derivation summand in the relative model.
The abelian summand will enter through \cref{prop:eval}.
The top cell of the capped manifold gives the boundary model
$\mathbb L(\beta)\to L_g$, $\beta\mapsto\omega_g$, for a compatible
choice of orientation. Factor it through
\[
 \mathbb L(\beta)\ \longrightarrow\
 R_g=\mathbb L(V_g,\beta,\gamma)
 \ \xrightarrow{\ p\ }\ L_g,\qquad
 |\beta|=2,\quad |\gamma|=3 .
\]
Set $d\gamma=\beta-\omega_g$ and $d\beta=dV_g=0$. The projection
$p$ fixes $V_g$, sends $\beta$ to $\omega_g$ and kills $\gamma$. Our $\gamma$ is the negative of the generator in
\cite[Definition~4.6.5]{BS25}. The extension is relatively minimal,
since $d\gamma$ is decomposable modulo $\beta$. Replacing $\beta$ by
$\beta-\omega_g$ exhibits a free contractible pair, so $p$ is a
quasi-isomorphism.

The graded automorphisms of $L_g$ preserving $\omega_g$ form $O_g$.
They lift by fixing $\beta$ and $\gamma$. Over any commutative
$\Q$-algebra a differential graded automorphism of $R_g$ relative to
$\beta$ acts by a linear map $A$ on $V_g$ and has
\[
 \gamma\longmapsto c\gamma+z,\qquad
 z\in\mathbb L_3(V_g)\oplus[V_g,\beta].
\]
The chain condition $c(\beta-\omega_g)=\beta-A\omega_g$ gives $c=1$
and $A\omega_g=\omega_g$. The strict automorphism group is therefore
the semidirect product of the vector group of translations in $\gamma$
with $O_g$. The translations form its unipotent radical.

We check the relative homotopies explicitly, since brackets $[\beta,v]$
with $v\in V_g$ also occur in degree three. For a derivation $D$ of
degree $r$ the graded Leibniz rule gives
\[
 D\omega_g=(-1)^r\sum_i\bigl([b_i,Da_i]+[a_i,Db_i]\bigr).
\]
Varying one value realizes a bracket with any basis vector. In degree
one, values in $\mathbb L_2(V_g)\oplus\Q\beta$ therefore give all of
$\mathbb L_3(V_g)\oplus[V_g,\beta]$. Choose a degree-one derivation $T$
with $T\omega_g=-z$ and $T\beta=T\gamma=0$. Then $[d,T]$ kills $V_g$
and $\beta$ and takes $\gamma$ to $z$. With polynomial forms on the
left, $|t|=0$ and $|dt|=-1$, a relative homotopy from the identity
to this translation is given by
\[
 v\longmapsto 1\otimes v+dt\otimes Tv,\qquad
 \beta\longmapsto 1\otimes\beta,\qquad
 \gamma\longmapsto 1\otimes\gamma+t\otimes z .
\]
Indeed, $\omega_g$ maps to $1\otimes\omega_g-dt\otimes z$, as required
by the differential of $\gamma$. The surjection used to choose $T$
remains surjective after extension of scalars.

By relative minimality and \cite[Proposition~3.2.9]{BS25}, relative
rational homotopy classes of self-equivalences have strict automorphism
representatives. The action on $H_1(R_g)=V_g$ detects $A$. The
projection and its section are algebraic, and the homotopy works over
every field extension. Thus the group of relative homotopy classes is
$O_g$, with trivial unipotent radical. Its arithmetic image is $\Gamma_g$
by the proof of \cref{lem:components}.

\emph{Derivations.}
Postcomposition with $p$ gives a map of complexes from relative
derivations of $R_g$ to derivations along $p$ vanishing on $\beta$.
On the subcomplex vanishing on $V_g$ it compares the possible values
on $\gamma$. On the quotient it compares the values on $V_g$. Both
maps are quasi-isomorphisms because $p$ is one, so the original map is
a quasi-isomorphism.

In degree $r$ a derivation along $p$ is specified by its values
$A\colon V_g\to\mathbb L_{r+1}(V_g)$ and
$z\in\mathbb L_{r+3}(V_g)$ on $V_g$ and $\gamma$, respectively.
Its differential is $(0,(-1)^r A\omega_g)$, where $A$ acts on $L_g$
by derivation. For $r\geq 0$ the map $A\mapsto A\omega_g$ surjects
onto $\mathbb L_{r+2}(V_g)$. Indeed, by the Jacobi identity this space
is spanned by brackets of generators with words of degree $r+1$, and
we can use the Leibniz formula above. Boundaries from degree $r+1$
therefore fill the second component. The homology in degree $r\geq 0$
is precisely the kernel of $A\mapsto A\omega_g$.

In degree zero the relative cycles on $R_g$ are infinitesimal isometries
and translations. Exactly the translations are boundaries, as the
calculation of $[d,T]$ also shows. The unipotent truncation
\cite[Definitions~4.2.4 and~4.2.20]{BS25} retains in degree zero the
preimage of the Lie algebra of the unipotent radical in homology.
Here this leaves only translations. Consequently extension by zero on
$\beta,\gamma$ gives a $\Gamma_g$-equivariant quasi-isomorphism of
differential graded Lie algebras
\[
 \Xi_g\colon\mathfrak d_g\longrightarrow\Der^{u}(R_g\parallel\beta).
\]
This verifies the reduction of \cite[Lemma~4.6.8, Theorem~4.6.10
and Remark~4.6.11]{BS25} for our four-dimensional pair.

\subsection{Multiplicative comparison with local coefficients}

For a finite-dimensional rational representation $M$ of the discrete group
$\Gamma_g$, set
\[
 \mathcal H_g^n(M)=\bigoplus_{p+q=n}
 H^p\bigl(\Gamma_g;H^q_{\CE}(\mathfrak l_g)\otimes M\bigr).
\]
We put group degree first and use the diagonal action on coefficients.
On $T_g$ and $Y_g$ the local system $M$ is pulled back by the action
on middle homology. The Lie map
$\ell_{g,h}\colon\mathfrak l_g\oplus\mathfrak l_h\to\mathfrak l_{g+h}$
extends derivations and covectors by zero on the complementary summand.
Put $\ell_g=\ell_{g,1}|_{\mathfrak l_g}$.

\begin{proposition}\label{prop:model}
For $g\geq 1$ there is an isomorphism
\begin{equation}\label{eq:model}
 H^n(T_g;M)\ \cong\ \mathcal H_g^n(M).
\end{equation}
It is natural in $M$ and respects cup products with coefficient pairings.
Pullback from $B\Gamma_g$ includes the row $q=0$. Restriction to the
cover classified by the map to $B\Gamma_g$ projects to the column
$p=0$ followed by inclusion of invariants. The same statements hold
for $Y_g$ via $D_g^*$.

For each boundary connected sum with $g,h\geq 1$ one can choose the
comparisons so that the following formulas hold for all coefficients.
\begin{enumerate}
\item[(i)] Let $c\colon M_{g+h}\to M_g\otimes M_h$ be equivariant
for $\Gamma_g\times\Gamma_h$ under block inclusion. Pullback by
boundary connected sum followed by $c_*$ corresponds to group
restriction followed by $(\ell_{g,h}^*\otimes c)_*$. We identify the
target by external product.
\item[(ii)] Let $e\colon M_{g+h}\to M_g$ be equivariant for $\Gamma_g$
under $A\mapsto A\oplus I_{2h}$. Pullback by extension by the identity
over $W_h$ followed by $e_*$ corresponds to restriction along this
inclusion followed by
$\bigl((\ell_{g,h}|_{\mathfrak l_g})^*\otimes e\bigr)_*$.
\end{enumerate}
\end{proposition}

\begin{proof}[Proof of \cref{prop:model} at fixed genus]
By \cref{prop:eval,lem:components} it suffices first to compute
$H^*(\mathcal B_g;S_g^r\otimes M)$ for each $r$. We use the model of \cref{sec:relative}. The classes of
\cref{lem:univ} will supply the abelian summand.

\emph{The comparison on cochains.}
Set $\mathscr D_g=C^*_{\CE}(\mathfrak d_g)$. For every
finite-dimensional rational $\Gamma_g$-module $N$ there is a zigzag of
quasi-isomorphisms of polynomial forms with local coefficients
\[
 \Omega^*(\mathcal B_g;N)\ \simeq\
 \Omega^*(B\Gamma_g;\mathscr D_g\otimes N).
\]
Indeed, apply \cite[Corollary~4.2.23 and Theorem~4.6.10]{BS25}
to homotopy automorphisms fixing $\partial W_g$, with bundle target
a point. The manifold $W_g$ is simply connected, has sphere boundary
and satisfies the dimension hypothesis $4\geq 3$. Derivations act
trivially on $N$. The group acts by inverse pullback on CE cochains
and diagonally on the tensor product. We use the same linear section
for all $N$ and their tensor products. The zigzag is then monoidal
and natural in $N$.

To track the map to $B\Gamma_g$, let $f\colon\mathcal A_g\to\Gamma_g$
denote the simplicial monoid map induced by the action on homology.
In the proof of \cite[Theorem~4.2.22]{BS25} the bar
$Z^{\mathrm{ar}}_g=B(*,\mathcal A_g,\Gamma_g)$ models the homotopy fibre of $Bf$.
It carries the right $\Gamma_g$-action on the last factor. On the
double bar $B(Z^{\mathrm{ar}}_g,\Gamma_g,*)$, the two projections to $B\Gamma_g$
take a simplex
$\bigl((a_1,\ldots,a_n,t),u_1,\ldots,u_n\bigr)$ to the strings
$(f(a_j))$ and $(u_j)$, respectively. Put
\[
 t_j=f(a_{j+1}\cdots a_n)\,t\,u_1\cdots u_j,\qquad 0\leq j\leq n.
\]
The identities $f(a_j)t_j=t_{j-1}u_j$ give a homotopy compatible with
faces and degeneracies. To check the direction of the coefficient
identification, denote this simplex by $\tau$ and put
$D(\tau)=t_n=t u_1\cdots u_n$. On the last face we have
\[
 D(d_n\tau)u_n
 = f(a_n)t u_1\cdots u_{n-1}u_n
 = f(a_n)D(\tau).
\]
All other faces and all degeneracies preserve $D$. Thus in the
last-vertex convention $D$ intertwines transport from the second
coefficient system to the first. This identification respects tensor
products because the group acts diagonally
\cite[Lemma~2.8.13]{BS25}. The remaining comparisons come
from an equivariant model of $Z^{\mathrm{ar}}_g$ and are natural for collapse of
the fibre and restriction to the trivial subgroup
\cite[Proposition~4.2.19 and Lemmas~2.8.14 and~2.11.20]{BS25}.
Thus pullback from the base uses the CE unit, and restriction to the
cover is modelled by evaluation of forms over the vertex of $B\Gamma_g$
with values in $\mathscr D_g\otimes N$.

\emph{Passage to cohomology.}
We describe the splitting of \cite[Corollary~4.2.24]{BS25} to check
products and restriction simultaneously. Each $\mathscr D_g^j$ is a
finite-dimensional algebraic $O_g$-module. Indeed, each graded piece
of $\mathfrak d_g$ embeds in a tensor power of $H_g$ after using the
form, and only finitely many tensor products contribute in degree $j$.
By reductivity, split boundaries in cycles and cycles in cochains
equivariantly. This gives a contraction
\[
 H^*(\mathscr D_g)\ \xrightarrow{\ i\ }\ \mathscr D_g\
 \xrightarrow{\ P\ }\ H^*(\mathscr D_g),\qquad
 Pi=1,\qquad 1-iP=dh+hd .
\]
Here $P$ induces the identity in cohomology. On boundaries $h$ inverts
$d$ from the chosen complement of cycles, and it vanishes on the other
summands. Tensor with $1_N$. No semisimplicity assumption on $N$ is
needed. Equivariance makes the simplexwise homotopy
$\eta\otimes x\mapsto(-1)^{|\eta|}\eta\otimes hx$ compatible with
restrictions, giving a contraction of the total complex.
Applying \cite[Lemma~2.8.6]{BS25} to the resulting graded local system
with zero differential yields
\begin{equation}\label{eq:arithbase}
 H^a(\mathcal B_g;N)\ \cong\
 \bigoplus_{p+j=a}H^p\bigl(\Gamma_g;H^j_{\CE}(\mathfrak d_g)\otimes N\bigr).
\end{equation}

Let $v\colon F\to F'$ be an equivariant cochain map between complexes
with such contractions, possibly after group restriction. Then
\[
 P_{F'}vi_F=H^*(v),\qquad
 P_{F'}v-H^*(v)P_F=(P_{F'}vh_F)d_F .
\]
Indeed, $P_{F'}vd_F=0$. Since the target differential vanishes,
$P_{F'}vh_F$ gives a homotopy, which extends to forms with the same
sign as above. Taking $v=1$ shows independence of the contractions.
For tensor products use the tensor projections and inclusions with
graded homotopy $h_F\otimes 1+i_FP_F\otimes h_{F'}$. Applying the
formula to CE multiplication paired with $N\otimes N'\to N''$ gives
compatibility with cup products in cohomology, even though $P$ need
not be multiplicative. The same argument applies to external products.

\emph{The comparison at fixed genus.}
Take $N=S_g^r\otimes M$. Since the abelian summand is central and
$C^*_{\CE}(\mathfrak a_g)=S_g$ with zero differential, we have
\[
 C^*_{\CE}(\mathfrak l_g)=\mathscr D_g\otimes S_g .
\]
Now \eqref{eq:arithbase}, \cref{lem:components} and
\eqref{eq:leray} give \eqref{eq:model}, with $q=j+r$. The CE unit
and $U_{0,g}=1$ identify arithmetic pullback with inclusion of $q=0$,
split by augmentation.

For clarity, write $\widehat X$ for the pullback of $E\Gamma_g$ along
the arithmetic map $X\to B\Gamma_g$. For $X=\mathcal B_g$ this is
the cover modelled by $Z^{\mathrm{ar}}_g$. The map
$\widehat{BA_g}\to\widehat{\mathcal B}_g$ is a rational cohomology
isomorphism. Indeed, these spaces have the common universal cover of
\cref{lem:components}, and the finite groups $N_g\cap J_g$ and $N_g$
of deck transformations act trivially on its cohomology.
The proof of \cref{prop:eval} pulls back to $\widehat{BA_g}$, and
the fibre comparison of \cref{prop:comparison} remains a rational
homology isomorphism over that cover. Thus the induced comparisons
give $\Gamma_g$-equivariant isomorphisms
\[
 H^*(\widehat Y_g)\ \cong\ H^*(\widehat T_g)\
 \cong\ H^*_{\CE}(\mathfrak l_g).
\]
Evaluation over the vertex in \eqref{eq:arithbase} kills positive
group degree and includes degree-zero invariants. With coefficients
$M$, restriction to either cover is therefore
\[
 \mathcal H_g^n(M)\ \longrightarrow\
 \bigl(H^n_{\CE}(\mathfrak l_g)\otimes M\bigr)^{\Gamma_g}
 \ \lhook\joinrel\longrightarrow\ H^n_{\CE}(\mathfrak l_g)\otimes M .
\]

Write $\Psi_{g,M}\colon H^*(Y_g;M)\to\mathcal H_g^*(M)$ for the
comparison using $(D_g^*)^{-1}$. All the isomorphisms respect pairings
in both directions. In particular, for any equivariant
$c\colon\bigotimes_{i=1}^r M_i\to L$ and $\alpha_i\in H^*(Y_g;M_i)$,
\begin{equation}\label{eq:modelpair}
 \Psi_{g,L}\bigl(c_*(\alpha_1\smile\cdots\smile\alpha_r)\bigr)
     =c_*\bigl(\Psi_{g,M_1}(\alpha_1)\smile\cdots\smile\Psi_{g,M_r}(\alpha_r)\bigr).
\end{equation}
Indeed, in \cref{prop:eval} we use $c$ together with multiplication
in $S_g$. For bidegrees $(p,q)$ and $(p',q')$ the sign is
$(-1)^{qp'}$ from moving the second group degree past the first CE
degree. All degrees in $S_g$ are even.

\end{proof}

\subsection{Boundary connected sum and stabilization}

\begin{proof}[Completion of the proof of \cref{prop:model}]
We identify the Lie algebra map induced by boundary connected sum.
Fixing the second input at the basepoint then gives stabilization,
even for coefficient maps equivariant only under the first group.

\emph{Gluing on the base.}
We compare the short handle of \cref{prop:comparison} with direct
gluing of homotopy automorphisms.
Choose concentric disks
$D\subset\operatorname{int}D^+$ in each marked boundary disk and glue
along $D$. Regard $D^+$ as the unit ball. On each inward collar
$D^+\times[0,1]$ use the embeddings
\[
 (x,s)\longmapsto\bigl(x,t\lambda(x)+(1-t\lambda(x))s\bigr),\qquad
 \lambda(x)=\tfrac12(1-\|x\|^2),\qquad 0\leq t\leq 1,
\]
extended by the identity. For $t>0$ the two images are disjoint even
over $\partial D$. Between them lie the two closed caps
$0\leq s\leq t\lambda(x)$ glued along $D$. Each cap is a ball, and
their union is a ball with two disjoint standard end disks. This is
the short handle with its attaching disks.

Conjugate the homotopy automorphisms onto the embedded copies and fix
the caps pointwise. At $t=0$ this gives direct gluing. The families of
images and caps are closed over the parameter interval, and boundary
fixation gives agreement on overlaps. We obtain a continuous homotopy
of monoid maps inducing the same block inclusion on middle homology.

Now $L_{g+h}=L_g\amalg L_h$ and $\omega_{g+h}=\omega_g+\omega_h$.
The linear sections agree under the block inclusion of reductive
groups $O_g\times O_h\to O_{g+h}$. Collapsing the common disk
identifies the inclusion of the new boundary into the union of the old
boundaries with the pinch map up to homotopy. In the relative models
use
\[
 \begin{aligned}
 m\colon R_{g+h}&\longrightarrow R_g\amalg R_h,&
 m|_{V_g\oplus V_h}&=\id,\\
 m(\beta_{g+h})&=\beta_g+\beta_h,&
 m(\gamma_{g+h})&=\gamma_g+\gamma_h .
 \end{aligned}
\]
This is a chain map by additivity of $\omega$. Its image generators,
together with $\gamma_g$ and $\beta_g-\omega_g$, freely generate
$R_g\amalg R_h$. The two extra generators form a contractible pair.
For $D\in\mathfrak d_g$ and $E\in\mathfrak d_h$, let $D\oplus E$
denote extension by zero on the complementary letters. Checking on
generators gives
\[
 m\Xi_{g+h}(D\oplus E)=(\Xi_gD\oplus\Xi_hE)m .
\]
The analogous identity for the lifts of $A\oplus B$ holds because
they fix the boundary generators. These are precisely the
compatibilities in \cite[Theorem~4.7.1 and diagram~(4.15)]{BS25}.

\emph{The two-factor formula.}
For each $a,b$ apply \cite[Corollary~4.7.2]{BS25} to the base with
\[
 \begin{aligned}
 P&=S_g^a\otimes M_g,&
 P'&=S_h^b\otimes M_h,\\
 K&=S_{g+h}^{a+b}\otimes M_{g+h},&
 \mu&=\Delta_{a,b}\otimes c\colon K\longrightarrow P\otimes P'.
 \end{aligned}
\]
Here we reorder factors to define $\mu$, which is equivariant for the
product group. The cochain diagram is monoidal and natural in these
data, so the same comparisons work for all $a,b$ and all coefficient
maps. Applying the cochain homotopy formula after group restriction
gives the diagram for \eqref{eq:arithbase}. The K\"unneth isomorphism
applies by degreewise finiteness of the CE groups and finiteness of
arithmetic cohomology with finite-dimensional coefficients
\cite[Appendix~A]{BM20}.

Pair \eqref{eq:glueU} with the pulled-back base class and apply $c$.
The summands use exactly the maps $\Delta_{a,b}\otimes c$ above.
On generators $\Delta$ is dual to extension of covectors by zero,
which gives the $\mathfrak a$-part of $\ell_{g,h}$. The derivation
calculation gives its $\mathfrak d$-part. This proves~(i). For products
one uses the full algebra map $\Delta$, so that
\[
 \Delta_{a,b}(xy)=
 \sum_{\substack{i+i'=a\\j+j'=b}}
 \Delta_{i,j}(x)\Delta_{i',j'}(y).
\]
Together with the sign in \eqref{eq:modelpair} this gives the product
under the K\"unneth identification.

\emph{Restriction to a basepoint.}
For~(ii), put $E=\Hom_{\Gamma_g}(M_{g+h},M_g)$ with action
$(uf)(x)=f((1,u^{-1})x)$ for $u\in\Gamma_h$. The two block actions
commute, so $E$ is a finite-dimensional $\Gamma_h$-module.
Apply~(i) to the product-equivariant map
\[
 M_{g+h}\longrightarrow M_g\otimes E^\vee=\Hom(E,M_g),\qquad
 x\longmapsto\bigl(f\mapsto f(x)\bigr).
\]
Restrict the second space to its basepoint. Only degree zero survives
there. On both sides this gives the inclusion
$(E^\vee)^{\Gamma_h}\hookrightarrow E^\vee$ by unit preservation
and naturality for each invariant vector $\Q\to E^\vee$. Evaluation
at $e\in E$ over the point now recovers the prescribed coefficient map
without requiring $\Gamma_h$-equivariance of $e$. On the algebraic
side this restriction uses $A\mapsto A\oplus I_{2h}$ and augments the
second CE factor. This proves~(ii).

In particular, for $h=1$ the square
\[
 \begin{array}{ccc}
 H^*(Y_{g+1};M_{g+1}) & \xrightarrow{\ \cong\ } &
     \mathcal H_{g+1}^*(M_{g+1})\\
 \big\downarrow\rlap{$\scriptstyle\, e_*\sigma_g^*$}&&
 \big\downarrow\rlap{$\scriptstyle\,(\ell_g^*\otimes e)_*\operatorname{res}$}\\
 H^*(Y_g;M_g) & \xrightarrow{\ \cong\ } & \mathcal H_g^*(M_g)
 \end{array}
\]
commutes. We take $M_g=F(H_g)^\vee$ and $e=F(j_g)^\vee$.
For successive stabilizations the geometric restrictions compose.
If the comparisons at an intermediate genus are $\Psi$ and $\Psi'$,
insert $\Psi'\Psi^{-1}$ when composing the algebraic diagrams.
Thus we can iterate the isomorphisms in a given range without choosing
comparisons simultaneously for all gluings.

For a contraction by $\lambda_{g+h}$ one must retain both terms of
$\lambda_g\oplus\lambda_h$ when applying~(i), before restricting to a
basepoint. Projecting the two inputs to $H_g$ first would discard
their pairing on the complementary summand.
\end{proof}

\section{The stable rational cohomology ring}\label{sec:ring}

To prove \cref{thm:main}, we establish stability through degree
$g-1$ for $g\ge3$ and identify the invariant Lie algebra cohomology
with a graph algebra. We include coefficients in the comparison of
invariant tensors for use in \cref{sec:algebra}.

\subsection{Orthogonal invariant theory}\label{sec:range}

For $g\ge3$ the group $\Gamma_g$ is Zariski dense in $O_g$.
Indeed, the integral points of each split root subgroup lie in $\Gamma_g$
and are dense in that subgroup. These subgroups generate the special
orthogonal group. Interchanging $a_1$ and $b_1$ and fixing the other
basis vectors gives an integral isometry of determinant $-1$.
This also verifies the arithmetic subgroup condition of \cite[\S1]{KSt}.
On finite-dimensional algebraic $O_g$-modules, invariants and coinvariants
under $\Gamma_g$ therefore agree with those under $O_g$. Both functors
are exact by reductivity.

\begin{lemma}\label{lem:pairings}
Let $g\ge3$ and $q\ge0$. If $b(F)+\lfloor4(q+1)/3\rfloor\le4g+1$,
then $\ell_g^*\otimes F(j_g)^\vee$ induces an isomorphism
\[
 \bigl(H^q_{\CE}(\mathfrak l_{g+1})\otimes F(H_{g+1})^\vee\bigr)^{\Gamma_{g+1}}
 \longrightarrow
 \bigl(H^q_{\CE}(\Lg)\otimes F(H_g)^\vee\bigr)^{\Gamma_g}.
\]
\end{lemma}

\begin{proof}
For $r>0$ the form identifies $(\mathfrak d_g)_r$ with
\[
 \ker\bigl(V_g\otimes\mathbb L_{r+1}(V_g)
       \xrightarrow{[-,-]}\mathbb L_{r+2}(V_g)\bigr).
\]
Indeed, the tensor corresponding to $D$ is
$\sum_i(a_i\otimes Db_i+b_i\otimes Da_i)$, whose bracket is
$(-1)^rD\omega_g$. Extension by zero becomes inclusion of tensors.
Inside the tensor algebra, Lie words and the bracket are given by sums
of signed permutations. Semisimplicity of the rational symmetric group
algebra thus realizes the kernel as the image of an idempotent on
$H_g^{\otimes(r+2)}$ independent of $g$. For $r=1$ the last two letters
are symmetric, and the bracket subtracts the cyclic shift. Invariance
under that shift and the transposition of the last two letters gives
$(\mathfrak d_g)_1\cong\Sym^3 H_g$.

Decompose $C_t^{\CE}(\Lg)\otimes F(H_g)$ according to the multiplicities
of the suspended Lie summands and the Schur summands of $F$. Each piece
is the image of a projector $E$ on some $H_g^{\otimes a}$ given by the
same linear combination of permutations in every genus. For the
derivations use the idempotents just described. For $\ag$ identify
$H_g^\vee$ with $H_g$ by the form, so that extension by zero again
becomes inclusion. For $\mathbb S_\rho$ choose a normalized Young symmetrizer
with row symmetrization applied last. Finally, graded symmetrization
among repeated chain factors preserves the symmetry within each copy
of $\Sym^3 H_g$. The projector $E$ commutes with the
inclusions of tensor powers.

An invariant functional on $\operatorname{im}E$ extends to the full
tensor power by precomposition with $E$. By \cite[Theorem~3.1]{LZ} this
extension is a linear combination of complete pairings and is zero
in odd tensor degree. The same pairings in genus $g+1$ give an invariant
extension, proving surjectivity of restriction.

Conversely, suppose an invariant functional in genus $g+1$ restricts
to zero on $\operatorname{im}E$ in genus $g$. Its extension by $E$ then
vanishes on all tensors in genus $g$. The corresponding formal sum of
pairings is therefore a relation in dimension $2g$. By
\cite[Lemma~3.3 and Theorem~3.4]{LZ} such relations are spanned by
\[
 \det\bigl(\lambda(v_i,v_j)\bigr)_{i\in I,\,j\in J}
       \prod_{\{a',b'\}\in\beta}\lambda(v_{a'},v_{b'}),
 \qquad |I|=|J|=2g+1,\quad I\cap J=\varnothing,
\]
where $\beta$ pairs the remaining positions and $\lambda$ denotes the
form in the genus under consideration. Both invariant theory statements
follow over $\Q$ by extension to an algebraic closure, since the pairings
and determinant relations are defined over $\Q$.

In genus $g+1$ each of these expressions alternates separately in $I$
and $J$. It vanishes on $\operatorname{im}E$ if either set meets a
symmetric row twice. Hence at most
$\sum_i\min(2,\rho_i)=\rho'_1+\rho'_2$ positions in $I\cup J$ can
come from $\mathbb S_\rho$. A suspended copy of $\Sym^3 H_g$
contributes at most two positions in degree two. For $r\ge2$ a suspended
$(\mathfrak d_g)_r$ contributes at most $r+2\le4(r+1)/3$ positions in
degree $r+1$. A suspended abelian generator contributes one position
in degree $4i-2$. A nonzero restriction to $\operatorname{im}E$ would
therefore require
\[
  4g+2=|I\cup J|\le b(F)+\lfloor4t/3\rfloor .
\]
This is impossible for $t\le q+1$, proving injectivity in these degrees.

The CE differential commutes with extension by zero along the isometric
inclusion. Dualizing the chains gives cochains with coefficients
$F(H_g)^\vee$. The isomorphisms on invariant cochains in degrees
$q-1,q,q+1$, omitting negative degrees, give the result since taking
invariants commutes with cohomology.
\end{proof}

\subsection{Stability with constant coefficients}\label{sec:constant}

The model \eqref{eq:model} separates the arithmetic degree $p$ from
the Lie algebra degree $q$. We first compare the arithmetic factors.

For $g\ge3$, $p<g$ and every finite-dimensional algebraic
$O_g$-module $M$, cup product induces an isomorphism
\begin{equation}\label{eq:arithrange}
 H^p(\Gamma_g;\Q)\otimes M^{\Gamma_g}
          \xrightarrow{\ \cong\ }H^p(\Gamma_g;M).
\end{equation}
In this range the first factor is also stable under restriction.
The endpoint $p=g-1$ matters here, so we include the argument.

Put $\Gamma_g^+=\Gamma_g\cap\mathrm{SO}(\lambda_g)$, a congruence
subgroup of the connected algebraic group $\mathrm{SO}(\lambda_g)$.
Its real group $G=\mathrm{SO}(g,g)$ equals $\,{}^\circ G$ in the notation
of Li and Sun, since the algebraic group has no nontrivial rational
characters. The bound $r_G$ in \cite[Proposition~5.1 and Table~2]{LS}
is $g$, using $\mathfrak{so}(3,3)\cong\mathfrak{sl}_4(\R)$ when
$g=3$. Applying \cite[Theorem~1.8]{LS} to the irreducible summands of
$M_{\mathbb C}$ gives, for $p<g$, the isomorphism
\[
 H^p_{\mathrm{ct}}(G;\mathbb C)\otimes (M_{\mathbb C})^{\Gamma_g^+}
 \xrightarrow{\ \cong\ } H^p(\Gamma_g^+;M_{\mathbb C})
\]
by restriction and cup product.

By \cite[Remark~1.6]{LS} the continuous factor is the space of
$\mathrm{S}(\Gr(g)\times\Gr(g))$-invariant alternating $p$-forms
on $\mathbb C^g\otimes\mathbb C^g$. This description is natural for
the block inclusion and the isometry interchanging $a_1,b_1$,
since both preserve the Cartan decompositions defined by $a_i\pm b_i$.
For $p<g$ any $p$ real vectors in either factor are fixed by a
reflection in that factor. Testing multilinear forms on decomposable
real tensors therefore shows that $\mathrm{SO}(g)^2$-invariance
already implies $\Gr(g)^2$-invariance. In particular the interchange
acts trivially. Before alternation the invariant tensors are spanned
by pairings in each factor \cite[Theorem~3.1]{LZ}. These are
independent by assigning distinct orthonormal vectors to the pairs.
Restriction identifies the two pairing bases in consecutive genera
and commutes with alternation, proving stability of the continuous
factor.

Taking invariants under $\Gamma_g/\Gamma_g^+$ now proves both
assertions over $\mathbb C$, by the finite-index restriction
isomorphism onto invariants. To descend to $\Q$, use a rational basis
of $M^{\Gamma_g}$, which remains a basis of $(M_{\mathbb C})^{\Gamma_g}$.
Applying a $\Q$-linear retraction $\mathbb C\to\Q$ to cochains
retracts both comparisons onto the rational maps.
The resulting stable ring is $\Q[x_1,x_2,\ldots]$ with $|x_i|=4i$
by \cite[Theorem~1.1]{KSt}. The cup product in \eqref{eq:arithrange}
is natural for restriction followed by equivariant coefficient maps.

We apply this comparison to the stabilization maps before passing
to the telescope. Take $g\ge3$ and $k\le g-1$. By \cref{prop:model} and
\eqref{eq:arithrange}, the comparison in bidegree $(p,q)$,
$p+q=k$, is the tensor product of arithmetic restriction with
\[
 H^q_{\CE}(\mathfrak l_{g+1})^{\Gamma_{g+1}}
 \longrightarrow H^q_{\CE}(\mathfrak l_g)^{\Gamma_g}.
\]
Arithmetic restriction is an isomorphism since $p<g$. The displayed
map is an isomorphism by \cref{lem:pairings} with the constant functor
$F=\Q$, since $b(F)=0$ and $\lfloor4(q+1)/3\rfloor\le 4g+1$.
Thus $\sigma_g^*:H^k(Y_{g+1})\to H^k(Y_g)$ is an isomorphism.

For both $Y_g$ and $B\Gamma_g$ the untwisted cohomology groups stabilize
degreewise, so the $\varprojlim^1$ terms in the telescope sequences
vanish. The nerves of the groups are nested simplicial subsets with
union the nerve of $\Gamma_\infty$. Thus the arithmetic telescope is
homotopy equivalent to $B\Gamma_\infty$. In degree $k\le g-1$ with
$g\ge3$, each inverse limit projects isomorphically onto the group
at genus $g$. In particular, $i_g^*:R^k\to H^k(Y_g)$ is an
isomorphism in this range, and $B$ is the stable Borel ring.

\subsection{The stable graph algebra}\label{sec:graphs}

By \cref{sec:constant}, a single sufficiently large genus determines
$R$ through any fixed degree. To prove \cref{thm:main}, it remains
by \eqref{eq:arithrange} to compute the invariant Lie algebra cohomology.
The coproduct on chains identifies the algebra generators.

By the exactness in \cref{sec:range} and the natural pairing between
CE cochains and chains,
\[
 H^k_{\CE}(\Lg)^{\Gamma_g}
 \cong H_k\big(C_*^{\CE}(\Lg)_{\Gamma_g}\big)^\vee.
\]
The cup product is dual to the coproduct obtained by taking the
CE diagonal and projecting each factor to coinvariants. In any fixed
range of degrees, the tensor bound in the proof of \cref{lem:pairings}
allows us to take $g$ large enough to use the stable contractions
throughout, including the adjacent chain degrees.

Apply the algebraic graph calculation of
\cite[Theorems~1.5, 1.6 and~9.1]{BM20}. A suspended derivation at a
vertex of valence $r+2$ has degree $r+1$. A univalent vertex with
label $p_i$ has degree $4i-2$. Here the label is dual to the generator
of the abelian summand, using $p_i$ on $\pi_{4i}(BSO)\otimes\Q$.
One can check the specialization to $d=2$ by comparing the algebraic
complexes for $d=2$ and $d'=6$. Sending the label $p_i$ to $p_{i+1}$
preserves its suspended degree, since $4(i+1)-6=4i-2$.
The Lie letters acquire degree five in place of one. A derivation
taking letters to words of length $r+1$ gains $4r$ degrees, and all
signs are unchanged. The CE differential preserves the sum of the
$r$'s. For a connected graph of rank $n$ with $s$ leaves, Euler
characteristic gives
\[
 \sum_{v\ \mathrm{internal}}(\operatorname{val}(v)-2)=2(n-1)+s .
\]
The degree shift is therefore constant on this component of the
complex and additive under disjoint union. It is zero for the single
edge with two labelled ends. The label condition $4i>d$ becomes $i\ge1$
for $d=2$, and the shift $i\mapsto i+1$ bijects these labels with
the allowed labels for $d'=6$.

In stable CE coinvariants, assign a distinct hyperbolic pair to each
edge, one vector at either end, as in
\cite[\S9, proof of Theorem~9.14]{BM20}. These representatives separate complete
contractions. We specify the normalization for the selected graphs
in \cref{prop:primitives}. A term of the diagonal which separates
the ends of an edge vanishes in the tensor product of coinvariants.
Indeed, in one factor negate both vectors of the corresponding
hyperbolic pair. Exactly one of them occurs in this factor, even after
the tensor projections. The isometry thus negates the term.
Only distributions of whole connected components survive, with the
graded signs. The differential contracts edges between distinct
internal vertices and preserves the connected components.

This gives the graded symmetric coalgebra on the connected graph
complex. Homology commutes with graded symmetric powers over $\Q$.
Degreewise finiteness follows from the chain bound and the finite
number of pairings in each tensor degree. Dualizing gives the free
graded-commutative algebra on the dual of connected graph homology.
In symmetric degree $r$ the product gives the graded norm from
coinvariants to invariants. Projection to coinvariants followed by
division by $r!$ is its inverse.

By the published \cite[Theorem~1.6]{BM20}, before adding labels
connected graph homology in degree $k$ and type $(n,s)$ is
\[
 H^{(2(n-1)+s)d-k}(A_{n,s};\Q)\otimes\operatorname{sgn}_s^{\,d}.
\]
Indeed the twist at $d=1$ is the sign representation, and each graph
suspension shifts the degree by $2(n-1)+s$ and tensors with that
representation. At $d=2$ the twist is trivial. In particular the
single edge with identical labels survives. There are at most
$2n-2+s$ internal vertices, so the complex of each type is finite.
Duality gives group homology, and averaging identifies the invariants
on labelled tensors with the coinvariants. The total cohomological
degree for $\xi\in H_j(A_{n,s})$ is
\[
 2(2(n-1)+s)-j+\sum_{\nu=1}^s(4i_\nu-2)
     =4(n-1)+4\sum_{\nu=1}^s i_\nu-j .
\]
Extension by zero preserves the indicated pairing representatives.
Consequently the invariant CE calculation, for a comparison chosen
for one stabilization, identifies restriction with the identity on
the stable graph algebra in the degrees under consideration.

\begin{proof}[Proof of \cref{thm:main}]
Fix $N$ and take $g\ge\max(3,N+1)$ large enough for the graph
calculation through chain degree $N+1$. By \cref{sec:constant},
restriction to genus $g$ identifies $R$ through degree $N$.
For a graded algebra $D$ write $D^{\le N}$ for the quotient by degrees
above $N$. By \eqref{eq:model}, \eqref{eq:arithrange} and the preceding
calculation we have an algebra isomorphism
\[
 R^{\le N}\ \cong\ \big(B\otimes\Free(\mathcal V)\big)^{\le N}
\]
carrying $\alpha_\infty^*$ to inclusion of the first factor.
In particular $\alpha_\infty^*$ is injective. In this comparison
restriction to the cover classified by $\alpha_g$ is projection to
arithmetic degree zero followed by inclusion of invariants, by
\cref{prop:model}. In degrees through $N$ the kernel of this restriction on $R$ is
therefore the corresponding part of the ideal $(x_1,x_2,\ldots)$.

To choose generators globally, write $D^+$ for the positive part of
a connected graded algebra $D$ and $QD=D^+/(D^+)^2$ for its vector
space of indecomposables. The truncations determine the dimensions of
$QR$ and show that the Borel classes remain independent there. In
each degree $k$ choose a comparison as above through degree $k$.
For the connected graph generators of degree $k$, take the preimages
in $R^k$ of the corresponding generators in arithmetic degree zero.
Together with the Borel classes, their images form a homogeneous basis
of $QR$. Induction on degree gives a surjection from the stated free
algebra to $R$. Equal finite dimensions in each degree give injectivity.

The representatives can still depend on choices
\cite[discussion following Lemma~8.7]{BM20}.
\end{proof}

\section{Graph classes and their lifts by contraction}\label{sec:lifts}

On the universal cover, products of degree-two classes lie in a
single step of the length filtration. This identifies the selected
graph classes modulo the Borel ideal. We lift them at each genus by
contraction and normalize them by pairing graph chains with cochains.

\subsection{The graph projection on universal covers}

The degree-two classes on the cover supply the tensors at the
vertices of a graph. To identify these classes and their first
relations, we compute the Lie algebra cohomology through degree three.

\begin{lemma}\label{lem:bracket}
For $g\ge1$ the bracket
$\Sym^2((\mathfrak d_g)_1)\to(\mathfrak d_g)_2$
is surjective. Consequently
\[
 H^1_{\CE}(\Lg)=H^3_{\CE}(\Lg)=0,\qquad
 H^2_{\CE}(\Lg)\cong
       \bigl(\Sym^3 H_g\oplus H_g^\vee\bigr)^\vee .
\]
\end{lemma}

\begin{proof}
Use the tensor description in the proof of \cref{lem:pairings}, with
$V=V_g$ and $\lambda=\lambda_g$. Normalize the identification
$(\mathfrak d_g)_1\cong\Sym^3 H_g$ so that $v^3$
corresponds to the derivation $D_v(w)=\lambda(v,w)[v,v]$.

Let $\sigma$ be the unsigned cyclic left shift on four letters.
On $V\otimes\mathbb L_3(V)$ the bracket is $1+\sigma$ in the tensor
algebra, since both inputs are odd. Hence $N=1-\sigma+\sigma^2-\sigma^3$
acts by multiplication by four on its kernel. By polarization the tensors
$x\otimes[[v,v],z]$ span the domain. Writing juxtaposition for tensor
product, we have
\[
 N\bigl(x\otimes[[v,v],z]\bigr)
      =2N(xvvz-xzvv)=2N(xvvz+zvvx).
\]
For fixed $v$ this is symmetric and bilinear in $x,z$, so its diagonal
values span the same subspace. Expanding the tensors and applying the
graded Leibniz rule gives
\[
\begin{aligned}
 N\bigl(w\otimes[[v,v],w]\bigr)
   &=4(wvvw-vvww+vwwv-wwvv),\\
 [D_v,D_w]
   &\longleftrightarrow
      2\lambda(v,w)\bigl(w\otimes[[v,v],w]+v\otimes[[w,w],v]\bigr)\\
   &=\lambda(v,w)N\bigl(w\otimes[[v,v],w]\bigr).
\end{aligned}
\]
Thus every diagonal value with $\lambda(v,w)\ne0$ belongs to the
bracket image. Modulo this image in $V^{\otimes4}$, the diagonal
value is a polynomial in $v,w$ vanishing on a Zariski dense open set.
It therefore vanishes identically. Since $N$ acts by four on
$(\mathfrak d_g)_2$, this proves surjectivity.

The CE generators start in degree two. In degrees two and three the
cochains are dual to $(\Lg)_1$ and $(\mathfrak d_g)_2$, respectively.
The differential out of degree two is zero. The differential out of
degree three is injective by the bracket calculation.
\end{proof}

Let $Z_g$ be the universal cover of $Y_g$ and write
$h_g:H^*(Y_g)\to H^*(Z_g)^{J_g}$ for restriction. For a local system
with fibre $M$ we use the same notation with target
$(H^*(Z_g)\otimes M)^{J_g}$, fixing a lift of the basepoint.
Recall from \cref{lem:pi-one,lem:components} that $\pi_1Y_g=J_g$
and that $J_g\to\Gamma_g$ is surjective with finite kernel.
By \cref{lem:bracket},
\[
 V_{2,g}=(\Lg)_1=\Sym^3H_g\oplus H_g^\vee.
\]
As there, the cube $v^3$ corresponds to the derivation
$D_v(w)=\lambda_g(v,w)[v,v]$. We specify the clutching sign in
\cref{lem:TU}. We write $u_{i,g}$ also for $D_g^*u_{i,g}$ on $Y_g$.

\begin{lemma}\label{lem:coverproducts}
There is a natural $J_g$-equivariant identification
$H^2(Z_g)=V_{2,g}^\vee$. It extends to an isomorphism between the
subalgebras generated by degree two in $H^*(Z_g)$ and
$H^*_{\CE}(\Lg)$, compatible with stabilization. On stable invariants
these subalgebras give precisely $G_{\rm sel}$.
\end{lemma}

\begin{proof}
Pull \eqref{eq:delta} back along the universal cover
$\widetilde{BA_g}\to BA_g$, using fibration models. Both fibres are
simply connected, so the new total spaces model the universal covers.
The projection and the classes $u_{i,g}$ with trivialized coefficients
give a rational equivalence
\begin{equation}\label{eq:univsplit}
 Z_g\longrightarrow\widetilde{BA_g}\times
            \prod_{i\ge1} K(H_g^\vee,4i-2).
\end{equation}
Indeed, on fibres this follows from \cref{prop:comparison,lem:univ}.
One may truncate the product in each bounded range. Evaluation on
spheres is equivariant by the local coefficient construction, so we
need no equivariant choice of classifying maps for the $u_{i,g}$.

The second coordinate in degree two uses the tangential convention
of \cite[(4.13) and Corollary~4.23]{BM20}. Collapsing $P_g$ is a
based homotopy equivalence, and a based map from $W_g$ to $BO$ lifts
uniquely to the orientation cover since $W_g$ is simply connected.
The class $u_{1,g}$ on $T_g$ vanishes on its constant section and
restricts on $K_g$ to the double suspension of $p_1$. These two
conditions fix the scale and rule out adding a trace of the
derivation coordinate. Replacing the bundle by its stable inverse
would change a symbol with $s$ labels $p_1$ by $(-1)^s$.

The universal cover of $BA_g$ is coformal with homotopy Lie algebra
$\dg$ by \cite[Corollary~3.13 and the discussion preceding
Proposition~5.6]{BM20}, since $W_g$ is a wedge of spheres up to
homotopy. Hence \eqref{eq:univsplit} gives coformality of $Z_g$ with
homotopy Lie algebra $\Lg$. On this Lie algebra the $J_g$-action
factors through $\Gamma_g$, and stabilization extends both summands
by zero, by \cite[Propositions~5.6 and~7.7]{BM20} and
\eqref{eq:glueu}. Hurewicz gives the degree-two identification.

The natural Quillen spectral sequence of coalgebras
\cite[\S\S2.2--2.4]{BM20} collapses by coformality. Dualizing its
filtration degreewise gives a decreasing multiplicative filtration
$F^\bullet$ on $H^*(Z_g)$ with associated graded $H^*_{\CE}(\Lg)$
graded by CE length. Every linear cochain has degree at least two.
Thus
\[
 F^{m+1}H^{2m}(Z_g)=0,\qquad
 F^m H^{2m}(Z_g)=\operatorname{gr}^m H^{2m}(Z_g).
\]
In degree $2m$ and length $m$ the cochains are products of closed
degree-two linear cochains. Their images span the quotient by incoming
boundaries. Multiplicativity therefore identifies the actual products
on the cover, with exactly these relations, without splitting any
other filtration step.

The vertices in such products are trivalent or univalent with label
$p_1$. For a connected component of rank $n$ with $s$ ends and
$\ell$ internal vertices, put $w=\sum_v(\operatorname{val}(v)-2)
=2(n-1)+s$, summing over internal vertices. Its degree before adding
labels is $w+\ell$, so the group homology degree of
\cref{sec:graphs} is $w-\ell$. This nonnegative integer vanishes
exactly for trivalent internal vertices, including the single edge
with none. It adds under disjoint union. The stable invariant
calculation thus gives precisely the selected algebra, including
products of its connected generators.
\end{proof}

\begin{proposition}\label{prop:graphprojection}
For each $N$ and all sufficiently large $g$, restriction
induces an algebra isomorphism
\[
 (R/B^+R)^{\le N}\xrightarrow{\ \cong\ }\bigl(H^*(Z_g)^{J_g}\bigr)^{\le N}.
\]
The inclusion of $G_{\rm sel}$ into this quotient specified by
\cref{lem:coverproducts} extends to a filtered isomorphism
$\Free(\mathcal V)\cong R/B^+R$.
\end{proposition}

\begin{proof}
Let $\widehat Y_g$ be the cover classified by $\alpha_g$, as in the
proof of \cref{prop:model}. The covering
$Z_g\to\widehat Y_g$ has finite deck group $\ker(J_g\to\Gamma_g)$.
Transfer therefore identifies
$H^*(\widehat Y_g)^{\Gamma_g}$ with $H^*(Z_g)^{J_g}$.
By \cref{prop:model}, restriction to the former invariant space is
surjective. In a fixed bounded range the kernel on $R$ is $B^+R$ for
large $g$ by the proof of \cref{thm:main}. This proves the first assertion.

The filtration of \cref{lem:coverproducts} gives a natural injection
\[
 \operatorname{gr}\bigl(H^q(Z_g)^{J_g}\bigr)
 \lhook\joinrel\longrightarrow
 \bigl(\operatorname{gr}H^q(Z_g)\bigr)^{J_g}
       \cong H^q_{\CE}(\Lg)^{\Gamma_g}.
\]
The source and target have equal finite dimensions by the first
assertion and \cref{sec:graphs} in the range under consideration.
Hence this is an isomorphism, compatible with products and
stabilization. Passing degreewise to the stable filtration identifies
its associated graded algebra with the graph algebra.

Each connected symbol is homogeneous in length, since its rank, labels
and group homology degree determine the number of vertices. For the
selected symbols take the representatives in the last possible
filtration step from \cref{lem:coverproducts}. For a homogeneous basis
of the remaining generator spaces take arbitrary representatives in
the indicated filtration steps. Multiplication gives a filtered map
inducing the identity on associated graded. It is an isomorphism since
the filtration is finite in each degree.
\end{proof}

Fix such a comparison and let $r:R\to\Free(\mathcal V)$ be the
quotient followed by its inverse. For a selected symbol the condition
$r(a)=z_{n,s}$ is independent of all choices on the other generators.

\subsection{Quadratic relations and twisted classes}

Fix $g\ge1$. Put $H=H_g$, $\lambda=\lambda_g$, $F=V_{2,g}$ and
$\mathscr P=\Sym(F^\vee)$. Write $\sharp:H^\vee\to H$ for the inverse of the
form. For the contractions we use two linear CE cochains
\begin{equation}\label{eq:AB}
 A(D_v,\varphi)=2v^{\otimes3},\qquad
 B(D_v,\varphi)=\varphi^\sharp,\qquad \varphi\in H^\vee.
\end{equation}
Here $A$ extends by polarization and both maps are equivariant.
They have cohomological degree two, with their tensor coefficients
placed in degree zero. Write $P_{12|34}(A)$ for the tensor obtained
by contracting one slot of each of two copies of $A$ against the other,
leaving slots $1,2$ on the first vertex and $3,4$ on the second.
Permuting the slots gives the other resolutions. Set
\[
 Q=P_{14|23}(A)-P_{12|34}(A)\in\Sym^2(F^\vee)\otimes H^{\otimes4}.
\]

\begin{lemma}\label{lem:quadratic}
The subalgebra generated by degree two in $H^*_{\CE}(\Lg)$ is $\mathscr P/I$,
where $I$ is generated by the components of $Q$.
\end{lemma}
\begin{proof}
Let $K$ be the linear degree-three cochain given by the inclusion
$(\dg)_2\subset H\otimes\mathbb L_3(H[1])\subset H^{\otimes4}$,
forgetting shifts. The calculation in \cref{lem:bracket} gives
\[
 K([D_v,D_w])=4\lambda(v,w)(wvvw-wwvv+vwwv-vvww)
             =\langle Q,(sD_v)(sD_w)\rangle ,
\]
where juxtaposition on the right of the first equality denotes tensor
product and $s$ denotes suspension. The two shuffles give the two
orders of the vertices, so the pairing is twice the averaged bilinear
polarization. Cubes span and both sides vanish on abelian inputs.
Hence $Q=\pm d_{\CE}K$, with the sign set by the CE convention.
Permuting slots gives the relation with the third resolution.

The components of $K$ span all degree-three linear cochains by
injectivity. A boundary of degree $2m$ and length $m$ comes from degree
$2m-1$ and length $m-1$, since the internal differential is zero.
For $m\ge2$ this requires one degree-three factor and $m-2$ degree-two
factors. For $m<2$ there is no boundary. This proves the presentation.
\end{proof}

Let $W=W_g$. Use the pointed family $E^\circ=B(*,A_g,W)\to BA_g$
with section $\tau$ at a point of $P_g$, taking a fibration replacement
relative to the section. Collapsing $P_g$ gives the pointed fibre of
\cref{lem:univ} up to equivalence. For a local system $M$ on the base
write $\delta_M$ for the single-row Serre isomorphism
\[
 H^{j+2}(E^\circ,\tau;M)\xrightarrow{\ \cong\ }
 H^j(BA_g;H^\vee\otimes M),
\]
suppressing pullbacks. Let $\eps^\circ$ correspond to $\id_H$ under
$\delta_H$ in degree two. Define classes on $Y_g$ by
\begin{equation}\label{eq:TU}
 T=\rho_g^*(\sharp\otimes1\otimes1)_*
         \delta_{H^{\otimes2}}\bigl((\eps^\circ)^2\bigr)
     \in H^2(Y_g;H^{\otimes3}),\qquad
 U=\sharp_*u_{1,g}\in H^2(Y_g;H).
\end{equation}

\begin{lemma}\label{lem:TU}
With the conventions below, $h_g(T)=A$ and $h_g(U)=B$. Moreover,
$T$ is symmetric in its three slots on $Y_g$.
\end{lemma}
\begin{proof}
The assertion for $U$ follows from \eqref{eq:univsplit}. The class
$T$ factors through the first coordinate there, so it suffices to
evaluate its defining class on spheres in $BA_g$.

Represent a sphere by a clutching loop $\gamma:S^1\to A_g$ based at
the identity. Trivialize over two disks and retract the first onto
its centre. This gives the homotopy pushout
\[
 E_\gamma=W\cup_\gamma(D^2\times W),\qquad
           (t,w)\sim\gamma_t(w)\quad(t\in S^1).
\]
Orient the remaining disk by the base. For a based map
$u:D^2/\partial D^2\to W$, the map $1\times u$ after collapsing the
section gives $W\cup_{\rho_u}D^4\to E_\gamma/\tau$, with
\[
 \rho_u(t,x)=
 \begin{cases}
 \gamma_t(u([x])) & (t,x)\in S^1\times D^2,\\
 * & (t,x)\in D^2\times S^1.
 \end{cases}
\]
After collapsing $W$ this is $S^2\wedge u$. As $H^3(W)=H^4(W)=0$,
pairing the relative edge map with the base sphere and the class of
$u$ amounts to evaluation on the top cell.

We check the derivation coordinate with the boundary orientation on
$D^2\times D^2$, using the attaching map of the oriented product to
define the Whitehead product. Put $X=S^1\ltimes W=(S^1\times W)/
(S^1\times *)$, with projection $p:X\to W$ and inclusion $j:W\to X$
over the basepoint of $S^1$. Replace $\gamma_t(u([x]))$ in $\rho_u$
by $(t,u([x]))$ to obtain $q_u:S^3\to X$. Its Hurewicz image is
$[S^1]\times u$, and $pq_u$ extends over $D^2\times D^2$ by
$(t,x)\mapsto u([x])$. These two properties determine the suspended
letter rationally. Indeed the half-smash distributes over wedges and
$S^1\ltimes S^2\simeq S^2\vee S^3$, since the retraction makes the
attaching map of its three-cell null. The Hurewicz kernel in $\pi_3X$
is thus $j_*\pi_3W$, on which projection is an isomorphism.

In the free model of \cite[Theorem~3.6]{BM20} the suspended letters
project to zero, since projection corresponds to the constant loop.
Normalize them by the homology classes $[S^1]\times u$. Composing
$q_u$ with the adjoint of $\gamma$ now represents the derivation value
$D_\gamma(u)$ by \cite[Theorem~3.6 and Propositions~3.7, 5.6]{BM20}.
Naturality in degree one also follows from \cite[Theorem~4.1]{Kra22}
because $W$ and $\partial W$ are co-$H$-spaces.
We take $[v,v]$ to correspond to the Whitehead square with the
orientation just specified. A common change of scale $c\ne0$ on
degree-one derivations extends to a Lie automorphism by multiplication
by $c^r$ in degree $r$.

For $x,y\in H^\vee$, pair $(\eps^\circ)^2$ with $x\otimes y$.
The two factors on the cone extend $x,y$ uniquely, so their product
evaluates on the top cell as the mixed Hopf invariant of $\rho_u$.
For $D_v$ the result is
\[
                    2\lambda(v,u)x(v)y(v).
\]
Indeed, folding the two bottom spheres of $S^2\times S^2$ to $v$
gives $[v,v]$ and the two cross terms each contribute $x(v)y(v)$.
Precomposing the attaching map by a degree map multiplies this value
by its degree. For integral $u,v$ one may represent a positive multiple
of $D_v$ by a clutching loop and then divide by that multiple, since
$\pi_3W$ is torsion-free. Raising the remaining index gives
$2v^{\otimes3}$, as claimed.

For later use let $M$ be a $\Gamma_g$-module on which $-I$ acts by
$-1$. The finite kernel and the central involution give
$H^p(J_g;M)=H^p(\Gamma_g;M)=0$ for every $p$. In the cover spectral
sequence $H^1(Z_g)=0$, so only $(0,2)$ can contribute in degree two
and both possible outgoing differentials have zero targets. Hence
\begin{equation}\label{eq:oddedge}
 h_g:H^2(Y_g;M)\xrightarrow{\ \cong\ }\Hom_{J_g}(F,M).
\end{equation}
For $M=H^{\otimes3}$ this implies symmetry of $T$ on $Y_g$.
\end{proof}

\subsection{Associativity and restriction to the cover}

Pull the pointed family back to $Y_g$ and denote its projection by $p$.
Use the same symbols for the pulled-back class $\eps^\circ$ and for
the edge map $\delta_M$. Put $D_M=(\sharp\otimes1)_*\delta_M$.

\begin{lemma}\label{lem:assoc}
For every $g\ge1$,
\[
 P_{12|34}(T)=P_{14|23}(T)\quad\text{in }H^4(Y_g;H^{\otimes4}).
\]
\end{lemma}
\begin{proof}
The raised edge map is invertible with
\begin{equation}\label{eq:raise}
 D_M^{-1}(\beta)=\lambda_*(\eps^\circ\smile p^*\beta),
 \qquad \beta\in H^j(Y_g;H\otimes M),
\end{equation}
where we contract the first $H$-slot of $\beta$. Indeed the fibre
class of $\eps^\circ$ is the identity, and the edge map respects
multiplication by base classes and pairings of coefficients. The
single nonzero relative fibre row leaves no filtration ambiguity.

Label the factors of $(\eps^\circ)^3$ by $2,3,4$ and call the raised
index under $D_{H^{\otimes3}}$ slot $1$. Expand the product of
factors $2,3$ by \eqref{eq:raise} with $\beta=T$. The remaining two
fibre factors give another copy of $T$, hence the result is
$P_{14|23}(T)$. Expanding $3,4$ first gives $P_{12|34}(T)$ by
symmetry of $T$. The two products agree by associativity.
\end{proof}

Recall that $\mathcal R_g$ is spanned by complete contractions
\[
 c_*(\alpha_1\smile\cdots\smile\alpha_m),\qquad
 \alpha_i\in H^2(Y_g;H^{\otimes b_i}),\qquad b_i\in\{1,3\},
\]
including the empty product. Here $c$ pairs all slots using $\lambda$,
allowing two slots at the same vertex to be paired.

Taking $M=F$ in \eqref{eq:oddedge} gives a unique class
\begin{equation}\label{eq:wg}
 w_g\in H^2(Y_g;F),\qquad h_g(w_g)=\id_F,\qquad
 A_*w_g=T,\qquad B_*w_g=U .
\end{equation}
The last two identities follow by naturality and \cref{lem:TU}.

\begin{proposition}\label{prop:contract}
For every $g\ge1$, stabilization pulls $\mathcal R_{g+1}$ into
$\mathcal R_g$, and restriction $h_g$ identifies $\mathcal R_g$ with
the invariant part $(\mathscr P/I)^{\Gamma_g}$ of the subalgebra generated by
$H^2(Z_g)$. Consequently $r$ maps the degreewise limit $\mathcal R$
isomorphically onto $G_{\rm sel}$.
\end{proposition}
\begin{proof}
We first check stabilization.
Over $Y_g$ write $H_{g+1}=H_g\oplus H_1$ with $H_1$ constant.
Choose a loop in $Y_1$ acting by $-I$ on $H_1$, using
\cref{lem:components}. Under the boundary sum map $Y_g\times Y_1\to
Y_{g+1}$ it gives a homotopy of $\sigma_g$ to itself, so parallel
transport fixes each restricted twisted class. On terms with $j$
new slots this transport acts by $(-1)^j$. Hence only terms with an
even number of new slots survive. Each has one or three old slots
and constant tensors in the new slots. Mixed pairings vanish by
orthogonality. Pairing the new slots among themselves contributes
scalars multiplying old contractions. This argument retains the
terms with two new slots.

We next identify the image on the cover.
For $f\in(\Sym^m F^\vee)^{\Gamma_g}$ put
$E_m(f)=f_*(w_g^{\smile m})$, using the symmetric multilinear form
obtained by averaging. This defines a multiplicative evaluation
because $w_g$ has even degree. Every complete contraction has this
form by \eqref{eq:oddedge}.

For the converse, $(A,B)$ identifies $F$ with an equivariant summand
of $H^{\otimes3}\oplus H$. For $g\ge2$, $\Gamma_g$ is Zariski dense
in $O_g$. For $g\ge3$ this was shown in \cref{sec:range}. For $g=2$
use the determinant form on two-by-two matrices. The left and right
actions of $\mathrm{SL}_2(\Z)$ are jointly dense in the special
orthogonal group, since $\mathrm{SL}_2^2$ maps to it with finite
kernel and both groups have dimension six. Transposition has
determinant $-1$. Extend $f$ by the projection onto the indicated
summand. The first fundamental theorem \cite[Theorem~3.1]{LZ} then
expresses its evaluation by complete pairings.

For $g=1$, $\Gamma_1$ is generated by $-I$ and the swap of the
hyperbolic basis, as in \cref{lem:components}. The two eigenlines of
the swap in $H$ have independent signs. Each of their characters
occurs three times in $F$. Invariant polynomials are therefore
generated by products of two coordinates with the same character.
Each coordinate defines an equivariant map to the corresponding
eigenline in $H$, where the form is nonzero. Hence these products
are also obtained from contractions.

By \cref{lem:coverproducts,lem:quadratic}, $h_gE_m(f)$ is the class
of $f$ in $\mathscr P/I$, with no factorial since $w_g$ restricts to the
identity. Invariants lift along this quotient by reductivity for
$g\ge2$ and by averaging for $g=1$. To check injectivity, suppose
$f\in(I\cap\Sym^m F^\vee)^{\Gamma_g}$, with $m\ge2$. Choose an
invariant preimage $b$ under the surjection
\[
 (H^{\otimes4})^\vee\otimes\Sym^{m-2}F^\vee\longrightarrow
 I\cap\Sym^m F^\vee,\qquad
 \beta\otimes p\longmapsto\langle\beta,Q\rangle p .
\]
Evaluating gives
\[
 E_m(f)=b_*\bigl((P_{14|23}(T)-P_{12|34}(T))
                         \smile w_g^{\smile(m-2)}\bigr)=0
\]
by \cref{lem:assoc}. The full tensor $b$ defines the coefficient
pairing, even when its individual factors are not invariant. In
degrees zero and one the ideal vanishes.
The resulting isomorphisms are compatible under restriction by
the stabilization argument above and naturality of $h_g$. The limit assertion follows
from \cref{lem:coverproducts,prop:graphprojection}.
\end{proof}

\subsection{Normalization of connected graph classes}

For $n+s\ge2$, let $G$ be a connected graph of rank $n$ with $s$
univalent vertices of colour $p_1$ and $t=2n-2+s$ trivalent vertices.
We allow loops, parallel edges and the graph consisting of a single edge.
Insert $A$ at every trivalent vertex and $B$ at every univalent vertex,
pairing along each edge by $\lambda$. This gives a closed CE cochain
$Z_{G,g}$ of degree $2(t+s)$, using the shuffle product without
division by graph symmetries.

\begin{proposition}[Normalized primitive graph classes]\label{prop:primitives}
The classes $[Z_{G,g}]$ depend only on $(n,s)$ and restrict compatibly
in $g$. Their stable class is a nonzero generator of the connected
line indexed by $H_0(A_{n,s})$ with all $s$ labels equal to $p_1$.

Replace $A,B$ by $T,U$ in the contraction for $Z_{G,g}$ and denote
the result by $a_G(g)$. Then
\[
 h_g(a_G(g))=[Z_{G,g}],\qquad
 a_G(g)=a_{n,s}(g)=i_g^*a_{n,s},\qquad
 a_{n,s}=(r|_{\mathcal R})^{-1}(z_{n,s}).
\]
These classes satisfy the primitive identity
\[
 \sigma_{g,h}^*a_{n,s}(g+h)=
      \pr_1^*a_{n,s}(g)+\pr_2^*a_{n,s}(h)
 \qquad(g,h\ge1).
\]
\end{proposition}
\begin{proof}
\emph{Normalization.}
Both cochains in \eqref{eq:AB} restrict along extension by zero to
the corresponding cochains valued in the old tensor slots.
By \cref{lem:quadratic} the three resolutions of a four-slot vertex
differ by boundaries. Multiplying by other closed factors and
contracting, including self-pairings, preserves this equality in
cohomology.

Cut the $n$ edges outside a spanning tree, marking their ends in
pairs. Any two trivalent trees with the same $s+2n$ marked ends are
related by the resolution moves. Indeed an elementary move shortens
the path between two chosen ends until they share a vertex. Collapse
that pair and argue by induction, starting with the single edge.
Rejoining the cut pairs proves independence of $G$.

We determine support and scale using the chain description of
\cref{sec:graphs} and \cite[Proposition~6.6 and Theorem~9.14]{BM20}.
For each graph $D$ with the same vertex counts, possibly disconnected,
assign a distinct hyperbolic pair to each edge in sufficiently large
genus. Put one vector at each flag. At a univalent vertex with vector
$x$ take $\lambda(x,-)$. At a trivalent vertex with vectors $x,y,z$
take
\[
 \eta(x,y,z)(w)=\lambda(x,w)[y,z]+\lambda(y,w)[z,x]
                                      +\lambda(z,w)[x,y].
\]
Let $c_D$ be the ordinary product of these suspended chain generators.
Since $\eta(v,v,v)=3D_v$, the tensor $A(\eta(x,y,z))$ is the sum
of all six permutations of $x\otimes y\otimes z$. Consequently
\begin{equation}\label{eq:graphpair}
 \langle Z_{G,g},c_D\rangle=\#\operatorname{Iso}(G,D).
\end{equation}
The shuffles enumerate vertex bijections of matching valences. The six
permutations enumerate flag bijections at a trivalent vertex. A term
is one precisely if each edge receives a matched pair, and is zero
otherwise. Here graph isomorphisms preserve incidence, edge pairing
and vertex colours, with indistinguishable $p_1$ ends.

The calculation also holds for disconnected $G$. By orthogonal
invariant theory the contractions for all such graphs span the
invariant cochains of this vertex type. Thus \eqref{eq:graphpair}
gives a diagonal perfect pairing with the corresponding coinvariant
chains. A connected contraction vanishes on disconnected chains.
Since the differential preserves connected components with their
ranks and labels, only the specified connected line can occur.

To see nonvanishing, in stable coinvariants set
\begin{equation}\label{eq:theta}
 \Theta_{n,s}=\sum_{[D]}\frac{c_D}{|\operatorname{Aut}(D)|},
\end{equation}
summing over connected graphs of the given type. This pairs to one
with every $Z_G$ of this type. It is a cycle. Indeed, every boundary
at maximal length is a polynomial combination of components of $Q$
by \cref{lem:quadratic}. For an invariant boundary take the combination
invariant as in \cref{prop:contract}. Extending the coefficient
functional to tensor powers and applying the first fundamental theorem
expresses the boundary as a sum of contractions with one $Q$.
Each is a difference of two graphs with identical component data.
Their pairings with $\Theta_{n,s}$ agree, proving the claim about
the connected line.

We normalize $\epsilon_{n,s}$ so that $z_{n,s}=[Z_G]$ pairs to one
with \eqref{eq:theta}. This uses graph chains alone. With numbered
ends the analogous sum maps to $s!\Theta_{n,s}$ on forgetting the
numbers by orbit--stabilizer. In degree four the single edge and the
loop with one leg each have automorphism group of order two. For
$(n,s)=(2,0)$ one has
\[
 \Theta_{2,0}=\tfrac1{12}c_{\theta}+\tfrac18c_{\rm db},
\]
where $\theta$ has three parallel edges and the second graph has one
loop at each end of a single edge. These weights include loop reversals.

\emph{Geometric realization.}
The identity $h_g(a_G(g))=[Z_{G,g}]$ follows from
\cref{lem:coverproducts,lem:TU}. By \cref{prop:contract} and the
normalization above, the classes are
independent of $G$ and compatible under stabilization at every genus.
Their stable graph image is $z_{n,s}$ by the normalization just fixed.

Under boundary connected sum $T$ pulls back to the sum of the two
classes included in the respective coefficient summands. Indeed,
in degree two this equality can be checked on the product of universal
covers. The argument for \eqref{eq:oddedge} applies to the product
using $(-I,-I)$ on the triple tensor, and both covers have vanishing
first cohomology. It suffices to evaluate on $\pi_2$ of each factor.
In the clutching description of \cref{lem:TU}, a loop from one factor
acts as the identity on the other summand. Its derivation therefore
extends by zero on that summand. The corresponding formula for $U$ follows from
\eqref{eq:glueu}. Every mixed assignment to the vertices of a
connected graph has an edge joining orthogonal summands. Only the
two constant assignments survive.
\end{proof}

\section{Smooth restriction and the choice of lifts}\label{sec:smooth}

Each connected graph normalized as in \cref{prop:primitives} restricts
to a single MMM class. We compute this class at finite genus, pass
to the telescope and use the family signature theorem to compare lifts.

\subsection{Smooth restriction of graph classes}
Write $\pi_g:\bar E_g\to\mathcal X_g$ for the universal smooth bundle
capped with the product disk bundle. Its centre section $\sigma$ has a
framed vertical tangent bundle. Put $e=e(T_{\pi_g}\bar E_g)$ and $p=p_1(T_{\pi_g}\bar E_g)$.

\begin{lemma}\label{smooth}
For $n,s\ge0$ with $n+s\ge2$ there is a unique class $\kappa_{n,s}$ with
$\tau_g^*\kappa_{n,s}=\kappa_{n,s}(g)=(\pi_g)_!(e^np^s)$ for every $g$.
These classes give
\[
 S=\Q[\kappa_{n,s}\mid n+s\ge2],\qquad
 |\kappa_{n,s}|=4(n+s-1).
\]
In every bounded degree range $\tau_g^*:S\to H^*(\mathcal X_g)$ is
injective for all sufficiently large $g$.
\end{lemma}
\begin{proof}
Apply the dimension-four limit statement of the published
\cite[Theorem~3.15]{KRW20} with empty indexing set and the spin
tangential structure $\theta:B\Spn(4)\to BSO(4)$.
The space $B\Spn(4)$ is $3$-connected and a spin structure on a disk
extends over the sphere, as required in \cite[Assumption~3.13]{KRW20}.
The spin covering induces a rational cohomology equivalence, so
$H^*(B\Spn(4))=\Q[e,p_1]$.

Here is the identification of the component and of the generators.
Fixing the cap is equivalent by collar straightening to fixing the
boundary of $W_g$. The even form makes $W_g$ spin, and the relative
space of lifts is weakly contractible since
$H^i(W_g,\partial W_g;\Z/2)=0$ for $i=0,1$. The structure map to
$B\Spn(4)$ is $2$-connected. Adding the twice-punctured $S^2\times S^2$
along a collar gives our stabilization. Its standard pair of
$S^2\times D^2$ neighbourhoods has cores meeting once and the spin
structures agree with those induced by tubular embeddings in $\R^4$.
Thus the stable comparison of \cite[Theorem~1.5]{GRW17} applies to this
component, as explained in \cite[(8) and the subsequent discussion]{KK25}
with $Z=S^4$.

On the resulting component of $\Omega^\infty MT\theta$, the positive-degree
cohomology suspensions of $u_{\mathrm{Th}}e^np_1^s$ are the polynomial
generators, where $u_{\mathrm{Th}}$ has degree $-4$. They are primitive
and hence unchanged by translation between components. Capping the
family in the parametrized Pontryagin--Thom construction
\cite[\S7]{GRW17} pulls them back to $(\pi_g)_!(e^np^s)$ by the Thom
formula \cite[identity following Theorem~2.4]{ERW15}. Equivalently,
these products of MMM classes correspond to the labelled partitions of
the empty set in \cite[\S\S3.2--3.3, 3.7]{KRW20}.

Homology commutes with the telescope. Duality over $\Q$ gives
$S^k=\varprojlim_g H^k(\mathcal X_g)$, proving uniqueness. In any
bounded range the kernels of restriction form a descending sequence of
subspaces of a finite-dimensional space with zero intersection. Hence
they eventually vanish.
\end{proof}

To compute the smooth image of a connected graph, fix $g$ and abbreviate $H=H_g$, $\lambda=\lambda_g$. Let
$\eps\in H^2(\bar E_g;\pi_g^*H)$ restrict to the identity tensor on
every fibre and to zero on $\sigma$. This determines $\eps$ uniquely.
Indeed the Serre sequence relative to the section has only rows two and
four, so the identity in bidegree $(0,2)$ survives and has a unique lift.

\begin{proof}[Proof of \cref{thm:smooth}]
\emph{Restriction of the vertex classes.}
We first show that the two block classes of \eqref{eq:TU} satisfy
\[
 \iota_g^*T=(\pi_g)_!(\eps^3),\qquad
 \iota_g^*U=(\pi_g)_!(\eps p).
\]
We identify the bundle in the evaluation of $p_1$. Write
$D=\Diff_\partial(W_g)$. On a collared smooth simplex
$F(y,x)=(y,f_y(x))$, use a collared smooth real parameter $b(y)$ and set
\[
 D_bF(y,x)=
 \begin{pmatrix}
  \id&0\\ b(y)D_yf_y(x)&D_xf_y(x)
 \end{pmatrix}.
\]
The collar splits off each face normal with identity action.
Using the same $b$ in every factor gives $D_b(FG)=D_bF\,D_bG$
over the composite, by the chain rule. Thus in bar degree $q$ we
can use collared smooth simplices of $D^q\times\R$ as a common source
for the two derivatives \cite[\S\S1.4, 1.6, 1.9]{Kra22}.

Forgetting the last parameter is a weak equivalence in every bar degree.
To see this, the smooth-to-ordinary singular comparison for $D^q\times\R$
is a retract of the comparison for $D^{q+1}$, which is a weak
equivalence by \cite[\S1.4]{Kra22} applied to disjoint copies of $W_g$.
For the retraction take the logarithm of the Jacobian of the last
diffeomorphism at a fixed interior point, using a positive volume form.
A section is the time-$t$ flow of a compactly supported vector field
equal near the point to $\tfrac14\sum_i x_i\partial_{x_i}$ in centred
coordinates. At the point its Jacobian is $e^t$. These maps preserve
smooth families and their collars. The ordinary singular comparison
now reduces the assertion to contractibility of $\R$.
After realization the two constant sections induce the same maps on
cohomology with local systems pulled back from the base, since both
invert pullback by the projection. They give the total derivative at
$b=1$ and the stabilized vertical derivative at $b=0$.

For the vertical derivative use $B(Z_{P_g},D,W_g)$, with the action
induced by \eqref{eq:framed-bars}. Forgetting the weakly contractible first
variable gives a weak equivalence to the punctured smooth total space.
The map to the evaluation family $U_g$ of \cref{lem:univ} sends
$(z;f_1,\ldots,f_q;x)$ to $(\bar z;f_1,\ldots,f_q;[x])$, where
$\bar z$ is projection to $BL$. If $(f,u)$ is the product of the lifted
diffeomorphisms, the corresponding map on frames is
\[
 (z;f_1,\ldots,f_q;x,h)\longmapsto z(fx)u(x)h .
\]
It is $L$-equivariant. The first face uses the action on $Z_{P_g}$,
the last uses the action on frames, and the interior faces use the
chain rule. This identifies the evaluation class with the vertical
$p_1$ relative to $P_g$. The quotient $W_g\to W_g/P_g$ induces the
identity under the degree-two identification. The cap joins $\sigma$
to the section in $P_g$, so uniqueness in the relative sequence also
identifies the restriction of $\eps$ with the image of $\eps^\circ$.

For $c=\eps^2$ or $p$, put $v=\iota_g^*T$ or $\iota_g^*U$, respectively.
On the punctured family the inverse of the raised edge isomorphism
is cup product with $\eps^\circ$ followed by contraction of the first
slot, since $\eps^\circ$ is the identity on the sole relative fibre row.
Thus $c-\lambda(\eps,\pi_g^*v)$ vanishes there. Its product with
$\eps$ vanishes on $\bar E_g$ by relative cup product for the two
pieces thickened along their common collar, since $\eps$ vanishes on
the cap. Integrating and using $(\pi_g)_!(\eps^2)=\lambda^{-1}$,
the inverse intersection tensor, gives $(\pi_g)_!(\eps c)=v$.

\emph{Evaluation of connected graphs.}
We claim that for every $g\ge1$ and every connected graph $G$ of
rank $n$ with $s$ ends labelled by $p_1$ and all other vertices trivalent,
\[
 \iota_g^*a_G(g)=\kappa_{n,s}(g) \qquad (n+s\ge2).
\]
Write $K_a(c)=(\pi_g)_!(\eps^a c)$ for a monomial $c$ in $e,p$.
By the vertex formulas just proved, the tensors are $K_3(1)$ and $K_1(p)$.
The key point in applying \cite[Proposition~3.10]{KRW20} is that
all section terms vanish.

Put $u=\sigma_!(1)$. For the fibrewise diagonal $\Delta$ one has
\[
 \lambda(\eps_1,\eps_2)=\Delta_!(1)-\pr_1^*u-\pr_2^*u .
\]
Indeed the two sides agree on each fibre by Poincar\'e duality and
vanish on the two coordinate sections since $\sigma^*u=0$. They
agree on the union by Mayer--Vietoris, since restriction to the
intersection splits. Relative to this union the fibre quotient is
$\overline W_g\wedge\overline W_g$, with reduced cohomology starting
in degree four. Thus relative cohomology in degree four injects into
the cohomology of the relative fibre by the Serre sequence. On the
fibre it injects into absolute cohomology since the wedge has zero
third cohomology. This proves the formula. Diagonal pullback gives
$\lambda(\eps,\eps)=e-2u$.

Joining two vertices $K_a(c),K_b(d)$ therefore gives
$K_{a+b-2}(cd)$ up to section terms, and closing a loop on $K_a(c)$
gives $K_{a-2}(ec)$ up to a section term. The degree $2(a-2)+|c|$
starts at two, adds under joins and is unchanged by closing a loop.
In particular $a=1,2$ forces $|c|>0$. The terms involving $u$ evaluate
the remaining slots at the section. They vanish by $\sigma^*\eps=0$
unless the affected vertex has just one slot in a join or two in a loop.
In these cases the framing kills the positive-degree characteristic
monomial on the section. All degrees are even. Contracting a spanning
tree and then the $n$ remaining loops gives $K_0(e^np^s)$, also for
the single edge and for the loop with one labelled end.

\emph{Passage to the stable ring.}
By \cref{prop:contract,prop:primitives}, restriction
to the covers identifies $\mathcal R$ with $G_{\rm sel}$, with inverse
sending $z_{n,s}$ to the compatible primitive contraction $a_{n,s}$.
The finite-genus formula and uniqueness in \cref{smooth} give
$f(a_{n,s})=\kappa_{n,s}$. These classes freely generate $S$,
so $f|_{\mathcal R}$ is an isomorphism.
The lifts extend to a free presentation of $R$ over $B$. Indeed, lift
the remaining graph generators arbitrarily. Since $\ker r=B^+R$,
induction on degree gives generation, and the graded dimensions in
\cref{thm:main} give freeness.
\end{proof}

\subsection{Primitivity and the choice of lifts}

For a connected graded algebra $A$ put $QA=A^+/(A^+)^2$ and denote
the class of $v\in A^+$ by $[v]$. Define coefficients $\ell_{n,s}$ by
restricting the Hirzebruch class to oriented four-plane bundles,
\begin{equation}\label{eq:Lexpansion}
 \mathrm{L}_{m+1}(p_1,e^2,0,\ldots)
      =\sum_{n+s=m+1}\ell_{n,s} e^np_1^s\qquad(m\ge1).
\end{equation}
Odd powers of $e$ have coefficient zero. Setting one formal root equal
to zero in the characteristic series gives
\[
 \ell_{0,m+1}=[t^{2m+2}]\frac{t}{\tanh t}
 =\frac{2^{2m+2}B_{2m+2}}{(2m+2)!}\ne0 ,
\]
where $B_{2m+2}$ is the even Bernoulli number.

\begin{lemma}\label{lem:signature}
The arithmetic generators may be normalized to be primitive and satisfy
\begin{equation}\label{eq:signature}
 f(x_m)=\sum_{n+s=m+1}\ell_{n,s}\kappa_{n,s}\qquad(m\ge1).
\end{equation}
In particular $QB\to QS$ is injective.
\end{lemma}
\begin{proof}
On $B\Gamma_g$ split the real middle cohomology bundle into positive
and negative subbundles $H^+,H^-$. The space of such splittings is
contractible. Take
\[
 x_m(g)=2^{2m}\operatorname{ch}_{2m}
      \bigl((H^+-H^-)\otimes_{\R}\mathbb C\bigr).
\]
The form identifies the homology and cohomology conventions.
These classes add under orthogonal sum, so they are compatible with
adding a constant hyperbolic plane and give primitive stable classes.
The family signature theorem \cite[Theorem~2.6]{RW24}, with fibre
dimension four and index $m+1$, identifies their smooth pullbacks with
$(\pi_g)_!\mathrm{L}_{m+1}(T_{\pi_g}\bar E_g)$. Formula \eqref{eq:Lexpansion}
now gives \eqref{eq:signature}. Its right side has nonzero class in
$QS$ by \cref{smooth} and $\ell_{0,m+1}\ne0$. Since $(QB)^{4m}$
is one-dimensional, these classes give a basis of $QB$. Induction
on degree gives polynomial generators of $B$.
\end{proof}

\begin{lemma}\label{lem:primitive}
A primitive class in $(R^+)^2$ vanishes.
\end{lemma}
\begin{proof}
Fix $D$ and take $g\ge\max(3,D+1)$. By \cref{sec:constant}, both
$H^*(Y_g)$ and $H^*(Y_{2g})$ agree with $R$ through degree $D$. Pullback along
\[
 Y_g\xrightarrow{\Delta}Y_g\times Y_g
     \xrightarrow{\sigma_{g,g}}Y_{2g}
\]
defines an endomorphism $\Psi$ of this truncated algebra. Both axes of
the sum induce $g$ successive stabilizations. Indeed, present the sum
by inserting the pieces into parametrized holes of a disk. On either
axis there is one active piece, with the other split into $g$ fixed
copies of $W_1$. An isotopy of the holes extends relative to the outer
collar and identifies the inclusions up to inner conjugation, which
induces homotopic maps of classifying spaces.

The two axis terms of the K\"unneth decomposition thus give $2v$
for $v$ of positive degree, while the mixed terms pull back to
decomposables. Writing $I$ for the positive ideal, $\Psi$ acts by
$2^j$ on $I^j/I^{j+1}$ by multiplicativity. But $\Psi(v)=2v$ for
a primitive $v$. A nonzero $v\in I^2$ has nonzero image in some
$I^j/I^{j+1}$ with $j\ge2$, a contradiction. Taking $D$ at least
the degree of $v$ proves the result.
\end{proof}

\begin{proof}[Proof of \cref{thm:choices}]
A choice of lifts determines a unique graded map
$\eta:G_{\rm sel}\to R$ with $r\eta$ the inclusion. Write
$\eta_0=(r|_{\mathcal R})^{-1}$. For $n+s=m+1$ there is a unique
scalar $\lambda_{n,s}$ such that
\begin{equation}\label{eq:chosen}
 [\eta(z_{n,s})-a_{n,s}]=\lambda_{n,s}[x_m]\quad\text{in }(QR)^{4m}.
\end{equation}
Indeed $\ker r=B^+R$ maps in this degree to the line spanned by
$[x_m]$, nonzero by \cref{lem:signature}. For a primitive lift,
subtracting $a_{n,s}+\lambda_{n,s}x_m$ leaves a primitive decomposable,
which vanishes by \cref{lem:primitive}. Conversely every such sum is
primitive. Since $f(x_m)\ne0$, the prescribed smooth image forces
$\lambda_{n,s}=0$.

Use the corresponding ordered bases $[z_{n,s}]$ and $[\kappa_{n,s}]$
in degree $4m$. Let $\boldsymbol\ell$ and $\boldsymbol\lambda$ be the
columns of coefficients in \eqref{eq:Lexpansion} and \eqref{eq:chosen}.
By \eqref{eq:signature} the matrix of $Q(f\eta)$ is
$\id+\boldsymbol\ell\boldsymbol\lambda^{\mathsf t}$. Its determinant
vanishes precisely when
\begin{equation}\label{eq:hyperplane}
 1+\sum_{n+s=m+1}\ell_{n,s}\lambda_{n,s}=0 .
\end{equation}
All scalars in \eqref{eq:chosen} vary independently by adding multiples
of $x_m$. Thus \eqref{eq:hyperplane} cuts out a proper affine hyperplane
in the space of choices. Finally $G_{\rm sel}$ and $S$ are polynomial
algebras of the same finite dimension in each degree. An isomorphism
on indecomposables gives surjectivity by degree induction and hence
an isomorphism. The converse is immediate.

If \eqref{eq:hyperplane} holds, adding $x_m$ to the lift of
$z_{0,m+1}$ changes the left side by $\ell_{0,m+1}\ne0$. This
restores invertibility on indecomposables in degree $4m$ and leaves
all other degrees unchanged.
\end{proof}

\paragraph{Prescribing both images.}
Put $J=f(B^+)S$. Since $f$ is onto, $f(\ker r)=f(B^+R)=J$,
so $f$ induces $\bar f:\Free(\mathcal V)\to S/J$.
For homogeneous $z\in G_{\rm sel}$ and $v\in S$ of the same degree,
there is a lift $a$ with $r(a)=z$ and $f(a)=v$ exactly when
$\bar f(z)=v\bmod J$. Indeed, all lifts differ from $\eta_0(z)$
by elements of $\ker r$ in that degree.
Under $f\eta_0$, the generators of $J$ in \eqref{eq:signature}
correspond to
\[
 \sum_{n+s=m+1}\ell_{n,s}z_{n,s}\qquad(m\ge1).
\]
These generate $\ker(\bar f|_{G_{\rm sel}})$ and form a regular
sequence since each eliminates $z_{0,m+1}$ with nonzero coefficient
and the sets of variables are disjoint.

\paragraph{Low-degree examples.}
For $V=\tr_{12}T$, the contractions in \cref{prop:primitives} give
in every genus
\[
 a_{2,0}(g)=\lambda(V,V)=\langle T,T\rangle,\qquad
 a_{1,1}(g)=\lambda(V,U),\qquad a_{0,2}(g)=\lambda(U,U),
\]
where the brackets pair all three slots. Since
$\mathrm L_2=(7e^2-p_1^2)/45$, the exceptional hyperplane is
$45+7\lambda_{2,0}-\lambda_{0,2}=0$ and $7z_{2,0}=z_{0,2}$ modulo
$\ker\bar f$.

These three stable contractions and $x_1$ span $R^4$. Indeed,
linear degree-four CE cochains have five slots and hence no
$(-I)$-invariants. Products of degree-two coordinates give the
three graph types above, and positive stable arithmetic degrees
start at four. Thus \cref{smooth,lem:signature} give
\[
 \ker(f:R^4\longrightarrow S^4)
     =\Q\langle45x_1-7a_{2,0}+a_{0,2}\rangle .
\]
No lift of $z_{2,0}$ lies in this kernel.

The same calculation shows why primitivity is necessary in degree
eight. Let $b$ denote the displayed generator of the kernel. The free presentation of $R$ in
the proof of \cref{thm:smooth} shows that $x_1b\ne0$, since its
$x_1^2$ coefficient is $45$. Yet $r(x_1b)=0$ because $r(x_1)=0$,
and $f(x_1b)=0$ because $f(b)=0$. Thus the distinct degree-eight classes
\[
 a_{3,0}\qquad\text{and}\qquad a_{3,0}+x_1b
\]
both lift $z_{3,0}$ and both restrict to $\kappa_{3,0}$. Their
difference is a nonzero decomposable, so \cref{lem:primitive} rules
out primitivity of the second lift.

\section{Stability with twisted coefficients}\label{sec:algebra}

The stable ring and its smooth restriction are now determined.
We return to the comparison in \cref{sec:constant} and allow the
coefficients to vary with genus. The first two columns of the
partition control the invariant tensors, while the parity of its
size determines which low-degree terms can occur.

\subsection{Stability with Schur functor coefficients}

\begin{proof}[Proof of \cref{thm:stability}]
Apply \cref{prop:model} with $e=F(j_g)^\vee$.
On a summand of \eqref{eq:model} with $p+q=k$ and $p\le g-1$, use
\eqref{eq:arithrange} with $M_g=H^q_{\CE}(\Lg)\otimes F(H_g)^\vee$,
which is finite-dimensional and algebraic by the tensor description
in the proof of \cref{lem:pairings}. The comparison map on this summand is untwisted restriction
tensored with the map of \cref{lem:pairings}. The first factor is an
isomorphism since $p\le g-1$, and the second by \eqref{eq:shape} since
$q\le k$. By universal coefficients over $\Q$, pullback along $\sigma_g$
followed by $F(j_g)^\vee$ is dual to the stated homological stabilization.
This proves stability for $k\le g-1$.

For the refinements, recall that a module on which the central
involution $-I$ acts as $-1$ has zero arithmetic cohomology, by
exactness of invariants under this finite central subgroup. Thus for
partitions of odd size the row $q=0$ vanishes.
For partitions of even size, quotienting by arithmetic pullback removes
$q=0$, and $-I$ acts by $-1$ on $H^2_{\CE}(\Lg)\otimes F(H_g)^\vee$
by \cref{lem:bracket}. The same lemma eliminates $q=1,3$ in both cases.
Consequently the remaining rows start at $q=2$ for odd size and
$q=4$ for even size. In the respective ranges $k\le g+1$ and $k\le g+3$
we still have $p=k-q\le g-1$, so the preceding comparison applies.
For all symmetric powers, $b(F)\le2$ and
$2+\lfloor4(g+4)/3\rfloor\le4g+1$ for $g\ge3$.

\end{proof}

Some restriction on the shape is necessary. Fix $g$ and take
$F(V)=\Sym^2(\bigwedge^{2g+1}V)$. Then $F(H_g)=0$,
whereas the determinant pairing on $\bigwedge^{2g+1}H_{g+1}$ defines
a nonzero invariant functional on $F(H_{g+1})$. Thus stabilization
fails on $H_0$.

\begin{proposition}\label{prop:oddsharp}
From genus three to four, stabilization fails to be injective in
degree three for every $\mathbb S_{(2m,2m,2m)}$ with $m\ge1$.
For $\mathbb S_{(2,2,1)}$ it is surjective but not injective in
degree five. In each case \eqref{eq:shape} holds.
\end{proposition}

\begin{proof}
The two inequalities in \eqref{eq:shape} are $6+5\le13$ and
$5+8\le13$. The common obstruction is an arithmetic class in genus
three. We construct it explicitly, as we will also need one of its
coefficient summands in \cref{prop:evensharp}.

\emph{A nonzero period.}
Let $V=\Q^4$ and $d=4m$. The group $\mathrm{SL}_4(\Z)$ acts on the
cone of real positive definite symmetric matrices by
$h\cdot P=h^{-t}Ph^{-1}$. For $0\ne v\in\Z^4$ put $u_v=Pv/(v^tPv)$,
viewed as a covector. On the cone use the $\Sym^d V_{\R}^\vee$-valued
three-form
\[
 \Omega_d=\sum_{0\ne v\in\Z^4}
          u_v^{\otimes d}\det(u_v,du_v,du_v,du_v).
\]
We evaluate the last three columns on the three tangent vectors
in order. Each summand is pulled back from the three-dimensional
affine hyperplane $u(v)=1$, so is closed. All derivatives in $P$
are homogeneous of degree $-d-4$ in $v$, giving smooth convergence
on compact sets. Equivariance follows from
$u_{hv}(h\cdot P)=h^{-t}u_v(P)$. Integration over the affine simplex
with vertices $h_i\cdot I$ for $0\le i\le3$ gives a homogeneous
group cocycle by Stokes' theorem.

For $y\in\R^3$ put $n_y=\left(\begin{smallmatrix}1&y^t\\0&I_3\end{smallmatrix}\right)$.
Restrict the cocycle to the subgroup with $y\in\Z^3$ and pair with
the fixed vector $e_1^d$. Its value on the standard torus is the
period along $P=n_y\cdot I$. Indeed, triangulate the unit cube by
the orderings of its coordinates. The resulting bar cycle uses affine
interpolation of the vertex images. The straight-line homotopy to
$y\mapsto n_y\cdot I$ commutes with integral translations, so gives
the same period.

Write $v=(a,b)$ with $b\in\Z^3$, $r=a-y^tb$ and $D=r^2+|b|^2$.
Then $u_v=(r,b-ry)/D$. In the determinant the differentiated
denominators contribute multiples of the first column. Clearing
denominators and adding $y$ times the first row to the last three
gives
\[
 \det\begin{pmatrix}r&-b^t\\ b&-rI_3\end{pmatrix}
    =-r^2(r^2-|b|^2).
\]
The coefficient of the volume form is therefore
\[
 -\frac{r^{d+2}(r^2-|b|^2)}{D^{d+4}}
       =\frac{1}{d+3}\frac{d}{dr}\left(\frac rD\right)^{d+3}.
\]
For fixed $b\ne0$ the sum of the primitives over $a\in\Z$ is a
smooth periodic function of $y^tb$. Integration in any coordinate
with $b_j\ne0$ thus gives zero. For $b=0$ the sum is
$-2\zeta(d+4)\ne0$. Applying a $\Q$-linear functional
$\R\to\Q$ nonzero on this period to the cochain in a rational basis
gives
\begin{equation}\label{eq:arithperiod}
 H^3(\mathrm{SL}_4(\Z);\Sym^d V^\vee)\ne0.
\end{equation}

\emph{Passage to the orthogonal group.}
Identify $H_3$ with $E=\bigwedge^2 V$ with the wedge form defined
by the standard volume element. The wedge basis gives three integral
hyperbolic pairs after changing one sign. We have
\[
 \Gamma_3^+=\mathrm{PSL}_4(\Z)\times\{\pm I_E\}.
\]
Indeed, lift any element of $\Gamma_3^+$ over $\overline{\Q}$ under
the exterior square isogeny $\mathrm{SL}_4\to\mathrm{SO}(E)$.
Its Galois conjugates differ by sign, so the lift is $cA$ with $A$
a primitive integral matrix and $c^2\in\Q$. For the positive Smith
entries $d_i$ of $A$, unimodularity of $c^2\bigwedge^2 A$ implies
$|c^2|d_i d_j=1$ for all $i<j$. Hence all $d_i=1$, $c^2=\pm1$,
and $\det A=1$. The exterior square image of $\mathrm{SL}_4(\R)$
lies in the identity component, whereas $-I_E$ reverses the orientation
of a maximal positive three-plane. This proves the decomposition.

Put $e_{ij}=e_i\wedge e_j$ and $F=\mathbb S_{(2m,2m,2m)}$.
Realize $F(E)$ inside $\Sym^{2m}(\bigwedge^3 E)$ as the span
of powers of decomposable three-vectors. The vector
$(e_{12}\wedge e_{13}\wedge e_{23})^{2m}$ has highest weight
$(d,d,d,0)$ for $\mathrm{GL}(V)$, so it generates a summand isomorphic
to $\Sym^d V^\vee$ on $\mathrm{SL}_4$. Both central signs act
trivially. Thus the nonzero class in \eqref{eq:arithperiod} descends
through the finite kernel and extends to $\Gamma_3^+$.
The integral Hodge star for the standard basis is an isometry of
the wedge form of determinant $-1$. It conjugates the exterior square
action to its inverse transpose, so takes the summand to a distinct
copy of $\Sym^d V$. Adding the star translate of the class therefore
gives a nonzero invariant. By restriction and transfer,
\begin{equation}\label{eq:ariththree}
 H^3(\Gamma_3;F(H_3))\ne0 .
\end{equation}
In fact this holds already on the sum of the two indicated summands.

\emph{Comparison of the two genera.}
In genus four the arithmetic cohomology groups with trivial coefficients
in degrees
one through three vanish by \eqref{eq:arithrange} and stability of the
Borel ring in these degrees. Hence \eqref{eq:model} and
\cref{lem:bracket} give $H^3(Y_4;F(H_4))=0$. In genus three
\eqref{eq:ariththree} survives in the arithmetic row. Self-duality
via the form and universal coefficients give the first assertion.

Now take $F=\mathbb S_{(2,2,1)}$. The row $q=2$ of \eqref{eq:model}
has coefficients containing $H_3\otimes F(H_3)$ by \cref{lem:bracket}
and self-duality. Pieri's rule gives a summand $\mathbb S_{(2,2,2)}H_3$.
Thus the $(p,q)=(3,2)$ term is nonzero by \eqref{eq:ariththree},
whereas its genus-four counterpart vanishes. In both genera the only
other possible contribution in degree five is $(0,5)$, by the central
involution, \cref{lem:bracket} and vanishing in arithmetic degree one.
This term restricts isomorphically by \cref{lem:pairings}. Since
\cref{prop:model} preserves the bidegrees for this stabilization,
the cohomology map is injective but not surjective. Dualizing proves
the second assertion.
\end{proof}

These examples establish sharpness for the indicated families of
Schur functors. The optimal range for odd symmetric powers remains open.

\subsection{Arithmetic base change}\label{sec:extension}

\begin{proof}[Proof of \cref{thm:basechange}]
Write $A=B_\infty^{\mathrm{sym}}$ and $A(g)=B_g^{\mathrm{sym}}$.
On the cofinal sequence $g\ge3$, arithmetic pullback embeds $A(g)$
in $\mathcal E_g$ by \cref{prop:comparison,prop:model}. It remains
injective in the inverse limit. The pairing $\langle f,v^a\rangle=f(v)$
identifies polynomial restriction with the dual of
$\Sym^a j_g$.

The central involution forces $A(g)$ to vanish in odd polynomial degree.
By \cite[Theorem~3.1]{LZ} the invariant polynomials on $H_g$ form
$\Q[q_g]$. Thus \eqref{eq:arithrange} gives $A=B[q]$ for the compatible
family $q=(q_g)_g$. In every polynomial degree the maps
$A\to A(g)$ and $\mathcal E_\infty\to\mathcal E_g$ are isomorphisms
in cohomological degrees $k\le g-1$ by \eqref{eq:arithrange} and
\cref{thm:stability}.

Form the module quotients $N=\mathcal E_\infty/A$ and
$N(g)=\mathcal E_g/A(g)$. Put $d(a)=4$ for even $a$ and $d(a)=2$
for odd $a$. We claim that
\begin{equation}\label{eq:modulequot}
 N^{k,a}=0\quad(k<d(a)),\qquad
 N^{k,a}\xrightarrow{\ \cong\ }N(g)^{k,a}
     \quad(k\le g-1+d(a)).
\end{equation}
Indeed, both inverse limits in bidegree $(k,a)$ can be computed at
genus $G\ge\max(g,k+1)$, so $N^{k,a}\cong N(G)^{k,a}$. In this
quotient only rows $q\ge d(a)$ survive by the proof of
\cref{thm:stability}. In the indicated range we can iterate its parity refinements
from genus $G$ down to $g$.

For $C=A$ and $C=A(g)$ compare the presentations
\[
 N\otimes A\otimes C\longrightarrow N\otimes C
       \longrightarrow N\otimes_A C\longrightarrow0 ,
\]
where the first map sends $z\otimes b\otimes c$ to
$zb\otimes c-z\otimes bc$ and the unmarked tensor products are over
$\Q$. Both arithmetic factors have even polynomial degree. Hence in
bidegree $(k,a)$ the polynomial degree of the $N$-factor has the
parity of $a$, so its cohomological degree is at least $d(a)$.
For $k\le g-1+d(a)$ the last factor consequently has cohomological
degree at most $g-1$ in both generators and relations. Thus
$A\to A(g)$ induces isomorphisms on the first two terms and on their
cokernels. In particular, $N\to N\otimes_A A(g)$ is an isomorphism
in this range.

Finally, $A(g)\to\mathcal E_\infty\otimes_A A(g)$ is injective since
its composite with \eqref{eq:basechange} is arithmetic pullback. Its
cokernel is $N\otimes_A A(g)$ by right exactness. The composite
\[
 N\longrightarrow N\otimes_A A(g)\longrightarrow N(g)
\]
is restriction. By \eqref{eq:modulequot} and the preceding comparison,
the second arrow is an isomorphism in the asserted range. Since
\eqref{eq:basechange} induces the identity on the copies of $A(g)$,
it too is an isomorphism there. In polynomial degree zero the telescope
identifications give \eqref{eq:baseconst}.
\end{proof}

\begin{proposition}\label{prop:evensharp}
At $g=3$ the map \eqref{eq:basechange} is not surjective in bidegree
$(7,a)$ for any even $a\ge4$.
\end{proposition}

\begin{proof}
Retain $H=H_3=\bigwedge^2 V$ from the proof of \cref{prop:oddsharp}.
Put $l_i=e_{1,i+1}$ for $1\le i\le3$ and take hyperbolic partners $f_i$.
Let $W$ be the $O_3$-span of $U=(l_1\wedge l_2\wedge l_3)^2$.
The highest weight of $U$ for $\mathrm{GL}(V)$ is $(6,2,2,2)$, giving
$\Sym^4 V$ on $\mathrm{SL}_4$. The Hodge star exchanges this summand
with the inequivalent $\Sym^4 V^\vee$ in the degree-three construction.
Thus $W$ is irreducible for $O_3$ and $H^3(\Gamma_3;W)\ne0$.

We claim that
\begin{equation}\label{eq:nohomW}
 \Hom_{\Gamma_3}(\Sym^b H^\vee,W)=0\qquad(b\ge0).
\end{equation}
By density we can work with $O_3$ and use the form to identify
$H^\vee$ with $H$. The stabilizer of a nonisotropic bivector in
$\mathrm{SL}_4$ is symplectic. It fixes no nonzero vector of $W$, since
it acts transitively both on nonzero vectors and on nonzero covectors
of $V$, and the two summands of $W$ have positive polynomial degree.
The powers of nonisotropic bivectors span $\Sym^b H$ by density,
proving \eqref{eq:nohomW}.

Fix even $a\ge4$ and write $\lambda=\lambda_3$. We next embed $W$ in
$H^4_{\CE}(\mathfrak l_3)\otimes\Sym^a H^\vee$. For $Z\in W$ define
a degree-four CE cochain by
\[
 (sD_x)(sD_y)\longmapsto
 \left[w\longmapsto q_3(w)^{(a-4)/2}\lambda(x,w)\lambda(y,w)
            \big\langle Z,(x\wedge y\wedge w)^2\big\rangle\right].
\]
Here $s$ is suspension and the last pairing is induced by the
determinant pairing on $\bigwedge^3H$. The expression is symmetric
in $x,y$ and cubic in each, so polarization defines it on the
symmetric square of the cubic summand. Extend by zero elsewhere.
The cochain is closed, since a degree-five chain has length at most
two and its differential has length at most one. For $Z=U$, $x=f_1$,
$y=f_2$ and $w=f_3+l_1+l_2+l_3$ the value is $2^{(a-4)/2}$.
The chain is a cycle by $\lambda(x,y)=0$ and the bracket formula of
\cref{lem:bracket}. Thus the equivariant map to cohomology is
nonzero. Irreducibility and reductivity give the required summand.

Choose the comparisons of \cref{prop:model} for stabilization from
genus three to four. Project the target of \eqref{eq:basechange} onto
the $(p,q)=(3,4)$ summand of \eqref{eq:model} and then onto
$H^3(\Gamma_3;W)$. The stable factor in \eqref{eq:basechange}
restricts through genus four, where all terms of arithmetic degrees
one through three vanish by \eqref{eq:arithrange}. Higher arithmetic
degrees cannot contribute to this projection. Hence only stable
factors of bidegree $(p,q)=(0,4)$ can occur. Each restricts to an
invariant in genus three. Multiplication by this invariant followed
by the coefficient projection to $W$ induces a map of the form
\eqref{eq:nohomW} on the arithmetic factor. It is zero, so the
composite projection kills the entire image, although the projection
itself is onto a nonzero group.
\end{proof}

\subsection{Symmetric powers and sharpness}\label{sec:powers}

\begin{proof}[Proof of \cref{thm:power}]
Fix $g\ge3$ and write $H=H_g$, $Q=q_g$. Multiplication by $Q$
on polynomials is injective. In each degree the resulting inclusion
splits as a map of algebraic $O_g$-modules, hence also of local systems.
This proves injectivity in every cohomological degree. The quotient
maps respect products and give
\[
 \mathcal E_g/(Q)\cong\bigoplus_{k,a\ge0}H^k(Y_g;\mathcal H^a).
\]

\emph{Counting tensor positions.}
In the CE cochains put
\[
 D^{j,a}=\bigl(C^j_{\CE}(\Lg)\otimes\mathcal H^a\bigr)^{\Gamma_g}.
\]
We claim that
\[
 D^{j,a}=0\quad(2a>3j),\qquad
 \dim D^{2m,3m}\le1\quad(m\ge1).
\]
Indeed, by the tensor description in \cref{lem:pairings}, a suspended
derivation of degree $n$ in the chain complex uses $n+1$ positions
and a suspended abelian element uses one. Since $n\ge2$, a monomial
of degree $j$ uses $t$ positions with $2t\le3j$. Equality in positive
degree requires all factors to be degree-two cubics from $\Sym^3 H$.

Lift invariant cochains to polynomial coefficients by the splitting
above and extend the functionals on chains to full tensor powers
using the equivariant projections of \cref{lem:pairings}.
By density and \cite[Theorem~3.1]{LZ}, they are sums of pairings
of the $t$ positions and $a$ copies of a variable $w$. Pairing two
copies of $w$ gives $Q(w)$, so every term vanishes modulo $Q$ if
$a>t$. For $(j,a)=(2m,3m)$ the only possible chain summand is
$\Sym^m(\Sym^3 H)$. Every surviving pairing matches all positions
with copies of $w$, and all these pairings agree. This proves the claim.

\emph{The endpoint class.}
The projection $(\Lg)_1=\Sym^3 H\oplus H^\vee\to\Sym^3 H$
followed by the form defines an invariant CE cochain $b$ in degree
two with coefficients in $\Sym^3 H^\vee$. It sends $(v^3,0)$ to
$\lambda_g(v,-)^3$. It is closed by \cref{lem:bracket}. Choose
$\xi_g$ to correspond to its class in arithmetic degree zero under
\cref{prop:model}. By compatibility with products and coefficient
maps, $\bar\xi_g^{\,m}$ corresponds to $b^m$ reduced modulo $Q$.

For a hyperbolic pair $v,w$ with $\lambda_g(v,w)=1$, evaluate
this cochain as a polynomial on $(v^3,0)$ and then at $w$. The value
is $1$, well defined modulo $Q$ since $Q(w)=0$. Equivalently,
the ordinary CE chain $(sD_v)^m$ is a cycle because
$\lambda_g(v,v)=0$ gives $[D_v,D_v]=0$. The shuffle product pairs
$b^m$ with this chain at $w$ to give $m!$, so the polynomial
evaluation above corresponds to the divided power $(sD_v)^m/m!$.
The reduced cochain cannot be a boundary
in $D^{*,3m}$ because $D^{2m-1,3m}=0$. Exactness of invariants on
these algebraic modules gives
\[
 H^j(D^{*,a})=
 \bigl(H^j_{\CE}(\Lg)\otimes\mathcal H^a\bigr)^{\Gamma_g}.
\]
Thus the endpoint class is nonzero even in the full CE cohomology.

By \cref{prop:model} this class remains nonzero on the cover
$\widehat Y_g$ classified by $\alpha_g$. Its universal cover is a
finite cover of $\widehat Y_g$ since $\pi_1Y_g=J_g$ and
$\ker(J_g\to\Gamma_g)$ is finite by \cref{lem:pi-one,lem:components}.
Rational transfer makes pullback injective. The coefficient splitting
persists there. Thus every positive power of $\xi_g$ remains
nonzero modulo $q_g$ on the universal cover of $Y_g$.
In particular $Q$ and $\xi_g$ generate a polynomial subalgebra,
since their monomials are nonzero and have distinct bidegrees.
The image of restriction in bidegree $(2m,3m)$ modulo $Q$ is exactly
one-dimensional, since only the invariant column survives on the cover.

\emph{The arithmetic range.}
Let $a>0$. In \eqref{eq:model} with coefficients $\mathcal H^a$,
the row $j=0$ is arithmetic pullback. After removing it, the same
central involution argument as in \cref{thm:stability} leaves only
$j\ge2$ for odd $a$ and $j\ge4$ for even $a$. Thus $p=k-j\le g-1$
throughout the respective ranges of \cref{thm:power}. By
\eqref{eq:arithrange} the cokernel of arithmetic pullback is
\[
 \bigoplus_{\substack{p+j=k\\j>0}}
 H^p(\Gamma_g;\Q)\otimes H^j(D^{*,a}).
\]
It vanishes for $2a>3k$. At $2a=3k$ only $p=0$ can contribute,
and the endpoint calculation gives the asserted generator.

For odd $a$ the entire arithmetic row vanishes by $-I$. For every
$a>0$ it vanishes in degrees $k\le g-1$ by \eqref{eq:arithrange},
since the only invariant polynomials are polynomials in $Q$ and
hence $(\mathcal H^a)^{\Gamma_g}=0$. The quotient description now
gives the isomorphism and sharpness in the ordinary stable range.
\end{proof}

The tensor $T$ of \cref{lem:TU} gives a geometric representative
of the cubic line in \cref{thm:power}.
For $g\ge3$, lower the three indices of $T$ using $\lambda_g$, evaluate
all three slots on the same variable $w$, and reduce modulo $q_g$.
The resulting class in $H^2(Y_g;\mathcal H^3)$ spans
$\Q\langle\bar\xi_g\rangle$. Indeed this space is one-dimensional
by \cref{thm:power}. On the cover, evaluation on $D_v$ gives
$2\lambda_g(v,w)^3$ by \cref{lem:TU}, which is nonzero on a hyperbolic
pair $v,w$ even after reduction since $q_g(w)=0$.

\paragraph{Odd cohomological degrees.}
If $k=2m+1\le g-1$, multiplication by $q_g$ is already an isomorphism
for $a\ge3m$. In the proof of \cref{thm:power}, terms with $p+j=k$
and $p\ge2$ vanish since $3j\le6m-3<2a$. Those with $p=1$ vanish
by \eqref{eq:arithrange} and $H^1(\Gamma_g;\Q)=0$.

For $p=0$, a pairing surviving modulo $q_g$ requires
$a\le t\le3m+1$ and $t-a$ even. Thus $t=a$, and every tensor position
must pair with $w$. Each chain monomial of odd degree has a suspended
generator of odd degree $n\ge3$. This comes from
$(\mathfrak d_g)_{n-1}\subset H_g\otimes\mathbb L_n(V_g)$.
Evaluating all its letters against $w$ factors on the Lie word through
the free graded Lie algebra on one odd generator $e$, by the map
$x\mapsto\lambda_g(x,w)e$. In that algebra $[e,[e,e]]=0$ by Jacobi
and $[[e,e],[e,e]]=0$ by graded antisymmetry. Thus all words of length
at least three vanish, which rules out the remaining pairings.

\section{The contraction algebra at finite genus}\label{sec:finite}

Which relations among the stable contractions hold already in
$H^*(Y_g)$? We compute the kernel of $\mathcal R\to\mathcal R_g$.
In \cref{sec:detect} this will let us identify relations that appear
only after smooth restriction.

Fix $g\ge1$ and write $N=2g$, $d=N+1$. Let
\[
 \mathcal L_g=\im\bigl(\mathcal R\xrightarrow{\ i_g^*\ }\mathcal R_g\bigr).
\]
By \cref{thm:smooth}, $\mathcal R$ is a polynomial algebra on the
connected lifts $a_{n,s}$. A class in degree $4m$ has \emph{weight}
$m$. Separate the connected generators into two families
\[
 c_{p,q}=a_{p+1,q}\quad(p,q\ge0,\ p+q>0),\qquad
 y_j=a_{0,j+2}\quad(j\ge0).
\]
Their weights are $p+q$ and $j+1$, respectively. We call them
traces and trees, and use the same symbols for their restrictions.
For a monomial, let $h$ count its trace factors with multiplicity.
Let $k$ be the largest number of tree factors one can select with
indices at pairwise distance at least two. Call the monomial
\emph{standard} if $h+k\le N$.

\begin{theorem}\label{thm:finite}
For $N=2g$ the following hold.
\begin{enumerate}
\item[(i)] The standard monomials restrict to a basis of $\mathcal L_g$.
The determinant relations below span the kernel of $\mathcal R\to\mathcal L_g$.
\item[(ii)] The connected generators of weight at most $N$ form a
minimal generating set for $\mathcal L_g$.
\item[(iii)] The first relations among all connected generators occur
in degree $8g+4$ and span a space of dimension $4g+3$. Among the
minimal generators the first relations occur in the same degree
and span a space of dimension $2g$.
\item[(iv)] The algebra $\mathcal L_g$ is an integral domain of Krull
dimension $4g$.
\item[(v)] We have $\mathcal L_g=\mathcal R_g$ if and only if $g\ge2$.
\end{enumerate}
\end{theorem}

\subsection{Diagonal evaluation and determinant relations}

Put $H=H_g$ and $\lambda=\lambda_g$. After complexification choose an
orthonormal basis $e_1,\dots,e_N$ for $\lambda$. Evaluate the tensor
coordinates $A,B$ of \eqref{eq:AB} at
\[
 T'=\sum_{i=1}^N t_i e_i^{\otimes3},\qquad
 U'=\sum_{i=1}^N u_i e_i .
\]
All three resolutions of four slots give $\sum_i t_i^2 e_i^{\otimes4}$.
Thus the substitution annihilates the ideal $I$ of \cref{lem:quadratic}
and defines a homomorphism on $\mathcal L_g$ by \cref{prop:contract}. Each
connected diagram has just one common index. Its contribution for
that index is $t_i^{2n-2+s}u_i^s$. Set $\alpha_i=t_i^2$ and
$\beta_i=t_i u_i$. These variables are algebraically independent,
since the exponent map $(p,q)\mapsto(2p+q,q)$ is injective. The
resulting formulas have rational coefficients and give
\begin{equation}\label{eq:diagonaltest}
\begin{aligned}
 \delta_N:\mathcal L_g&\longrightarrow
 \Q[\alpha_1^{\pm1},\ldots,\alpha_N^{\pm1},\beta_1,\ldots,\beta_N],\\
 c_{p,q}&\longmapsto\sum_{i=1}^N\alpha_i^p\beta_i^q,\qquad
 y_j\longmapsto\sum_{i=1}^N\alpha_i^{-1}\beta_i^{j+2}.
\end{aligned}
\end{equation}

\begin{proof}[Proof of \cref{thm:finite}(i)]
Determinant relations reduce every monomial to a sum of standard
ones. We then prove that their images under $\delta_N$ are independent,
which also gives injectivity of $\delta_N$.

For each monomial let $b$ be the number of tree factors and $s_2$
the sum of the squares of their indices, both with multiplicity.
Use lexicographic order on $(h,b,s_2)$.

\emph{Spanning.}
Use $\lambda$ to lower indices. Contract two slots of $T$ to get
$V=\tr_{12}T$. For $v$ with one $H$-slot, contracting it with one
slot of $T$ gives an endomorphism-valued class $L_v$. Put
$X=L_V$, $Y=L_U$. Then
\[
 c_{p,q}=\tr(X^pY^q),\qquad
 y_j=\lambda(Y^uU,Y^vU)\quad(u+v=j).
\]
Indeed each $X$ attaches a loop and each $Y$ attaches a labelled end.
Closing a string of endomorphisms into a trace adds one cycle, whereas
joining two arms at their free ends produces a tree. The formulas
follow from \cref{thm:smooth,prop:primitives}.

For a nonstandard monomial choose $r=\min(h,d)$ traces and
$l=d-r$ trees with indices $j_1<\cdots<j_l$ separated by at least
two. Open each selected trace into a string with two free slots.
For each selected tree use two arms of lengths
\[
 u_i=i-1,\qquad v_i=j_i-i+1 \qquad(1\le i\le l).
\]
Both lists are nonnegative and strictly increasing.
The $d$ strings or pairs of arms each have a left and a right slot.
Match left to right slots in every possible order and sum with the
sign of the permutation, leaving the other factors unchanged.
The sum vanishes in genus $g$ since $\bigwedge^d H=0$. This identity
holds for the local systems by equivariance, with no extra signs
since the classes have even degree. Writing each summand in connected
generators gives a \emph{determinant relation} in the stable polynomial
algebra.

The identity matching recovers the original monomial. In another
matching, cut the permutation cycles at the arm positions. This gives
$l$ paths and some number $c$ of uncut cycles. Each uncut cycle
contributes a trace. A path with $P$ copies of $X$ and $Q$ copies of
$Y$ between arms of lengths $u,v$ contributes
\[
 \begin{cases}
 y_{u+v+Q},&P=0,\\
 c_{P-1,u+v+Q+2},&P>0 .
 \end{cases}
\]
Every new trace uses at least one of the selected strings, and the
components use disjoint strings. Thus $h$ cannot increase. If any
string moves, $c<r$ and the number of selected factors drops from
$r+l$ to $c+l$. Hence either $h$ decreases or $h$ stays fixed and
$b$ decreases. If every string stays fixed, only the matching of the
arms changes. By strict rearrangement $\sum_i(u_i+v_{\sigma(i)})^2$
is maximal only for the identity permutation. In this case $s_2$
decreases. Reduction terminates since each weight has finitely many
monomials.

\emph{Independence.}
In a putative nonzero relation among the images of standard monomials
under $\delta_N$, choose a term with maximal $(h,b,s_2)$. Group all
trees of the smallest remaining index $j$ with all trees of index
$j+1$ and repeat. The minima of these groups differ by at least two,
and a separated selection meets each group at most once. Thus there
are exactly $k$ groups. In \eqref{eq:diagonaltest} assign a different
index $i$ to each group and each trace. This is possible by standardness.

In the resulting Laurent monomial, $h$ occupied indices have
nonnegative $\alpha_i$-exponent. Each requires a trace, even when
that exponent is zero. The negative exponents sum to $-b$, so a
competing term must also have at least $b$ trees. No occupied index
can disappear, since each factor contributes a positive sum of
exponents. Maximality forces equality for both $h$ and $b$. Thus
each trace occurs alone, with its two exponents recovering its type,
and all trees occur at indices with negative exponent.

At each such index the exponents determine the number of trees
and the sum of their indices. For a fixed count and sum the sum
of squares is uniquely minimized, as a multiset, by equal or
consecutive indices. Moving any two entries at distance at least two
one step together strictly decreases the sum of squares. Our grouping
attains the minimum at every index. Maximality of $s_2$ therefore
forces the competitor to have the very same multiset of trees.
The chosen Laurent monomial occurs with positive multiplicity in
only the chosen term, a contradiction. This proves independence
and injectivity. Reduction now writes every kernel element as a
linear combination of determinant relations, since its standard
remainder must vanish.
\end{proof}

\subsection{Generators, relations and Hilbert series}
\begin{proof}[Proof of \cref{thm:finite}(ii)--(v)]
A separated selection of $k$ trees has weight at least
$1+3+\cdots+(2k-1)=k^2$. A nonstandard monomial thus has weight
\[
 m\ge h+k^2\ge N+1+k(k-1).
\]
In weight $N+1$ we must have $k=0$ or $1$, all factors have weight
one, and at most one is a tree. The nonstandard monomials are exactly
\[
 c_{1,0}^i c_{0,1}^j y_0^e,\qquad i+j+e=N+1,\qquad e\in\{0,1\}.
\]
There are $(N+2)+(N+1)=4g+3$ such monomials. By part~(i)
this counts the dimension of the kernel in degree $4(N+1)=8g+4$.

For $p+q\ge d$, split $(p,q)$ into $d$ nonzero pairs with nonnegative
entries and alternate the corresponding $d$ strings. Every $d$-cycle
gives $c_{p,q}$ with sign $(-1)^{d-1}$. All other permutations give
products of smaller weights. For $y_j$ with $j\ge N$, take $N$ nonempty
strings of $Y$ of total length $j$ and one pair of arms $U,U$.
Each $d$-cycle now gives $y_j$ with the same sign. In both eliminations
the coefficient is $(-1)^{d-1}(d-1)!$. Induction gives generation in
weights at most $N$, and absence of relations in these weights gives
minimality.

There are $N+3$ connected generators of weight $N+1$. Projection of
the first relation space onto their span is surjective by the preceding
eliminations. Its kernel consists exactly of the relations in this
weight among the minimal generators, so has dimension
$(2N+3)-(N+3)=N$.

For (iv), the injection $\delta_N$ embeds $\mathcal L_g$ in the
Laurent polynomial ring of \eqref{eq:diagonaltest}, a domain of
transcendence degree $2N$. Its image contains the first $N$ power
sums in each of the two independent families $\alpha_i$ and $\beta_i$.
By Newton's identities these $2N$ sums are algebraically independent.
Finite generation from (ii) now gives dimension $2N=4g$.

It remains to prove (v). For $g\ge2$, \cref{prop:contract} and orthogonal invariant theory
express every element of $\mathcal R_g$ as a sum of closed diagrams.
Each diagram is a product of restricted connected lifts, giving
$\mathcal L_g=\mathcal R_g$.

For $g=1$ the two independent signs of $\Gamma_1$ act on two
three-dimensional summands of $F=\Sym^3 H\oplus H^\vee$ as in the proof of
\cref{prop:contract}. Each contributes six quadratic invariants.
The tensor $Q$ of \cref{lem:quadratic} alternates separately in slots
$1,3$ and $2,4$, so takes values in the trivial line
$\bigwedge^2 H\otimes\bigwedge^2 H$. It is nonzero at
$A=a^{\otimes3}+b^{\otimes3}$ for a hyperbolic pair $a,b$.
Thus the ideal removes one dimension in degree four and
$\dim\mathcal R_1^4=11$, whereas $\dim \mathcal L_1^4=3$.
\end{proof}

\paragraph{Hilbert series.}

Put $(q)_k=\prod_{i=1}^k(1-q^i)$, with $(q)_0=1$. The basis gives
\begin{equation}\label{eq:hilbert}
 \sum_{m\ge0}\dim \mathcal L_g^{4m}\,q^m
 =
 [u^N]\left(
 \prod_{j\ge0}(1-uq^j)^{-j-1}
 \sum_{k\ge0}\frac{u^k q^{k^2}}{(q)_k^2}
 \right).
\end{equation}
There are $j+1$ trace variables of weight $j\ge1$. The factor at
$j=0$ records the unused capacity $N-h-k$. For the trees let $F_k(r)$
count multisets forming $k$ groups as in the proof of \cref{thm:finite}(i), with
all weights at least $r\ge1$. A group of minimum weight $r$ contains
at least one tree of weight $r$ and any number of weight $r+1$. Its
series is $w_r=q^r/((1-q^r)(1-q^{r+1}))$. Splitting according to the
occurrence of weight $r$ gives
\[
 F_k(r)-F_k(r+1)=w_r F_{k-1}(r+2),\qquad F_0(r)=1.
\]
For $k>0$ the series tends coefficientwise to zero as $r$ grows.
Substitution therefore verifies the unique solution
\[
 F_k(r)=\frac{q^{kr+k(k-1)}}{(q)_k\prod_{j=0}^{k-1}(1-q^{r+j})}.
\]
Taking $r=1$ proves \eqref{eq:hilbert}. For the full contraction
algebra in genus one we obtain
\[
 \sum_{m\ge0}\dim\mathcal R_1^{4m}\,q^m
 =(1-q)\left(\sum_{j\ge0}\binom{2j+2}{2}q^j\right)^2
 =\frac{(1+3q)^2}{(1-q)^5}.
\]
Indeed each sign selects the even polynomials in three variables.
The single invariant quadratic relation is a nonzero divisor in the
polynomial ring, and taking invariants under the two signs is exact.

\section{Smooth detection with local coefficients}\label{sec:detect}

Pairing a diagram with a second copy of itself reduces the injectivity
assertion of \cref{thm:detect} to complete contractions. For the lower
bound, \cref{thm:finite} lets us exhibit nonzero block classes that
vanish under smooth restriction.

\subsection{Detection by graphs with free ends}

We first reduce the injectivity problem to tensor powers of $H_g$.
Write $H=H_g$, $\lambda=\lambda_g$, $F=V_{2,g}$ and $N=2g$.
All local systems in this section are rational and of finite rank.
For $g\ge4$ and every finite-dimensional rational $J_g$-module $L$
we claim that
\begin{equation}\label{eq:allcoeff}
 H^i(J_g;L)\cong H^i(\Gamma_g;L^{N'})
       =0\qquad(i=1,2),\qquad N'=\ker(J_g\to\Gamma_g).
\end{equation}
The isomorphism follows by inflation since $N'$ is finite by
\cref{lem:components}. The module $V=L^{N'}$ need not be algebraic,
so we justify the vanishing separately.

Let $p:\mathbf G=\Spn_{g,g}\to\mathrm{SO}_{g,g}$ be the split spin
covering over $\Q$. By \cite[Corollary~6.11]{BHC} we can choose an
arithmetic subgroup $\Delta\subset\mathbf G(\Q)$ such that
$p(\Delta)\subset\Gamma_g$ has finite index. The group $\mathbf G$
is split, simply connected and simple of rank $g$. Strong approximation
gives openness of the closure of $\Delta$ in the finite adelic group.
Matsumoto's congruence theorem
\cite[\S3, Theorem~12.5 and Corollary~12.6]{Mat} gives finiteness
of the congruence kernel. These are the two hypotheses of
\cite[(16.1)]{BMS}. Thus on some finite-index subgroup
$\Delta'\subset\Delta$ the action on $V$ via $p$ extends to an
algebraic representation of $\mathbf G$ \cite[Theorem~16.2]{BMS}.
To apply the vanishing theorem below, we also need $\Delta'$ to be
a congruence subgroup. It is arithmetic since it has finite index in
$\Delta$. Over $\Q$ the set of places $S=\{\infty\}$ contains a real
place, and $\mathbf G$ has split rank $g\ge4$. Thus
\cite[Corollary~12.6]{Mat} applies directly to $\Delta'$ and gives
the required congruence property.

Set $G=\mathbf G(\R)$. For each irreducible summand after
complexification we may now apply
\cite[Remark~1.6, Theorem~1.8, Proposition~5.1 and Table~2]{LS}.
Here $r_G=g$, so for $i<g$ we obtain
\[
 H^i(\Delta';V_{\mathbb C})\cong
 V_{\mathbb C}^{\Delta'}\otimes H^i_{\mathrm{ct}}(G;\mathbb C).
\]
The continuous factor consists of the $\mathrm{SO}(g)^2$-invariant
alternating forms on $\mathbb C^g\otimes\mathbb C^g$. There are no
invariant linear forms, and every invariant bilinear form is a multiple
of the symmetric product form. Thus degrees one and two vanish.
A $\Q$-linear retraction $\mathbb C\to\Q$ of the scalar inclusion
gives the same vanishing over $\Q$. Inflation along the finite kernel
of $\Delta'\to p(\Delta')$, followed by the injectivity of restriction
to $p(\Delta')$ by transfer, proves \eqref{eq:allcoeff}.

By \cref{lem:coverproducts}, $H^2(Z_g)=F^\vee$. The spectral sequence
of the universal cover gives an isomorphism
\begin{equation}\label{eq:coefficient-edge}
 H^2(Y_g;M)\xrightarrow{\ \cong\ }\Hom_{J_g}(F,M).
\end{equation}
Indeed, the edge map is injective by \eqref{eq:allcoeff} and
$H^1(Z_g)=0$. For surjectivity push the class $w_g$ of \eqref{eq:wg}
forward by the prescribed homomorphism. In particular every class in
$\mathcal C_g^m(M)$ has the form
\begin{equation}\label{eq:generated-products}
 a_*(w_g^{\smile m}),\qquad a:\Sym^m F\to M
           \quad\text{$J_g$-equivariant},
\end{equation}
where $a$ is precomposed with the quotient $F^{\otimes m}\to\Sym^m F$.
In fact each factor is a pushforward of $w_g$, and even degree permits
averaging the resulting coefficient map over permutations. Sums of
products correspond to sums of the averaged maps.

The category of finite-dimensional rational $J_g$-modules is semisimple.
Indeed, applying \eqref{eq:allcoeff} to $\Hom(M_1,M_2)$ in degree
one shows that every extension of $M_1$ by $M_2$ splits. By the form,
$F\cong\Sym^3 H\oplus H$. Hence $\Sym^m F$ is a summand of a finite
direct sum $E$ of tensor powers $H^{\otimes b}$ with $0\le b\le3m$.
Splitting the kernel and image of $a$ gives maps $M\to E\to M$ whose
composite is the identity on $\im a$. Applying these maps to
\eqref{eq:generated-products} shows that it suffices to prove
injectivity for each of the indicated tensor powers.

\begin{proof}[Proof of the injectivity assertion of \cref{thm:detect}]
Fix $g\ge\max(4,m)$ such that $\tau_g^*:S^{4m}\to H^{4m}(\mathcal X_g)$
is injective. Such injectivity holds for all sufficiently large $g$ by
\cref{smooth}. Take $M=H^{\otimes b}$ with $0\le b\le3m$.
Use the equivariant splitting of $(A,B):F\to H^{\otimes3}\oplus H$
to extend the coefficient map in \eqref{eq:generated-products}
to $(H^{\otimes3}\oplus H)^{\otimes m}$. Since $A_*w_g=T$ and
$B_*w_g=U$, density and the first fundamental theorem
\cite[Theorem~3.1]{LZ} express the class as a sum of diagrams with
$m$ vertices of types $T,U$ and $b$ numbered univalent vertices
representing the output slots. These last vertices are the free ends.
An edge joining two free ends inserts the inverse form.

For each connected component record its set of free ends and its
numbers $t,s$ of $T,U$ vertices. With $b'$ free ends its rank is
$1+(t-s-b')/2$. The spanning-tree argument of \cref{prop:primitives}
works with all free ends fixed, and \cref{lem:assoc} permits the moves
in cohomology before smooth restriction. Thus diagrams with the same
multiset of component data give the same class. Collect their coefficients.

Suppose some coefficient survives. To test the resulting expression
use an auxiliary real Euclidean space of dimension $N$, with orthonormal
basis $e_1,\ldots,e_N$. In this test put
\begin{equation}\label{eq:tensor-diagonal}
 T'=\sum_{i=1}^N t_i e_i^{\otimes3},\qquad
 U'=\sum_{i=1}^N u_i e_i,
\end{equation}
with independent real variables $t_i,u_i$. Every component has one
common index $i$. It contributes $t_i^t u_i^s$ and the index $i$ in
all its output slots, including the case of a single edge between
free ends.

Choose a type with nonzero coefficient and a maximal number $h$ of
components. Each component has at least two vertices, so
\[
 h\le(m+b)/2\le2m\le N .
\]
Assign distinct indices to these components. Record the monomial and
the ordered list of output indices. Each chosen index appears in at
least one of the two records. Any term giving the same records must
therefore have at least $h$ components. By maximality it has exactly
$h$, with distinct indices. The records recover the two vertex counts
and the set of free ends for every component. Only the chosen type
contributes, with positive multiplicity. Hence the polynomial tensor
in \eqref{eq:tensor-diagonal} obtained from the collected sum is nonzero.

Pair the original class with itself by $\lambda$ in every output slot.
Join corresponding free ends and suppress the bivalent vertices so
formed. A circle without vertices contributes $\tr(\id_H)=N$.
For every remaining component the smooth restriction formula in
\cref{thm:smooth} gives a class $\kappa_{n,s}(g)$. The entire smooth
self-pairing is therefore $\tau_g^*P$ for a polynomial $P\in S^{4m}$.
Under the substitution
\begin{equation}\label{eq:closed-diagonal}
 \kappa_{n,s}\longmapsto\sum_{i=1}^N t_i^{\,2n-2+s}u_i^s
\end{equation}
each closed component evaluates exactly as in \eqref{eq:tensor-diagonal}.
Consequently $P$ evaluates to the sum of squares of all entries of the
nonzero real polynomial tensor. This proves $P\ne0$. Positivity enters
only in this auxiliary polynomial test. All cohomological pairings
use the intersection form.

By injectivity of $\tau_g^*$ the smooth self-pairing is nonzero.
This proves the required injectivity with a threshold independent of
$M$. The lower bound on the threshold follows in \cref{sec:failure}
from finite-genus relations on the smooth side.
\end{proof}

\paragraph{Example (harmonic symmetric powers).}
Suppose $m\ge1$ and $\tau_g^*$ is injective on $S^{4m}$.
Then
\[
 H^{2m}(Y_g;\mathcal H^{3m})\longrightarrow
 H^{2m}(\mathcal X_g;\iota_g^*\mathcal H^{3m})
\]
is injective with one-dimensional source for $g\ge\max(4,2m+1)$,
or $g\ge\max(4,2m-1)$ when $m$ is odd. Indeed, \cref{thm:power}
identifies the source with the line spanned by $\bar\xi_g^{\,m}$
in these ranges, since the arithmetic term vanishes for odd $3m$.
This generator comes from a product of $m$ degree-two classes,
so \cref{thm:detect} applies.

\subsection{Failure of detection at finite genus}\label{sec:failure}

For $g\ge2$ set $h=\lfloor g/2\rfloor+1$ and, in the notation of
\cref{lem:signature}, put $b_i=\sum_{n+s=i+1}\ell_{n,s}a_{n,s}$.
We claim that the two degree-$4h$ classes below are independent
in $\mathcal L_g$ and vanish on $\mathcal X_g$. Put
\[
 z_\pm(g)=
 [t^h]\exp\left(\pm\sum_{i\ge1}
        \frac{(-1)^{i-1}(2i)!}{i\,2^{2i+2}}\,b_i(g)t^i\right),
 \qquad b_i(g)=i_g^*b_i.
\]
Indeed the $b_i$ are algebraically independent in $\mathcal R$,
since $\ell_{0,i+1}\ne0$ and the sets of variables are disjoint.
The two coefficients have opposite linear terms and the same nonzero
coefficient of $b_1b_{h-1}$. For $h=2$ they are
$b_1^2/128\mp3b_2/16$ before restriction. They remain independent
by \cref{thm:finite}, since $4h<8g+4$.

Under smooth restriction $b_i(g)$ gives the pullback of $x_i(g)$
by \cref{lem:signature}. The sum $H^+\oplus H^-$ is flat, so
$x_i(g)=\pm 2^{2i+1}\operatorname{ch}_{2i}(H^\pm_{\mathbb C})$.
Newton's identities express the total Pontryagin class of a real
bundle $E$ as
\[
 \sum_{j\ge0}p_j(E)t^j
 =\exp\left(\sum_{i\ge1}
   \frac{(-1)^{i-1}(2i)!}{2i}\operatorname{ch}_{2i}(E_{\mathbb C})t^i
   \right).
\]
The two smooth images are therefore the pullbacks of $p_h(H^\pm)$,
both zero because $2h>g$.

For $1\le g\le3$ the first failure on $\mathcal L_g$ occurs in degree four.
Indeed $H^4(\Gamma_g;\Q)=0$ in these genera. The group $\Gamma_1$
is finite. For $g=2,3$, respectively, the determinant form on
two-by-two matrices and the exterior pairing on $\bigwedge^2\Z^4$
give maps from $\mathrm{SL}_2(\Z)^2$ and $\mathrm{SL}_4(\Z)$ to
$\Gamma_g$. The corresponding maps of algebraic groups onto the
special orthogonal groups are isogenies, so the integral maps have
finite kernel and finite-index image \cite[Corollary~6.11]{BHC}.
The vanishing follows by transfer and \cite[Table~1]{CFP}, using
K\"unneth in genus two. Hence the smooth image of
$7a_{2,0}(g)-a_{0,2}(g)$ vanishes by the signature formula.
This class is nonzero by \cref{thm:finite}.

\begin{proof}[Proof of the lower bound in \cref{thm:detect}]
Set $d_g=1$ for $g\le3$ and $d_g=\lfloor g/2\rfloor+1$ otherwise.
We have found a nonzero $z\in \mathcal L_g^{4d_g}$ with $\iota_g^*z=0$.
For $j\ge d_g$ put $y=a_{0,2}(g)$ and $v=zy^{j-d_g}$. By
\cref{thm:finite}(iv), $v\ne0$. Each connected lift of weight $i$
uses $2i$ degree-two factors, so $v\in\mathcal C_g^{2j}(\Q)$.
The class $v\smile U\in\mathcal C_g^{2j+1}(H_g)$ is also nonzero,
since pairing its free end with another $U$ gives $vy\ne0$.
Both classes vanish under smooth restriction. For $m\ge2$, set
$j=\lfloor m/2\rfloor$. Whenever $g<\max\{4,2j\}$, we have
$j\ge d_g$, giving the claimed failure for each such $g$.
\end{proof}

\Needspace{12\baselineskip}
\section*{The surface case}\label{sec:surfaces}
\addcontentsline{toc}{section}{The surface case}
The graph formula fails for surfaces. Let $\Sigma=\Sigma_{g,1}=W_{g,1}^2$, $g\ge2$, and let $\Gamma_{g,1}$
be its mapping class group relative to the boundary.

The map $\BD_\partial(\Sigma)\to B\Gamma_{g,1}$ is $3$-connected.
In particular $H^2(Y^2_\infty;\Q)=\Q\langle\kappa_1\rangle$,
whereas the formal specialization of \cite[Theorem~1.8]{BM20}
at $d=1$ predicts at least two independent degree-two generators.

Block concordance implies homotopy relative to the boundary and hence
isotopy for surface diffeomorphisms \cite[\S1.4.1 and \S2.1]{FM12}.
Conversely isotopy gives concordance, so the block group has components
$\Gamma_{g,1}$. A normalized based loop is a diffeomorphism of
$I\times\Sigma$ fixed near its boundary. After rounding, this is a
handlebody of genus $2g$, so the diffeomorphism is isotopic to the
identity relative to the boundary \cite[p.~157, following (3)]{BH}.
Straighten the isotopy $F_s$ on a common boundary collar and make it
stationary near both ends. In triangular coordinates
$(s,(1-s)(1-u),(1-s)u)$ apply $F_s$ to $(u,x)\in I\times\Sigma$.
This fills the loop by a collared block simplex, since the map is the
identity near the opposite vertex and the other two edges.

Thus the block group has trivial fundamental group, proving
$3$-connectivity of the comparison. It identifies cohomology
through degree two compatibly with stabilization. Harer stability
and the stable calculation of Madsen and Weiss \cite{Har85,MW07}
give the claimed group, with vanishing derived limit in degree one.
The formal generators $x_1$ and the unlabelled graph symbol from
$H_0(\Out(F_2))$ both have degree two and belong to distinct summands.

Berglund and Madsen discuss the surface comparison in their 2017
preprint \cite[preprint, p.~3]{BM20} and single out the rank-two
symbol in their discussion of injectivity in higher dimensions
\cite[p.~77, following Conjecture~1.11]{BM20}.

\paragraph{AI methodology.}

We used OpenAI's ChatGPT to assist with drafting and revising the
text and with developing and checking proofs. The authors have verified the mathematical claims and take full responsibility for the originality, accuracy and integrity of this work.

\end{document}